\documentclass[11pt]{article}

\usepackage[T1]{fontenc}
\usepackage[a4paper,margin=1in]{geometry}
\usepackage{amsmath,amssymb,amsthm,mathtools}
\usepackage{newtxtext,newtxmath}
\usepackage{booktabs}
\usepackage{tikz}
\usepackage{hyperref}
\hypersetup{
  hidelinks,
  pdftitle={The Freeness of Weyl Subarrangements of Type B},
  pdfauthor={Weikang Liang},
  pdfsubject={Signed-graphic arrangements and hyperplane arrangements},
  pdfkeywords={Signed graphs, freeness, nice partitions, supersolvability}
}
\theoremstyle{plain}
\newtheorem{theorem}{Theorem}[section]
\newtheorem{proposition}[theorem]{Proposition}
\newtheorem{corollary}[theorem]{Corollary}
\newtheorem{lemma}[theorem]{Lemma}
\theoremstyle{definition}

\theoremstyle{remark}

\tikzset{
  signed vertex/.style={fill=black,circle,minimum size=1.9mm,inner sep=0pt},
  every label/.style={font=\small,inner sep=1pt},
  label distance=1.8pt,
  negative link/.style={dash pattern=on 2.5pt off 1.8pt}
}
\newcommand{\signedloop}[2]{%
  \begin{scope}[shift={(#1.center)},rotate=#2]
    \draw (0,0) .. controls (-.27,.23) and (-.29,.58) .. (0,.66)
                .. controls (.29,.58) and (.27,.23) .. (0,0);
  \end{scope}%
}
\DeclareMathOperator{\rk}{rk}
\DeclareMathOperator{\cl}{cl}

\DeclareMathOperator{\exps}{exp}
\newcommand{\A}{\mathcal A}
\newcommand{\K}{\mathbb K}
\newcommand{\F}{\mathbb F}
\newcommand{\abs}[1]{\lvert#1\rvert}

\allowdisplaybreaks[2]

\renewenvironment{abstract}
  {\begin{list}{}{\setlength{\leftmargin}{\parindent}\setlength{\rightmargin}{\parindent}}%
   \item\relax\small\noindent\textsc{Abstract.}\ }
  {\end{list}}
\renewcommand{\footnoterule}{\kern-3pt\hrule width 1in\kern2.6pt}

\begin{document}
{\centering
  {\Large\bfseries
    The Freeness of Weyl Subarrangements of Type $B$\par}

  \vspace{12pt}

  {\large Weikang Liang\par}
  \vspace{6pt}
  {\small\upshape
    College of Science, National University of Defense Technology,\\
    Changsha 410073, Hunan, P.~R. China\par}
}

\begingroup
\renewcommand{\thefootnote}{}
\makeatletter
\let\@footnotetext\H@@footnotetext
\long\def\@makefntext#1{\parindent=1.8em\noindent\hspace*{\parindent}#1}
\makeatother
\footnotetext{%
\textit{E-mail address.}\enspace
\href{mailto:liangweikang08@163.com}{\texttt{liangweikang08@163.com}}\par
}
\endgroup

\begin{abstract}
We characterize the free subarrangements of the Weyl arrangement of
type \(B_n\) in terms of signed graphs. Using threshold graphs and
chordal graphs, we give an explicit construction of all such
arrangements and determine their exponents. We then give necessary
and sufficient conditions for a free signed-graphic arrangement
to be factored and for a factored one to be supersolvable. Moreover, we
describe all nice partitions of \mbox{signed-graphic arrangements}.
\end{abstract}

\section{Introduction}\label{sec:classification}

A \emph{hyperplane arrangement} \(\A\) in \(\K^n\), where \(\K\) is a
field, is a finite set of linear hyperplanes. For each \(H\in\A\),
choose a linear form \(\alpha_H\) such that \(H=\ker\alpha_H\).
The module of logarithmic derivations of \(\A\) is
\[
 D(\A)=\{\theta\in\operatorname{Der}_{\K}(\K[x_1,\ldots,x_n]):
       \alpha_H\mid\theta(\alpha_H)\text{ for all }H\in\A\}.
\]
We say that \(\A\) is \emph{free} with \emph{exponents}
\(d_1,\ldots,d_n\) if \(D(\A)\) has a homogeneous
\(\K[x_1,\ldots,x_n]\)-basis of degrees \(d_1,\ldots,d_n\).
The \emph{intersection lattice} of \(\A\) is
\[
 L(\A)=\Bigl\{\bigcap_{H\in\mathcal B}H:\mathcal B\subseteq\A\Bigr\},
\]
ordered by reverse inclusion, with the empty intersection taken to be
\(\K^n\). We write
\[
 \chi(\A,t)=\sum_{X\in L(\A)}\mu(\K^n,X)t^{\dim X}
\]
for the \emph{characteristic polynomial} of \(\A\), where \(\mu\) is
the M\"obius function of \(L(\A)\). If \(\A\) is free with exponents
\(d_1,\ldots,d_n\), Terao's factorization theorem \cite{TeraoFree} gives
\(\chi(\A,t)=\prod_{i=1}^n(t-d_i)\).
Thus \(L(\A)\) determines the nonzero exponents of a free arrangement
\(\A\).

For subarrangements of the Weyl arrangement of type \(A_{n-1}\),
freeness admits a simple graph-theoretic characterization.
For a simple graph \(G\) on \([n]=\{1,\ldots,n\}\), the
\emph{graphic arrangement} of \(G\) is
\[
 \A(G)=\{x_i-x_j=0:ij\in E(G)\}.
\]
The Weyl arrangement of type \(A_{n-1}\) is the braid arrangement
\(\A(K_n)\), whose subarrangements are precisely the graphic
arrangements on \([n]\). The arrangement \(\A(G)\) is free if and
only if \(G\) is \emph{chordal}, that is, every cycle of length at
least four has a chord \cite{Stanley,STT}.

In this paper we give a corresponding characterization for
subarrangements of the Weyl arrangement of type \(B_n\). Henceforth
we assume that \(\operatorname{char}\K\ne2\). This arrangement is
obtained from \(\A(K_n)\) by adjoining the hyperplanes \(x_i+x_j=0\)
for \(1\le i<j\le n\) and \(x_i=0\) for \(i\in[n]\).
We describe a subarrangement by a \emph{signed graph}
\(\Sigma=(G^+,G^-,L)\) consisting of two simple graphs \(G^+\) and
\(G^-\) on \([n]\) and a set \(L\subseteq[n]\). The edges of
\(G^+\) and \(G^-\) are the positive and negative links, respectively,
and \(L\) is the set of looped vertices. We write \(\A(\Sigma)\) or
\(\A(G^+,G^-,L)\) for the \mbox{\emph{signed-graphic arrangement}}
\[
 \A(\Sigma)=\{x_i-x_j=0:ij\in E(G^+)\}
 \cup\{x_i+x_j=0:ij\in E(G^-)\}
 \cup\{x_i=0:i\in L\}.
\]
Thus the Weyl arrangement of type \(B_n\) is \(\A(K_n,K_n,[n])\),
whose subarrangements are precisely the signed-graphic arrangements
on \([n]\).

The coordinate change \(x_i\mapsto -x_i\) interchanges the hyperplanes
\(x_i-x_j=0\) and \(x_i+x_j=0\) for each \(j\ne i\) and leaves \(x_i=0\)
invariant. On the signed graph \(\Sigma\), this amounts to reversing
the signs of all links incident with \(i\), an operation called
\emph{switching} at \(i\). Two signed graphs related by a sequence of
switchings are called \emph{switching equivalent} and hence have
isomorphic arrangements.

Switching at a vertex of a cycle reverses the signs of two of its
links and hence preserves the product of the signs around the cycle.
A cycle of links is called \emph{balanced} if this product is positive
and \emph{unbalanced} otherwise. It is \emph{induced} if there are
no other links among its vertices. A signed graph is \emph{balanced
chordal} if every balanced cycle of length at least four has a
\emph{balanced chord}, that is, a chord dividing it into two balanced
cycles. This condition is independent of \(L\) and reduces to ordinary
chordality when all links are positive.

Edelman and Reiner \cite[Theorem~4.6]{ER} characterized freeness when
\(G^+=K_n\). Bailey \cite[Theorems~4.2--4.4]{Bailey} stated freeness
criteria for several other classes of signed graphs. For \(L=[n]\),
Suyama, Torielli, and Tsujie \cite[Theorem~1.4]{STT} showed that
freeness is equivalent to balanced chordality when \(G^+\supseteq G^-\).
Torielli and Tsujie \cite[Theorem~1.2]{TT} removed the assumption
\(G^+\supseteq G^-\) by excluding induced unbalanced cycles of
length at least three and induced subgraphs that are isomorphic,
after switching, to the signed graph \(\Gamma\) below
\cite[Figure~1]{TT}. Positive links are drawn solid and negative links dashed.
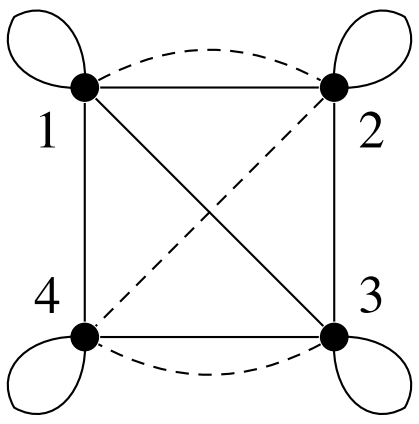
\begin{center}
\begin{tikzpicture}[x=1cm,y=1cm]
  \node[signed vertex,label=below left:{$1$}] (a) at (0,1.65) {};
  \node[signed vertex,label=below right:{$2$}] (b) at (1.65,1.65) {};
  \node[signed vertex,label=above right:{$3$}] (c) at (1.65,0) {};
  \node[signed vertex,label=above left:{$4$}] (d) at (0,0) {};
  \draw (a)--(b)--(c)--(d)--(a) (a)--(c);
  \draw[negative link] (a) to[bend left=28] (b);
  \draw[negative link] (b)--(d);
  \draw[negative link] (c) to[bend left=28] (d);
  \signedloop{a}{45}
  \signedloop{b}{-45}
  \signedloop{c}{-135}
  \signedloop{d}{135}
  \node at (.825,-.82) {\(\Gamma\)};
\end{tikzpicture}
\end{center}

We first consider the looped vertices. For \(X\subseteq[n]\), write
\(\Sigma[X]\) for the subgraph induced by \(X\). If \(\A(\Sigma)\)
is free, then so is \(\A(\Sigma[L])\) by localization. Since every
vertex of \(\Sigma[L]\) has a loop, the criterion of Torielli and
Tsujie applies to \(\Sigma[L]\) (see Lemma~\ref{lem:full-loop}).

We next consider the unlooped vertices. For any vertex \(v\), freeness
of \(\A(\Sigma)\) implies that of \(\A(\Sigma-v)\) by localization.
We are interested in vertices for which the converse holds.
Write \(uv^\sigma\) for a link of sign \(\sigma\in\{\pm1\}\).
A pair \(uv\) of adjacent vertices is called a \emph{support}.
It is \emph{single} or \emph{double} according as it carries one
or two links. The endpoints of a double support are called
\emph{double neighbors}. A vertex \(v\) is \emph{bias-simplicial}
\cite[Definition~4.9]{TsujieMod} if
\begin{enumerate}
\item for any two links \(vu^\sigma,vw^\tau\) with \(u\ne w\), the
balancing link \(uw^{\sigma\tau}\) is present,
\item every double neighbor of \(v\) has a loop,
\item if \(v\) has a loop, then every neighbor of \(v\) has a loop.
\end{enumerate}
Successively delete unlooped bias-simplicial vertices until none
remain. The resulting signed graph \(\Sigma_0\), called the
\emph{bias-simplicial reduction} of \(\Sigma\), is independent of
the deletion order. By Lemma~\ref{lem:vertex-free}(2), \(\A(\Sigma)\)
is free if and only if \(\A(\Sigma_0)\) is free.

The connected components of the subgraph induced by \([n]\setminus L\)
are called the \emph{unlooped components} of \(\Sigma\). Such a
component is \emph{unbalanced} if it contains an unbalanced cycle,
possibly of length two on a double support. Let \(W\) be the vertex
set of an unlooped component. Its \emph{interface} is the set
\(S=\{s\in L:ws\text{ is a support for some }w\in W\}\).
A signed graph is \emph{full} if every vertex has a loop and every
pair of distinct vertices is a double support. The component on \(W\)
has a \emph{full interface} if \(\Sigma[S]\) is full and \(ws\) is a
double support for all \(w\in W\) and \(s\in S\). In particular, the
empty interface is full. For a finite set \(S\), let \(K_S\) denote
the complete graph on \(S\) and put \(\mathcal B_S=\A(K_S,K_S,S)\).

To describe the unlooped components of \(\Sigma_0\), we use the
following construction. Recall that a
\emph{threshold graph} is a simple graph obtained from the empty graph
by successively adding either an isolated vertex or a \emph{dominating
vertex}, that is, a vertex adjacent to every vertex already present.

\begin{figure}[htbp]
\centering
\begin{tikzpicture}[x=1cm,y=1cm]
\begin{scope}
  \node[signed vertex,label=left:{$r$}] (r) at (0,0) {};
  \node[signed vertex,label=right:{$s$}] (s) at (2.7,0) {};
  \node[signed vertex,label=above:{$p$}] (p) at (1.35,2.35) {};
  \node[signed vertex,label=right:{$u$}] (u) at (1.35,1.35) {};
  \node[signed vertex,label=right:{$m$}] (m) at (1.35,.48) {};
  \draw (r)--(p)--(s)--(r) (r)--(u)--(s) (p)--(u)--(m)
    (r)--(m)--(s);
  \draw[negative link] (r) to[bend right=24] (s);
\end{scope}
\draw[->] (3.10,1.0)--(4.57,1.0)
  node[midway,above,align=center,font=\scriptsize] {switch\\ at \(m\)};
\begin{scope}[xshift=5cm]
  \node[signed vertex,label=left:{$r$}] (r) at (0,0) {};
  \node[signed vertex,label=right:{$s$}] (s) at (2.7,0) {};
  \node[signed vertex,label=above:{$p$}] (p) at (1.35,2.35) {};
  \node[signed vertex,label=right:{$u$}] (u) at (1.35,1.35) {};
  \node[signed vertex,label=right:{$m$}] (m) at (1.35,.48) {};
  \draw (r)--(p)--(s)--(r) (r)--(u)--(s) (p)--(u);
  \draw[negative link] (r) to[bend right=24] (s);
  \draw[negative link] (r)--(m)--(s) (u)--(m);
\end{scope}
\draw[->] (8.10,1.0)--(9.57,1.0)
  node[midway,above,align=center,font=\scriptsize] {identify\\ \(p,m\)};
\begin{scope}[xshift=10cm]
  \node[signed vertex,label=left:{$r$}] (r) at (0,0) {};
  \node[signed vertex,label=right:{$s$}] (s) at (2.7,0) {};
  \node[signed vertex,label=above:{$u$}] (u) at (1.35,2.35) {};
  \node[signed vertex,label=below:{$a$}] (a) at (1.35,.85) {};
  \draw (r)--(u)--(s)--(r) (a)--(r) (a)--(s) (a)--(u);
  \draw[negative link] (r) to[bend right=24] (s);
  \draw[negative link] (a) to[bend right=20] (r);
  \draw[negative link] (a) to[bend left=20] (s);
  \draw[negative link] (a) to[bend right=20] (u);
  \node at (1.35,-.80) {\(\Sigma(D_R,H;p,m)\)};
\end{scope}
\end{tikzpicture}
\caption{The construction of \(\Sigma(D_R,H;p,m)\).}
\label{fig:split-model}
\end{figure}
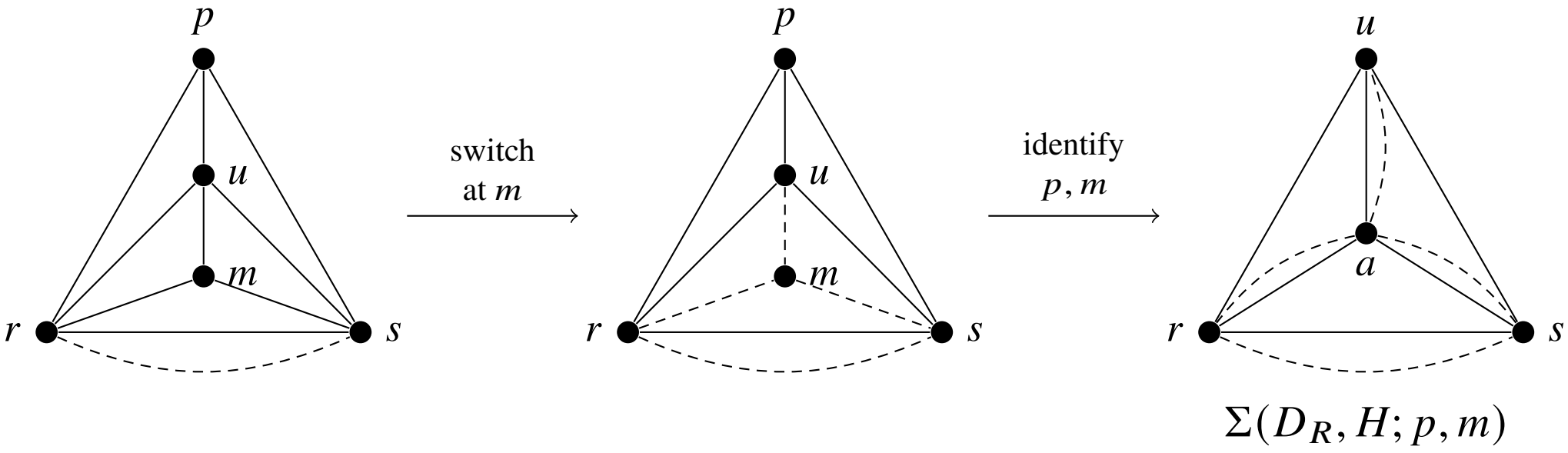

Let \(D_R\) be a threshold graph on a possibly empty set \(R\), and
let \(H\) be a simple graph with \(V(H)\cap R=\varnothing\). Fix two
distinct nonadjacent vertices \(p,m\) of \(H\). Regard all edges of
the join \(K_R*H\) as positive links and add a negative link for each
edge of \(D_R\). Switch at \(m\) and then identify \(p\) and \(m\)
to form a single vertex \(a\). Denote the resulting loopless signed
graph by \(\Sigma(D_R,H;p,m)\). Figure~\ref{fig:split-model} illustrates
the construction for \(D_R=K_{\{r,s\}}\) and \(H\) the path \(pum\).

\begin{theorem}\label{thm:free}
Let \(\Sigma=(G^+,G^-,L)\) be a signed graph and \(\Sigma_0\) its
bias-simplicial reduction. Then \(\A(\Sigma)\) is free if and only if
the following conditions hold.
\begin{enumerate}
\item \(\Sigma[L]\) is balanced chordal and contains neither an induced
unbalanced cycle of length at least three nor an induced subgraph
that is isomorphic to \(\Gamma\) after switching.
\item Each unlooped component of \(\Sigma_0\) has a full interface and is
switching equivalent to \(\Sigma(D_R,H;p,m)\) for some threshold graph
\(D_R\), some chordal graph \(H\), and two distinct nonadjacent
vertices~\(p,m\)~of~\(H\).
\end{enumerate}
\end{theorem}

For graphic arrangements, chordality of the underlying graph also
characterizes the properties of being factored and being supersolvable.
Let \(\pi=\{B_1,\ldots,B_s\}\) be a partition of an arrangement \(\A\).
For \(X\in L(\A)\), the localization of \(\A\) at \(X\) and the induced
partition are given by
\[
 \A_X=\{H\in\A:X\subseteq H\},\qquad
 \pi_X=\{B\cap\A_X:B\in\pi,\ B\cap\A_X\ne\varnothing\}.
\]
We call \(\pi\) \emph{independent} if the defining forms
\(\alpha_{H_1},\ldots,\alpha_{H_s}\) are linearly independent for
every choice of \(H_i\in B_i\), \(1\le i\le s\). We call \(\pi\)
\emph{nice} if it is independent and \(\pi_X\) has a singleton
part whenever \(\A_X\ne\varnothing\).
Terao \cite[Theorem~2.8]{Terao} showed that \(\pi\) is nice if and
only if it induces a tensor factorization of the Orlik--Solomon
algebra of \(\A\) as a graded~vector~space.
An arrangement admitting a nice partition is called \emph{factored}.

An element \(X\in L(\A)\) is called \emph{modular} if
\(X+Y\in L(\A)\) for every \(Y\in L(\A)\). We say that \(\A\) is
\emph{supersolvable} if \(L(\A)\) has a maximal chain
\(X_0<\cdots<X_r\) of modular elements. Each such chain induces a
nice partition of \(\A\) with parts
\(\A_{X_i}\setminus\A_{X_{i-1}}\), \(1\le i\le r\).
In particular, every supersolvable arrangement is factored.
For a graphic arrangement, every nice partition arises in this way
\cite[Theorem~1.2]{LWZ}.

For signed-graphic arrangements, these three properties no longer
coincide. For instance, the Weyl arrangement of type \(D_4\) is free but not
factored \cite[Remark~2.27]{HRNice}. On the other hand, Liang, Wang, and Zhou
\cite[Corollary~1.2]{LWZsigned} proved that every factored
signed-graphic arrangement is free. Thus it remains to determine what
conditions must be added to those in Theorem~\ref{thm:free} to
characterize factored signed-graphic arrangements.

An ordering \(v_1,\ldots,v_n\) of the vertices of a signed graph
\(\Sigma\) is called a \emph{bias-simplicial elimination order} if
\(v_i\) is bias-simplicial in \(\Sigma[\{v_i,\ldots,v_n\}]\) for
each \(1\le i\le n\).

\begin{theorem}\label{thm:nice}
Let \(\Sigma=(G^+,G^-,L)\) be a signed graph. Then \(\A(\Sigma)\) is
factored if and only if it is free and the following conditions~hold.
\begin{enumerate}
\item \(\Sigma[L]\) admits a bias-simplicial elimination order.
\item Each unlooped component of \(\Sigma\) contains at most one
triangle of double supports, and none if its interface is nonempty.
\end{enumerate}
\end{theorem}

We also describe all nice partitions of \(\A(\Sigma)\). In
Section~\ref{sec:local-partitions}, we determine the nice partitions of
\(\A(\Sigma[L])\) and of \(\A(\Sigma[T\cup S])\) for each unlooped
component of \(\Sigma_0\) on \(T\) with interface \(S\). We then
obtain all nice partitions of \(\A(\Sigma)\) by gluing these partitions
and successively restoring the deleted vertices.

Zaslavsky \cite[Theorem~2.2]{ZasSup} characterized supersolvable
signed-graphic arrangements (see also Koban \cite{Koban}).
For the factored arrangements in Theorem~\ref{thm:nice}, we
characterize supersolvability in terms of the unbalanced unlooped
components of \(\Sigma\) and their interfaces.

\begin{theorem}\label{thm:ss}
Let \(\Sigma=(G^+,G^-,L)\) be a signed graph and \(\Sigma_0\) its
bias-simplicial reduction. Then \(\A(\Sigma)\) is supersolvable if
and only if it is factored and the following conditions hold.
\begin{enumerate}
\item Every unbalanced unlooped component of \(\Sigma\) has empty
interface.
\item Every unlooped component of \(\Sigma_0\) containing a triangle
of double supports has exactly~three~vertices.
\end{enumerate}
\end{theorem}

For signed-graphic arrangements, neither of the following implications
is reversible.
\[
 \text{supersolvable}\Longrightarrow\text{factored}
 \Longrightarrow\text{free}.
\]
The Weyl arrangement of type \(D_4\) is free but not factored, as
noted above. Now let \(\Sigma=(K_3,K_3,\{1\})\). By
Theorem~\ref{thm:collarstar}, \(\A(\Sigma)\) admits exactly six nice
partitions. Since the unlooped component on \(\{2,3\}\) is unbalanced
and has interface \(\{1\}\), \(\A(\Sigma)\) is not supersolvable by
Theorem~\ref{thm:ss}(1). Thus none of these six partitions is induced
by a maximal modular chain.

In Section~\ref{sec:preliminaries}, we establish some basic results
on signed-graphic arrangements. In Section~\ref{sec:freeness}, we
prove Theorem~\ref{thm:free} using localizations and the classification
of free arrangements with regular underlying matroids \cite{LW}.
We then compute the exponents and give a recognition procedure.
In Section~\ref{sec:local-partitions}, we prove
Theorems~\ref{thm:nice} and~\ref{thm:ss} and describe all nice
partitions of signed-graphic arrangements.

\section{Preliminaries}\label{sec:preliminaries}

Let \(\Sigma=(G^+,G^-,L)\) be a signed graph on \([n]\). For
\(u,v\in[n]\) with \(u\ne v\) and \(\sigma\in\{\pm1\}\), put
\(H_{uv}^{\sigma}=\ker(x_u-\sigma x_v)\) and \(h_v=\ker x_v\).
We use \(+\) and \(-\) for \(+1\) and \(-1\) in superscripts.
We identify each link \(uv^\sigma\) with \(H_{uv}^\sigma\) and each
loop at \(v\) with \(h_v\). A link on a single support is called a
\emph{single link}. For a signed graph on any finite vertex set \(W\),
we use the same notation with coordinates indexed by \(W\), so that
its arrangement lies in \(\K^W\).

For a hyperplane arrangement \(\A\), let \(M(\A)\) be the matroid on
\(\A\) represented by the defining forms \(\alpha_H\), \(H\in\A\).
For \(\mathcal B\subseteq\A\), put
\(\langle\mathcal B\rangle=\operatorname{span}_{\K}
\{\alpha_H:H\in\mathcal B\}\) and
\(\rk(\mathcal B)=\dim\langle\mathcal B\rangle\).
The closure of \(\mathcal B\) in \(M(\A)\) is
\(\cl_{\A}(\mathcal B)=\{H\in\A:\alpha_H\in\langle\mathcal B\rangle\}\).
We omit the subscript when the ambient arrangement is clear.
Put \(M(\Sigma)=M(\A(\Sigma))\).

A signed graph is \emph{balanced} if it has no loops and every cycle
of links is balanced, and
\emph{unbalanced} otherwise. Equivalently, a signed graph is balanced
if it has no loops and is switching equivalent to a graph with only
positive links. The two links of a double support form an unbalanced
cycle of length two. If \(C\) is an unbalanced cycle, then a shortest
unbalanced cycle in \(\Sigma[V(C)]\) is induced. Indeed, an additional
link between two of its vertices would give a shorter unbalanced cycle,
possibly of length two.

For \(\mathcal B\subseteq\A(\Sigma)\), let \(b(\mathcal B)\) be the
number of balanced connected components of the spanning subgraph of
\(\Sigma\) with links and loops corresponding to \(\mathcal B\).
The equations on a balanced component leave one free coordinate. On
an unbalanced component, a loop or an unbalanced cycle forces all its
coordinates to vanish, since \(\operatorname{char}\K\ne2\). Thus \(\dim\bigcap_{H\in\mathcal B}H=b(\mathcal B)\), and the rank formula \cite{ZasBiased} is
\begin{equation}\label{eq:framerank}
 \rk(\mathcal B)=n-b(\mathcal B).
\end{equation}
In particular, the rank function of \(M(\Sigma)\) is independent of
\(\K\) for \(\operatorname{char}\K\ne2\).

The map \(X\mapsto\A_X\) identifies \(L(\A)\) with the lattice of
flats of \(M(\A)\). For \(W\subseteq[n]\), we regard \(\A(\Sigma[W])\)
as a subarrangement of \(\A(\Sigma)\) by adjoining the unused coordinates.
Since every form in \(\langle\A(\Sigma[W])\rangle\) involves only the
variables \(x_w\) with \(w\in W\), we have
\(\cl_{\A(\Sigma)}(\A(\Sigma[W]))=\A(\Sigma[W])\).
Thus \(\A(\Sigma[W])\) is a flat of \(M(\Sigma)\) and hence a
localization of \(\A(\Sigma)\). Since freeness and supersolvability
are preserved by localization, both properties pass from \(\A(\Sigma)\)
to \(\A(\Sigma[W])\).

For an arrangement \(\A\) in \(\K^n\) and \(H\in\A\), put
\(\A'=\A\setminus\{H\}\) and
\(\A''=\A^H=\{H\cap K:K\in\A'\}\).
We call \((\A,\A',\A'')\) the deletion--restriction triple with
respect to \(H\), where \(\A'\) is regarded as an arrangement in
\(\K^n\) and \(\A''\) as an arrangement in \(H\).
The deletion--restriction formula \cite{OT} gives
\[
 \chi(\A,t)=\chi(\A',t)-\chi(\A'',t).
\]

The addition--deletion theorem \cite[Theorem~4.51]{OT} states that any two
of the following conditions imply the third.
\begin{enumerate}
\item \(\A\) is free with exponents \(d_1,\ldots,d_{n-1},d_n\).
\item \(\A'\) is free with exponents \(d_1,\ldots,d_{n-1},d_n-1\).
\item \(\A''\) is free with exponents \(d_1,\ldots,d_{n-1}\).
\end{enumerate}
For a free arrangement \(\A\), write \(\exps(\A)\) for its multiset
of exponents, including zeros, and let \(\uplus\) denote multiset union.
For \(\A(\Sigma[W])\) we compute exponents in \(\K^W\), without
adjoining unused coordinates. Suppose that \(\A'\) is free.
By the restriction theorem \cite[Corollary~4.47]{OT} and the
addition--deletion theorem, \(\A\) is free if and only if \(\A''\)
is free and \(\exps(\A'')\subseteq\exps(\A')\) as multisets.

Let \(\theta_1,\ldots,\theta_n\in D(\A)\) be homogeneous derivations.
By Saito's criterion \cite[Theorems~4.19 and~4.23]{OT}, they form a basis
of \(D(\A)\) if and only if
\[
 \det(\theta_i(x_j))_{1\le i,j\le n}
 =c\prod_{H\in\A}\alpha_H
\]
for some \(c\in\K^\times\). Equivalently, they form a basis if and only if
they are linearly independent over \(\K[x_1,\ldots,x_n]\) and
\(\sum_{i=1}^n\deg\theta_i=|\A|\).

Two flats \(F,G\) of a matroid form a \emph{modular pair} if
\(\rk(F)+\rk(G)=\rk(F\cap G)+\rk(F\vee G)\),
where \(F\vee G\) is the smallest flat containing \(F\cup G\).
A flat is modular if it forms a modular pair with every flat, and a
coatom is a flat of rank one less than that of the matroid.
For flats \(F,G\) of \(M(\A)\), the dimension formula shows that
\(F,G\) form a modular pair if and only if
\[
 \langle F\rangle\cap\langle G\rangle=\langle F\cap G\rangle.
\]
Under \(X\mapsto\A_X\), modular elements of \(L(\A)\) correspond to
modular flats of \(M(\A)\).

A rank-two flat of \(M(\A)\) is called a \emph{line}. Put
\[
 \lambda_2(\A)=\sum_{\substack{Q\text{ a flat of }M(\A)\\ \rk(Q)=2}}
                  \binom{|Q|-1}{2},
\]
and write \(\lambda_2\) when the arrangement is clear from the context.
In \(M(\Sigma)\), every line containing at least three hyperplanes is
of one of the following forms:
\[
 \A(\Sigma[\{u,v\}]),\qquad
 \{H_{uv}^{\sigma},H_{vw}^{\tau},H_{uw}^{\sigma\tau}\},
\]
where in the second case \(u,v,w\) are distinct and
\(\sigma,\tau\in\{\pm1\}\). Indeed, take two distinct hyperplanes on
such a line. If their defining forms involve only \(x_u,x_v\), they
span \(\K x_u+\K x_v\), giving the first case. If they involve
disjoint sets of variables and at least three variables in total,
any linear combination with both coefficients nonzero involves at
least three variables. In the remaining case, the two links share
exactly one vertex. The defining form of a third hyperplane on the
line must then be obtained, up to a scalar, by canceling the common
variable. Thus the balancing link is present, giving the second case.
In particular, if \(L=\varnothing\),
\(\lambda_2\) is the number of balanced triangles of \(\Sigma\), counted
with their link signs.

\begin{lemma}\label{lem:linebound}
Let \(\A\) be a free arrangement of rank \(r\ge2\) with \(m\) hyperplanes.
Then
\begin{equation}\label{eq:linebound}
 \lambda_2(\A)\ge m-r,\qquad \lambda_2(\A)\ge 2m-3r+1.
\end{equation}
\end{lemma}

\begin{proof}
Let \(\A\) lie in \(\K^N\) and have nonzero exponents
\(d_1=1,d_2,\ldots,d_r\). By Terao's factorization theorem,
\(\chi(\A,t)=t^{N-r}\prod_{i=1}^r(t-d_i)\).
For each line \(Q\) of \(M(\A)\), we have
\(\mu(\K^N,\bigcap_{H\in Q}H)=|Q|-1\).
Since each pair of distinct hyperplanes belongs to exactly one line,
the coefficient of \(t^{N-2}\) in \(\chi(\A,t)\) is
\(\sum_Q(|Q|-1)=\binom m2-\lambda_2(\A)\),
where \(Q\) runs over all lines of \(M(\A)\).
Comparing the coefficients of \(t^{N-1}\) and \(t^{N-2}\) gives
\(\sum_{i=1}^r d_i=m\) and
\(\sum_{1\le i<j\le r}d_id_j=\binom m2-\lambda_2(\A)\).
Hence
\[
 \lambda_2(\A)=\sum_{i=2}^r\binom{d_i}{2}.
\]
For every positive integer \(d\), we have \(\binom d2\ge d-1\) and
\(\binom d2\ge 2d-3\). Since \(\sum_{i=2}^r d_i=m-1\), these
inequalities give \eqref{eq:linebound}.
\end{proof}

In particular, a circuit (a minimally dependent set) of size \(m\ge4\)
cannot be a flat of the matroid of a free arrangement. Otherwise, the
corresponding localization would be free with rank \(m-1\) and
\(\lambda_2=0\), contradicting \eqref{eq:linebound}.

\begin{lemma}\label{lem:balancedchord}
If \(\A(\Sigma)\) is free, then \(\Sigma\) is balanced chordal.
\end{lemma}

\begin{proof}
Suppose a balanced cycle of length \(k\ge4\) has no balanced chord.
Switch so that all its links are positive, and let \(W\) be its vertex
set. The defining forms of the links of the cycle span the
\((k-1)\)-dimensional space
\[
 \left\{\sum_{v\in W}c_v x_v:\sum_{v\in W}c_v=0\right\}.
\]
Deleting any one of the \(k\) links leaves a tree on \(W\), whose
links are independent by the rank formula. Thus the cycle is a circuit.
Since \(\operatorname{char}\K\ne2\), the only defining forms of
\(\A(\Sigma)\) in this space are those of positive links on \(W\).
As the cycle has no balanced chord, it is also a flat, contradicting
the preceding observation.
\end{proof}

The next lemma is a consequence of the modular coatom technique
\cite[Proposition~2.12]{TranTsujie} and Zaslavsky's result on
bias-simplicial vertices \cite[Theorem~2.1(1)]{ZasSup}.
We give a direct proof.

\begin{lemma}\label{lem:vertex-free}
Let \(v\) be a bias-simplicial vertex of \(\Sigma\), and let
\(k\) be the number of links and loops incident with \(v\). Then the
following hold.
\begin{enumerate}
\item If \(k>0\), then \(\A(\Sigma-v)\), regarded as a subset of
\(\A(\Sigma)\), is a modular coatom of \(M(\Sigma)\).
\item \(\A(\Sigma)\) is free if and only if \(\A(\Sigma-v)\) is free.
In this case, \(\exps(\A(\Sigma))=\exps(\A(\Sigma-v))\uplus\{k\}\).
\end{enumerate}
\end{lemma}

\begin{proof}
The case \(k=0\) is immediate. Assume \(k>0\).
Write \(H_i=\ker(x_v-a_i)\), \(1\le i\le k\),
for the hyperplanes corresponding to the links and loops incident
with \(v\), where \(a_i\in\{0\}\cup\{\pm x_u:u\in[n]\setminus\{v\}\}\).
Put \(\mathcal B_0=\A(\Sigma)\setminus\{H_1,\ldots,H_k\}\).
By bias-simpliciality, \(\ker(a_i-a_j)\in\mathcal B_0\) for \(1\le i<j\le k\).

(1) Since \(a_i-a_j\in\langle\mathcal B_0\rangle\) for all \(i\ne j\),
we have
\[
 \langle\A(\Sigma)\rangle
 =\langle\mathcal B_0\rangle\oplus\K(x_v-a_1).
\]
Thus \(\mathcal B_0\) is a coatom. Let \(F\) be a flat of
\(M(\Sigma)\). Every linear combination of the forms \(x_v-a_i\)
with \(H_i\in F\) and zero \(x_v\)-coefficient is a linear
combination of differences \(a_i-a_j\) with \(H_i,H_j\in F\).
Each such difference belongs to \(\langle F\rangle\), so its
hyperplane belongs to \(F\cap\mathcal B_0\). It follows that
\[
 \langle F\rangle\cap\langle\mathcal B_0\rangle
 =\langle F\cap\mathcal B_0\rangle.
\]
Hence \(\mathcal B_0\) is a modular coatom.

(2) The forward implication follows by localization. Conversely,
suppose that \(\A(\Sigma-v)\) is free. Adjoining the unused coordinate
\(x_v\) gives the free arrangement \(\mathcal B_0\) with
\(\exps(\mathcal B_0)=\exps(\A(\Sigma-v))\uplus\{0\}\).
For \(1\le i\le k\), put \(\mathcal B_i=\mathcal B_0\cup\{H_1,\ldots,H_i\}\).
On \(H_i\), the defining forms \(x_v-a_j\), \(j<i\), become
\(a_i-a_j\), with \(\ker(a_i-a_j)\in\mathcal B_0\). Hence the coordinate
projection from \(H_i\) onto \(\K^{[n]\setminus\{v\}}\) induces a linear
isomorphism between \(\mathcal B_i^{H_i}\) and \(\A(\Sigma-v)\).
The addition--deletion theorem shows by induction
that \(\mathcal B_i\) is free and
\(\exps(\mathcal B_i)=\exps(\A(\Sigma-v))\uplus\{i\}\) for \(0\le i\le k\).
\end{proof}

A bias-simplicial vertex remains bias-simplicial in every induced
subgraph containing it. Let \(\Sigma[W]\) have no unlooped
bias-simplicial vertex. If any vertex of \(W\) were deleted in the
reduction, the first such vertex would be unlooped and bias-simplicial
in \(\Sigma[W]\), a contradiction. Hence \(\Sigma_0\) is the largest
induced subgraph of \(\Sigma\) with no unlooped bias-simplicial vertex
and is independent of the deletion order.

\begin{lemma}\label{lem:universal}
Let \(\Sigma=(G^+,G^-,L)\) be a signed graph on \([n]\), and let
\(\Sigma'=(G'^+,G'^-,L')\) be the signed graph on \([n+1]\) defined by
\(L'=L\cup\{n+1\}\) and
\(E(G'^{\pm})=E(G^{\pm})\cup\{\{i,n+1\}:i\in[n]\}\).
Then the following hold.
\begin{enumerate}
\item \(\A(\Sigma')\) is free if and only if \(\A(\Sigma)\) is free.
In this case, if \(\exps(\A(\Sigma))=\{d_1,\ldots,d_n\}\), then
\(\exps(\A(\Sigma'))=\{1,d_1+2,\ldots,d_n+2\}\).
\item \(\chi(\A(\Sigma'),t)=(t-1)\chi(\A(\Sigma),t-2)\).
\end{enumerate}
\end{lemma}

\begin{proof}
(1) If \(\A(\Sigma')\) is free, then \(\A(\Sigma)\) is free by
localization. Conversely, suppose that \(\A(\Sigma)\) is free.
Choose a homogeneous basis \(\theta_1,\ldots,\theta_n\) of \(D(\A(\Sigma))\),
where \(\theta_i=\sum_{v=1}^n f_{iv}\partial_{x_v}\) and
\(\deg\theta_i=d_i\) for \(1\le i\le n\).
Define the derivations of \(\K[x_1,\ldots,x_{n+1}]\)
\[
 \theta'_i=\sum_{v=1}^n(x_v^2-x_{n+1}^2)f_{iv}\partial_{x_v},
 \qquad 1\le i\le n.
\]
We have \(\theta'_i(x_{n+1})=0\) and
\((x_v\pm x_{n+1})\mid\theta'_i(x_v\pm x_{n+1})\) for every \(v\in[n]\).
For \(H_{uv}^{\sigma}\in\A(\Sigma)\), we have
\[
 \theta'_i(x_u-\sigma x_v)
  =(x_u^2-x_{n+1}^2)(f_{iu}-\sigma f_{iv})
    +\sigma(x_u^2-x_v^2)f_{iv}.
\]
Both terms are divisible by \(x_u-\sigma x_v\), since
\(\theta_i\in D(\A(\Sigma))\) and \(\sigma^2=1\).
For \(v\in L\), \(x_v\mid f_{iv}\) implies \(x_v\mid\theta'_i(x_v)\).
Thus \(\theta'_i\in D(\A(\Sigma'))\).

Let \(\theta_E=\sum_{v=1}^{n+1}x_v\partial_{x_v}\) be the Euler derivation.
By Saito's criterion,
\(\det(f_{iv})_{1\le i,v\le n}=c\prod_{H\in\A(\Sigma)}\alpha_H\),
where \(c\in\K^\times\).
The coefficient matrix of \(\theta'_1,\ldots,\theta'_n,\theta_E\)
has determinant
\[
 x_{n+1}\prod_{v=1}^n(x_v^2-x_{n+1}^2)\det(f_{iv})
 =c'\prod_{H\in\A(\Sigma')}\alpha_H,
\]
where \(c'\in\K^\times\). The assertion follows from Saito's criterion.

(2) By the rank formula \eqref{eq:framerank}, we may compute both
characteristic polynomials over any finite field \(\F_q\) of odd order.
To count points in the complement of \(\A(\Sigma')\) in \(\F_q^{n+1}\),
we first choose \(x_{n+1}=c\ne0\) in \(q-1\) ways. Then
\(x_v\in\F_q\setminus\{c,-c\}\) for all \(v\in[n]\).
For any \(\mathcal B\subseteq\A(\Sigma)\), the equations defining the
hyperplanes in \(\mathcal B\) have \((q-2)^{b(\mathcal B)}\) solutions
under this requirement: each balanced component has \(q-2\) choices
for a free coordinate, and each unbalanced component has only the
zero solution. By the finite field method, inclusion--exclusion,
Whitney's formula and \eqref{eq:framerank},
\[
 \chi(\A(\Sigma'),q)=(q-1)\sum_{\mathcal B\subseteq\A(\Sigma)}
 (-1)^{|\mathcal B|}(q-2)^{b(\mathcal B)}
 =(q-1)\chi(\A(\Sigma),q-2).
\]
Since \(q\) is an arbitrary odd prime power, the identity follows.
\end{proof}

\begin{lemma}\label{lem:free-gluing}
Let \(\Sigma\) be a signed graph on \([n]=S\sqcup W_1\sqcup W_2\)
such that \(\Sigma[S]\) is full and there are no links between
\(W_1\) and \(W_2\). Put
\(\A_i=\A(\Sigma[S\cup W_i])\) for \(i=1,2\).
Then \(\A(\Sigma)\) is free if and only if both \(\A_1\) and \(\A_2\)
are free. In this case,
\[
 \exps(\A(\Sigma))\uplus\{2j+1:0\le j<|S|\}
 =\exps(\A_1)\uplus\exps(\A_2).
\]
\end{lemma}

\begin{proof}
If \(\A(\Sigma)\) is free, then \(\A_1\) and \(\A_2\) are free by
localization. Conversely, suppose that both \(\A_1\) and \(\A_2\)
are free. For \(U\subseteq[n]\) and \(0\le j<|S|\), put
\(\theta_{U,j}=\sum_{v\in U}x_v^{2j+1}\partial_{x_v}\).
Since \(2j+1\) is odd, \(\theta_{U,j}\in D(\A(\Sigma[U]))\).
The coefficient determinant of the \(\theta_{S,j}\) is, up to sign,
\(\prod_{s\in S}x_s\prod_{s<t,\,s,t\in S}(x_t^2-x_s^2)\), so the
\(\theta_{S,j}\) form a homogeneous basis of \(D(\mathcal B_S)\) by Saito's criterion.

Fix \(i\in\{1,2\}\) and put \(U_i=S\cup W_i\) and \(R_i=\K[x_v:v\in U_i]\).
For \(\theta\in D(\A_i)\), expand
\(\sum_{s\in S}\theta(x_s)\partial_{x_s}\) in the variables indexed by
\(W_i\). Since the defining forms of \(\mathcal B_S\) involve only the
variables indexed by \(S\), each coefficient in this expansion belongs
to \(D(\mathcal B_S)\). Thus we can write uniquely
\(\sum_{s\in S}\theta(x_s)\partial_{x_s}
=\sum_{0\le j<|S|}g_j(\theta)\theta_{S,j}\), where
\(g_j(\theta)\in R_i\). By uniqueness, the maps \(g_j\) are
\(R_i\)-linear and \(g_j(\theta_{U_i,h})=\delta_{jh}\). Hence
\[
 D(\A_i)=\bigoplus_{0\le j<|S|}R_i\theta_{U_i,j}\oplus\mathcal K_i,
 \qquad
 \mathcal K_i=\{\theta\in D(\A_i):\theta(x_s)=0\text{ for all }s\in S\}.
\]
For homogeneous \(\theta\), each nonzero \(g_j(\theta)\) has degree
\(\deg\theta-(2j+1)\).

Take a homogeneous basis \(\mathcal E\) of \(D(\A_i)\) and write
\(\theta_{U_i,j}=\sum_{\eta\in\mathcal E}a_\eta\eta\) with homogeneous
coefficients. Applying \(g_j\) gives
\(1=\sum_{\eta\in\mathcal E}a_\eta g_j(\eta)\).
Every nonzero product is a constant, so some \(\eta\) has
\(a_\eta\in\K^\times\) and \(g_j(\eta)\ne0\). Replacing this \(\eta\)
by \(\theta_{U_i,j}\) gives another homogeneous basis. Since
\(g_j(\theta_{U_i,h})=0\) for \(h\ne j\), we can repeat this procedure
to obtain a basis containing all the \(\theta_{U_i,j}\). Replacing each
remaining basis element \(\eta\) by
\(\eta-\sum_{0\le j<|S|}g_j(\eta)\theta_{U_i,j}\) gives a homogeneous
basis \(\mathcal E_i\) of \(\mathcal K_i\).

Extend the derivations in \(\mathcal E_i\) by zero on the variables
outside \(U_i\) for \(i=1,2\). Since they vanish on the variables
indexed by \(S\) and no link joins \(W_1\) to \(W_2\), they belong to
\(D(\A(\Sigma))\). Order the rows of the coefficient matrix by
\((\theta_{[n],j})_j,\mathcal E_1,\mathcal E_2\) and the columns by
\(S,W_1,W_2\). Then the matrix is block upper triangular.
The first diagonal block is the coefficient matrix of the \(\theta_{S,j}\).
The other two diagonal blocks have nonzero determinants since the
\(|W_i|\) elements of \(\mathcal E_i\) are linearly independent over
\(R_i\) and have nonzero components only in the \(W_i\)-directions.
Thus the \(n\) derivations are linearly independent. Their degrees sum to
\( |\A_1|+|\A_2|-|\mathcal B_S|=|\A(\Sigma)| \).
The assertion follows from Saito's criterion.
\end{proof}

\section{Freeness of signed-graphic arrangements}\label{sec:freeness}

By localization, the freeness of \(\A(\Sigma[L])\) is necessary for that
of \(\A(\Sigma)\). Torielli and Tsujie \cite[Theorem~1.2]{TT}
characterized freeness when \(L=[n]\) over fields of characteristic zero.
Their characterization remains valid over any field of characteristic
different from two. We give a direct proof of necessity and deduce
sufficiency from their results on signed graphs and
Lemmas~\ref{lem:vertex-free} and~\ref{lem:free-gluing}.

\begin{lemma}\label{lem:full-loop}
Let \(\Sigma=(G^+,G^-,[n])\) be a signed graph on \([n]\). Then
\(\A(\Sigma)\) is free if and only if \(\Sigma\) is balanced chordal
and contains neither an induced unbalanced cycle of length at least
three nor an induced subgraph that is isomorphic to \(\Gamma\)
after switching.
\end{lemma}

\begin{proof}
Suppose \(\A(\Sigma)\) is free. By Lemma~\ref{lem:balancedchord},
\(\Sigma\) is balanced chordal. If \(W\subseteq[n]\) induces an
unbalanced cycle of length \(k\ge3\), then \(\A(\Sigma[W])\) is free
by localization. It has rank \(r=k\), \(m=2k\) hyperplanes and
\(\lambda_2=k\), since each support contributes one to \(\lambda_2\)
and there are no balanced triangles. This contradicts
\(\lambda_2\ge 2m-3r+1=k+1\) in Lemma~\ref{lem:linebound}.

By the rank formula~\eqref{eq:framerank}, we may compute
\(\chi(\A(\Gamma),t)\) over finite fields of odd order. For \(q\ge5\),
there are \((q-1)(q-3)\) choices of \(x_1,x_2\in\F_q^\times\) with
\(x_1\ne\pm x_2\). For each choice, we require
\(x_3\notin\{0,x_1,x_2\}\) and \(x_4\notin\{0,x_1,-x_2\}\).
Of the \((q-3)^2\) resulting pairs, \(q-4\) satisfy \(x_3=x_4\)
and another \(q-4\) satisfy \(x_3=-x_4\). By the finite field method,
\[
 \chi(\A(\Gamma),q)=(q-1)(q-3)\bigl((q-3)^2-2(q-4)\bigr)
 =(q-1)(q-3)(q^2-8q+17).
\]
Thus \(\A(\Gamma)\) is not free by Terao's factorization theorem.
Since switching preserves freeness, it follows by localization that
no switching of \(\Sigma\) contains an induced copy of \(\Gamma\).

Conversely, suppose these conditions hold. We proceed by induction on
\(n\), with the case \(n\le1\) immediate. Put
\(\widetilde\Sigma=(G^+\cup G^-,G^+\cap G^-,[n])\).
By \cite[Lemma~5.24]{TT}, \(\widetilde\Sigma\) is balanced chordal.
The three conditions are inherited by induced subgraphs.

If \(\widetilde\Sigma\) has a bias-simplicial vertex \(v\), then \(v\)
is bias-simplicial in \(\Sigma\) by \cite[Proposition~3.21]{TT}, since
\(\Sigma\) has no induced unbalanced triangle. By induction,
\(\A(\Sigma-v)\) is free, so \(\A(\Sigma)\) is free by Lemma~\ref{lem:vertex-free}.

Otherwise, put \(G=G^+\cup G^-\). If \(G\) is disconnected, take
\(S=\varnothing\). Suppose \(G\) is connected. If \(G\) were complete,
\cite[Proposition~6.5]{STT} would give a bias-simplicial
vertex of \(\widetilde\Sigma\), a contradiction. Hence
\cite[Lemma~6.9]{STT} gives a vertex separator \(S\)
of \(G\) such that \(\widetilde\Sigma[S]\) is full
(see also \cite[Proposition~6.26]{TT}). In either case, partition
\([n]\setminus S=W_1\sqcup W_2\) into two nonempty unions of
components of \(G-S\). Then \(\Sigma[S]\) is full and no link joins
\(W_1\) to \(W_2\).
By induction, \(\A(\Sigma[S\cup W_1])\) and
\(\A(\Sigma[S\cup W_2])\) are free. Lemma~\ref{lem:free-gluing}
completes the proof.
\end{proof}

To prove the necessity of condition~(2) of Theorem~\ref{thm:free},
we first show that every unlooped component of \(\Sigma_0\) is unbalanced,
has a full interface, and has no bias-simplicial vertex. We then determine
the structure of these components in Section~\ref{sec:loopless-classification}
according to whether they contain double supports.

\subsection{Reduction to unlooped components}\label{sec:balanced}

For \(X\subseteq[n]\) and \(v\in[n]\setminus X\), define the \emph{profile}
of \(v\) on \(X\) by
\[
 P_X(v)=\{(u,\sigma)\in X\times\{\pm1\}:uv\in E(G^\sigma)\}.
\]

Suppose that \(\A(\Sigma)\) is free. In each unlooped component,
we compare the profiles of its vertices on \(L\) and show that some
vertex \(v\) minimizing \(|P_L(v)|\) is bias-simplicial or lies on an
induced unbalanced cycle. We then study the links from
such cycles to the looped vertices to determine the interfaces of the
unlooped components of \(\Sigma_0\).

\begin{lemma}\label{lem:profile-contraction}
Suppose \(\A(\Sigma)\) is free. Let \(X\subseteq[n]\) and let
\(w_0,\ldots,w_d\), \(d\ge2\), be an induced path of positive single
links on unlooped vertices outside \(X\). Suppose each \(w_i\) is
bias-simplicial in \(\Sigma[X\cup\{w_i\}]\)~and
\[
 P_X(w_1)=\cdots=P_X(w_{d-1})=P\subseteq P_X(w_0)\cap P_X(w_d).
\]
Then \(P_X(w_0)\cap P_X(w_d)=P\) and
\(\A(\Sigma[X\cup\{w_0,w_d\}])\cup\{H_{w_0w_d}^{+}\}\) is free.
\end{lemma}

\begin{proof}
If \((u,\varepsilon)\in(P_X(w_0)\cap P_X(w_d))\setminus P\), the links
\(w_0u^\varepsilon,w_du^\varepsilon\) together with the path form a
balanced cycle. Since the path is induced, a balanced chord would have
to be \(w_iu^\varepsilon\) for some \(1\le i<d\). No such link exists
since \((u,\varepsilon)\notin P\), contrary to Lemma~\ref{lem:balancedchord}.
Thus \(P_X(w_0)\cap P_X(w_d)=P\).

We prove the second assertion by induction on the length \(d\) of the path.
Put \(\mathcal B=\A(\Sigma[X\cup\{w_0,\ldots,w_d\}])\) and
\(H=H_{w_0w_1}^+\). By localization, both \(\mathcal B\) and
\(\A(\Sigma[X])\) are free. To obtain the signed graph corresponding to
\(\mathcal B\setminus\{H\}\), we start with \(\Sigma[X]\) and add the
vertices \(w_0,w_d,w_{d-1},\ldots,w_1\) in this order, with their links
to the vertices already present except for \(w_0w_1^+\).
By hypothesis, \(w_0\) and \(w_d\) are bias-simplicial when added.
When we add \(w_i\) for \(1\le i<d\), its only neighbor outside \(X\)
is \(w_{i+1}\). Since \(P_X(w_i)=P\subseteq P_X(w_{i+1})\), the link
\(w_{i+1}u^\sigma\) is present whenever \(w_iu^\sigma\) is a link with
\(u\in X\). Together with the bias-simpliciality of \(w_i\) in
\(\Sigma[X\cup\{w_i\}]\), this implies that \(w_i\) is bias-simplicial
when added. Since \(\A(\Sigma[X])\) is free and each added vertex is
bias-simplicial in the resulting signed graph, Lemma~\ref{lem:vertex-free}
implies that the arrangement at each step is free. In particular,
\(\mathcal B\setminus\{H\}\) is free. Since \(\mathcal B\) is also
free, the restriction theorem \cite[Corollary~4.47]{OT} implies that
\(\mathcal B^H\) is free.

On \(H\), we have \(x_{w_1}=x_{w_0}\). Since
\(P_X(w_1)\subseteq P_X(w_0)\), taking
\((x_u)_{u\in X\cup\{w_0,w_2,\ldots,w_d\}}\) as coordinates on \(H\) gives
\[
 \mathcal B^H=
 \A(\Sigma[X\cup\{w_0,w_2,\ldots,w_d\}])\cup\{H_{w_0w_2}^+\}.
\]
If \(d=2\), this is the required arrangement. If \(d>2\), the resulting
signed graph contains the induced path \(w_0,w_2,\ldots,w_d\) of length
\(d-1\) consisting of positive single links. The subgraph on \(X\) is unchanged,
and each path vertex \(w_i\) has the same links to \(X\) as in \(\Sigma\).
Hence its profile is still \(P_X(w_i)\), and it remains bias-simplicial in
the subgraph induced by \(X\cup\{w_i\}\). The induction hypothesis completes
the proof.
\end{proof}

\begin{lemma}\label{lem:simple-local-profiles}
Suppose \(\A(\Sigma)\) is free. Let \(T\) be the vertex set of
an unlooped component with interface \(S\).
\begin{enumerate}
\item Every \(u\in T\) is bias-simplicial in \(\Sigma[S\cup\{u\}]\).
\item If \(u,v\in T\) are joined by a positive single link, then
\(P_L(u)\) and \(P_L(v)\) are comparable by inclusion.
\item Let \(w_0,\ldots,w_d\), \(d\ge2\), be an induced path of positive
single links in \(\Sigma[T]\) such that
\[
 P_L(w_1)=\cdots=P_L(w_{d-1})=P\subseteq P_L(w_0)\cap P_L(w_d).
\]
Then \(P=P_L(w_0)\) or \(P=P_L(w_d)\).
\end{enumerate}
\end{lemma}

\begin{proof}
All induced subgraphs of \(\Sigma\) give free arrangements by localization.
In each arrangement considered below, \(r\) and \(m\) denote its rank
and number of hyperplanes, respectively.

(1) Let \(u\in T\). Since \(u\) is unlooped and \(S\subseteq L\), it
suffices to show that \(st^{\alpha\beta}\) is a link whenever
\(us^\alpha,ut^\beta\) are links with distinct \(s,t\in S\).
Otherwise, switching at \(s,t\) if necessary, we may assume that
\(us^+,ut^+\) are present but \(st^+\) is absent. Let \(q\) be the number
of negative links in \(\Sigma[\{u,s,t\}]\). Its arrangement has
\(r=3\) and \(m=4+q\). Each negative link gives a line of size three
on its two endpoints, so these lines contribute \(q\) to \(\lambda_2\).
Each balanced triangle consists of \(st^-\), one of \(us^-,ut^-\),
and the positive link from \(u\) to the other vertex. If \(st^-\) is absent, then
\(\lambda_2=q<m-r=q+1\). If \(st^-\) is present, then
\(\lambda_2=q+(q-1)<2m-3r+1=2q\). Both contradict
Lemma~\ref{lem:linebound}.

(2) Let \(u,v\in T\) be joined by a positive single link.
They cannot be joined to any \(s\in S\) by single links of opposite
signs. Otherwise, up to switching at \(s\),
\(\Sigma[\{u,v,s\}]\) has precisely the links \(uv^+,us^+,vs^-\)
and a loop at \(s\). Its arrangement has \(r=3\), \(m=4\) and
\(\lambda_2=0<m-r\), contrary to Lemma~\ref{lem:linebound}.

Suppose \(P_L(u)\) and \(P_L(v)\) are incomparable. Choose
\((s,\alpha)\in P_L(u)\setminus P_L(v)\) and
\((t,\beta)\in P_L(v)\setminus P_L(u)\). If \(s=t\), the links to \(s\)
are single and have opposite signs, a contradiction. Thus \(s\ne t\).
Switching at \(s,t\) if necessary, we may assume that \(us^+,vt^+\)
are present but \(vs^+,ut^+\) are absent. By the preceding observation,
\(vs^-\) implies \(us^-\), and \(ut^-\) implies \(vt^-\).
If \(st^+\) were present, \(u,s,t,v,u\) would be a balanced cycle
without a balanced chord, contrary to Lemma~\ref{lem:balancedchord}.

Let \(q\) be the number of negative links in \(\Sigma[\{u,v,s,t\}]\)
and \(k\) the number of balanced triangles containing \(st^-\).
Its arrangement has \(r=4\) and \(m=5+q\). Each negative link other
than \(vs^-,ut^-\) gives a line of size three on its two endpoints,
while each of \(vs^-,ut^-\), if present, gives a balanced triangle
containing \(uv^+\). All other balanced triangles contain \(st^-\).
Thus \(\lambda_2=q+k\).

By Lemma~\ref{lem:linebound}, \(q+k\ge q+1\) and \(q+k\ge2q-1\),
so \(k\ge1\) and \(q\le k+1\). The only possible balanced triangles
containing \(st^-\) are \(\{us^+,ut^-,st^-\}\) and
\(\{vt^+,vs^-,st^-\}\). By the implications above, they require the
pairs of negative links \(ut^-,vt^-\) and \(vs^-,us^-\), respectively.
Counting these distinct negative links together with \(st^-\) gives
\(q\ge2k+1\), a contradiction to \(1\le k\) and \(q\le k+1\).

(3) Since \(P_L(v)=P_S(v)\) for \(v\in T\), (1) allows us to apply
Lemma~\ref{lem:profile-contraction} with \(X=S\). This gives
\(P_L(w_0)\cap P_L(w_d)=P\) and the freeness of
\[
 \A(\Sigma[S\cup\{w_0,w_d\}])\cup\{H_{w_0w_d}^{+}\}.
\]
In the corresponding signed graph, \(w_0,w_d\) are joined
by a positive single link and their profiles are unchanged.
By (2), the two profiles are comparable, so
\(P=P_L(w_0)\) or \(P=P_L(w_d)\).
\end{proof}

\begin{lemma}\label{lem:min-profile}
Suppose \(\A(\Sigma)\) is free and let \(T\) be the vertex set of an
unlooped component of \(\Sigma\). Then there is a vertex \(v\in T\) with
\(\abs{P_L(v)}=\min_{u\in T}\abs{P_L(u)}\) such that \(v\) is bias-simplicial
in \(\Sigma\) or lies on an induced unbalanced cycle of \(\Sigma[T]\).
\end{lemma}

\begin{proof}
Let \(W\) be the vertex set of a connected component of
\[
 \Sigma\left[\left\{u\in T:\abs{P_L(u)}=\min_{v\in T}\abs{P_L(v)}\right\}\right].
\]
We may assume that no induced unbalanced cycle of \(\Sigma[T]\) contains
a vertex of \(W\). Then no vertex of \(W\) has a double neighbor in \(T\),
and \(\Sigma[W]\) is balanced. Hence we may assume by switching that
all links in \(\Sigma[W]\) are positive. Switching preserves
freeness, profile sizes, bias-simpliciality and induced unbalanced cycles. By
Lemma~\ref{lem:simple-local-profiles}(2), \(P_L(u)=P_L(v)\) for adjacent vertices
\(u,v\in W\). Since \(\Sigma[W]\) is connected, write \(P\) for their common profile.

Let \(B\) be the set of vertices in \(T\setminus W\) adjacent to a vertex
of \(W\). If both signs occur among the links from \(b\in B\) to \(W\), take
a shortest path in \(\Sigma[W]\) whose endpoints are joined to \(b\) by
links of opposite signs. By minimality, the path is induced and none
of its internal vertices is adjacent to \(b\). The path together with
the two links to \(b\) forms an induced unbalanced cycle, a contradiction.
Thus, by switching at vertices of \(B\), we may assume that all links
between \(B\) and \(W\) are positive. By the choice of \(W\),
\(\abs{P_L(b)}>\abs{P}\) for every \(b\in B\). Lemma~\ref{lem:simple-local-profiles}(2)
gives \(P\subsetneq P_L(b)\) for every \(b\in B\).

We claim that \(G^+[B]\) is complete. Suppose \(bb'\notin E(G^+)\) for
distinct \(b,b'\in B\). A shortest \(b\)--\(b'\) path in
\(G^+[W\cup\{b,b'\}]\) has length at least two and all its internal
vertices lie in \(W\). If \(b,b'\) are joined by a negative link, the
path together with this link forms an induced unbalanced cycle meeting
\(W\), a contradiction.
Otherwise, the path is induced and contradicts Lemma~\ref{lem:simple-local-profiles}(3),
since \(P\subsetneq P_L(b)\) and \(P\subsetneq P_L(b')\).

By Lemma~\ref{lem:balancedchord}, \(G^+[W\cup B]\) is chordal. If it is complete,
every vertex of \(W\) is simplicial in it. Otherwise, by Dirac's theorem
\cite{Dirac}, it has two nonadjacent simplicial vertices, at least one
of which belongs to \(W\) since \(G^+[B]\) is complete. Thus there is a
simplicial vertex \(v\in W\) of \(G^+[W\cup B]\).

Since \(v\in W\), it has no loop and all its double neighbors belong to \(L\).
It remains to verify the first condition of bias-simpliciality. If \(u,w\)
are two distinct unlooped neighbors of \(v\), then \(vu^+,vw^+\) are single
links and \(uw^+\) is present by the simpliciality of \(v\) in
\(G^+[W\cup B]\). If \(u\) is an unlooped neighbor of \(v\) and \(vs^\sigma\)
is a link with \(s\in L\), then \((s,\sigma)\in P_L(v)\subseteq P_L(u)\)
since \(u\in W\cup B\). Thus \(us^\sigma\) is present. The case of two looped neighbors follows from
Lemma~\ref{lem:simple-local-profiles}(1). Hence \(v\) is bias-simplicial in
\(\Sigma\).
\end{proof}

To determine how unbalanced cycles are joined to looped vertices or to
other unbalanced cycles, we use the following lemma.

\begin{lemma}\label{lem:full-rank-contact}
Suppose \(\A(\Sigma)\) is free. Let \(X,Y\subseteq[n]\) be disjoint
sets such that \(\Sigma[X]\) and \(\Sigma[Y]\) are connected and unbalanced.
Suppose there is a path from a vertex of \(X\) to a vertex of \(Y\)
whose internal vertices are unlooped and lie outside \(X\cup Y\).
\begin{enumerate}
\item At least one vertex of \(X\) has a neighbor in \(Y\).
\item If \(\Sigma[X]\) is loopless and its links form an unbalanced cycle,
then every vertex of \(X\) has a neighbor in \(Y\).
\end{enumerate}
\end{lemma}

\begin{proof}
We first prove the following claim.

\smallskip
\noindent\textit{Claim.} Let \(Z_1,Z_2\subseteq[n]\) be such that both
\(\Sigma[Z_1]\) and \(\Sigma[Z_2]\) are connected and unbalanced. If no
link joins \(Z_1\setminus Z_2\) and \(Z_2\setminus Z_1\), then
\(\rk(\A(\Sigma[Z_1\cap Z_2]))=|Z_1\cap Z_2|\).

\begin{proof}[Proof of Claim]
\renewcommand{\qedsymbol}{\(\diamond\)}
Put \(F=\A(\Sigma[Z_1])\) and \(G=\A(\Sigma[Z_2])\). Then \(F,G\) are
flats of \(M(\Sigma[Z_1\cup Z_2])\). Since no link joins
\(Z_1\setminus Z_2\) and \(Z_2\setminus Z_1\), we have
\(F\cup G=\A(\Sigma[Z_1\cup Z_2])\). Moreover,
\(F\cap G=\A(\Sigma[Z_1\cap Z_2])\).
Since \(\A(\Sigma[Z_1\cup Z_2])\) is free by localization, it follows from
Liang and Wang \cite[Theorem~1.3(1)]{LW} that \(F\) and \(G\)
form a modular pair. Since every connected component of
\(\Sigma[Z_1\cup Z_2]\) is unbalanced, the rank formula gives
\begin{align*}
 \rk(\A(\Sigma[Z_1\cap Z_2]))
 &=\rk(F)+\rk(G)-\rk(F\cup G)\\
 &=|Z_1|+|Z_2|-|Z_1\cup Z_2|\\
 &=|Z_1\cap Z_2|.\qedhere
\end{align*}
\end{proof}

(1) Suppose no link joins \(X\) and \(Y\). Take a shortest path
\(w_0,\ldots,w_d\) satisfying the hypotheses, where \(w_0\in X\),
\(w_d\in Y\), and \(d\ge2\). Put \(Z_1=X\cup\{w_1\}\) and
\(Z_2=Y\cup\{w_1,\ldots,w_{d-1}\}\).
Both \(\Sigma[Z_1]\) and \(\Sigma[Z_2]\) are connected and unbalanced.
By the minimality of \(d\), no link joins \(Z_1\setminus Z_2\) and
\(Z_2\setminus Z_1\). Since \(Z_1\cap Z_2=\{w_1\}\), the claim gives
\(\rk(\A(\Sigma[\{w_1\}]))=1\), contrary to the absence of a loop at \(w_1\).

(2) Put \(D=\{x\in X:x\text{ has a neighbor in }Y\}\). By (1),
\(D\ne\varnothing\). Take \(Z_1=X\) and \(Z_2=Y\cup D\). Since every
vertex of \(D\) has a neighbor in \(Y\), \(\Sigma[Y\cup D]\) is connected.
It is also unbalanced since it contains the unbalanced subgraph
\(\Sigma[Y]\). Moreover, no link joins \(X\setminus D\) and \(Y\).
By the claim, \(\rk(\A(\Sigma[D]))=|D|\).
If \(D\ne X\), then \(\Sigma[D]\) is a nonempty loopless forest, so
\(\rk(\A(\Sigma[D]))<|D|\), a contradiction. Hence \(D=X\).
\end{proof}

\begin{lemma}\label{lem:cyclecollar}
Suppose \(\A(\Sigma)\) is free. Let \(T\) be the vertex set of an
unlooped component of \(\Sigma\) with interface \(S\), and let
\(W\subseteq T\) be the vertex set of an induced unbalanced cycle.
Then \(ws\) is a double support for all \(w\in W\) and \(s\in S\).
\end{lemma}

\begin{proof}
Fix \(s\in S\) and put \(\ell=|W|\). Since \(\Sigma[T]\) is connected
and \(s\) has a neighbor in \(T\), there is a path from \(W\) to \(s\)
whose internal vertices lie in \(T\setminus W\). Since \(s\) has a loop,
Lemma~\ref{lem:full-rank-contact}(2) implies that every vertex of \(W\)
is adjacent to \(s\).

Put \(\mathcal B=\A(\Sigma[W\cup\{s\}])\), and let \(D\subseteq W\) be
the set of double neighbors of \(s\) in \(W\). Write \(k=|D|\).
By localization, \(\mathcal B\) is free. By the rank formula,
\(\rk(\mathcal B)=\ell+1\), and \(|\mathcal B|=2\ell+k+1\).
Hence Lemma~\ref{lem:linebound} gives
\[
 \lambda_2(\mathcal B)\ge\ell+2k.
\]
By the description of lines in Section~\ref{sec:preliminaries}, the
lines contributing to \(\lambda_2(\mathcal B)\) are precisely the \(k\)
lines \(\{h_s,H_{sw}^{+},H_{sw}^{-}\}\), \(w\in D\), and those
corresponding to balanced triangles through \(s\). Each contributes one.

Suppose \(0<k<\ell\), and let \(q\) be the number of links of
\(\Sigma[D]\). Each of these \(q\) links belongs to exactly two balanced
triangles through \(s\), while each of the remaining \(\ell-q\) links of
\(\Sigma[W]\) belongs to at most one. Since \(\Sigma[D]\) is a forest on
\(k\) vertices, \(q\le k-1\). Thus
\[
 \lambda_2(\mathcal B)\le k+2q+(\ell-q)\le\ell+2k-1,
\]
a contradiction.

If \(k=0\), switch at vertices of \(W\) so that all links incident with
\(s\) in \(\Sigma[W\cup\{s\}]\) are positive. Since the cycle on \(W\) is
unbalanced, at least one of its links is negative. Hence at most
\(\ell-1\) balanced triangles contain \(s\), giving
\(\lambda_2(\mathcal B)\le\ell-1\), again a contradiction.
Therefore \(k=\ell\).
\end{proof}

\begin{proposition}\label{prop:unbalanced-saturation}
Suppose \(\A(\Sigma)\) is free. Let \(T\) be the vertex set of an
unlooped component of \(\Sigma\) with interface \(S\), and put
\(T_0=T\cap V(\Sigma_0)\). Then the following hold.
\begin{enumerate}
\item If \(\Sigma[T]\) is balanced, then \(T_0=\varnothing\).
\item If \(\Sigma[T]\) is unbalanced, then \(\Sigma[T_0]\) is an unbalanced
unlooped component of \(\Sigma_0\) with full interface \(S\) and has
no bias-simplicial vertex.
\end{enumerate}
\end{proposition}

\begin{proof}
At each step of the bias-simplicial reduction, the unlooped neighbors of
the deleted vertex are pairwise adjacent. Thus deleting such a vertex
preserves the connectivity of its unlooped component whenever the
remaining component is nonempty. Hence, if \(T_0\ne\varnothing\), then
\(\Sigma[T_0]\) is an unlooped component of \(\Sigma_0\).

By localization, \(\A(\Sigma_0)\) is free. Since no looped vertex is
deleted, \(P_L(u)\) is unchanged for every \(u\in T_0\).
As \(\Sigma_0\) has no unlooped bias-simplicial vertex,
Lemma~\ref{lem:min-profile} shows that if \(T_0\ne\varnothing\), then
some \(v\in T_0\) with \(|P_L(v)|=\min_{u\in T_0}|P_L(u)|\) lies on
an induced unbalanced cycle of \(\Sigma[T_0]\).

(1) Suppose \(\Sigma[T]\) is balanced. If \(T_0\ne\varnothing\), then
\(\Sigma[T_0]\) is balanced as an induced subgraph of \(\Sigma[T]\),
contrary to the existence of the above unbalanced cycle. Hence
\(T_0=\varnothing\).

(2) Suppose \(\Sigma[T]\) is unbalanced, and let \(W\subseteq T\) be the
vertex set of an induced unbalanced cycle. No vertex of \(\Sigma[W]\) is
bias-simplicial. Indeed, if \(|W|=2\), each vertex has an unlooped double
neighbor. If \(|W|\ge3\), the two cycle links incident with each vertex
have no balancing link, since the cycle is induced and unbalanced.
If a vertex of \(W\) is deleted in forming \(\Sigma_0\), consider the
first such vertex \(w\). Since \(\Sigma[W]\) is still an induced subgraph
at this step and bias-simpliciality is inherited by induced subgraphs,
\(w\) cannot be bias-simplicial in the current graph, a contradiction.
Thus \(W\subseteq T_0\), and \(\Sigma[T_0]\) is unbalanced.

By Lemma~\ref{lem:cyclecollar}, \(ws\) is a double support for all
\(w\in W\) and \(s\in S\). Since \(W\subseteq T_0\) and no looped
vertex is deleted, every vertex of \(S\) still has a neighbor in
\(T_0\). As deletion creates no links, the interface of \(\Sigma[T_0]\)
in \(\Sigma_0\) is still \(S\).

For the vertex \(v\) chosen above, Lemma~\ref{lem:cyclecollar} applied
to \(\Sigma_0\) gives \(P_L(v)=S\times\{\pm1\}\). Hence, for every
\(u\in T_0\),
\[
 2|S|=|P_L(v)|\le |P_L(u)|\le 2|S|.
\]
Thus \(P_L(u)=S\times\{\pm1\}\) for all \(u\in T_0\).
By Lemma~\ref{lem:simple-local-profiles}(1), \(v\) is bias-simplicial
in \(\Sigma_0[S\cup\{v\}]\). For any distinct \(s,t\in S\), the links
\(vs^+,vt^+,vt^-\) force both \(st^+\) and \(st^-\). Since
\(S\subseteq L\), \(\Sigma[S]\) is full. Therefore \(\Sigma[T_0]\)
has full interface \(S\).

Finally, suppose that \(u\in T_0\) is bias-simplicial in \(\Sigma[T_0]\).
Every neighbor of \(u\) in \(\Sigma_0\) belongs to \(T_0\cup S\).
Let \(ux^\sigma\) and \(uy^\tau\) be two links in \(\Sigma_0\) with
\(x\ne y\). If \(x,y\in T_0\), then \(xy^{\sigma\tau}\) is present
by the bias-simpliciality of \(u\) in \(\Sigma[T_0]\). Otherwise,
\(xy\) is a double support by the full interface condition. Moreover,
\(u\) has no double neighbor in \(T_0\), so every double neighbor of
\(u\) in \(\Sigma_0\) lies in \(S\subseteq L\). As \(u\) is unlooped,
it is bias-simplicial in \(\Sigma_0\), a contradiction.
\end{proof}

\subsection{Classification of unlooped components}\label{sec:loopless-classification}

Suppose that \(\A(\Sigma)\) is free. By
Proposition~\ref{prop:unbalanced-saturation}, every unlooped component of
\(\Sigma_0\) is unbalanced, has a full interface, and has no bias-simplicial
vertex. Its associated arrangement is free by localization. To complete the
proof of the necessity of Theorem~\ref{thm:free}(2), we determine the structure
of these components according to whether they contain double supports. In both
cases, we use the following lemma on vertex-disjoint unbalanced cycles.

\begin{lemma}\label{lem:twocycles}
Suppose \(\Sigma\) is loopless and \(\A(\Sigma)\) is free. Let \(X\) and
\(Y\) be the vertex sets of two vertex-disjoint unbalanced cycles in the
same connected component of \(\Sigma\). Then there exist \(x\in X\) and
\(y\in Y\) such that \(xy\) is a double support.
\end{lemma}

\begin{proof}
Replacing the two cycles by shortest unbalanced cycles in \(\Sigma[X]\)
and \(\Sigma[Y]\), respectively, we may assume that both are induced.
Since \(\Sigma\) is loopless and the cycles lie in the same connected
component, a shortest path joining \(X\) and \(Y\) has unlooped internal
vertices outside \(X\cup Y\). By Lemma~\ref{lem:full-rank-contact}(2)
applied in both directions, every vertex of \(X\) has a neighbor in \(Y\)
and vice versa.

Suppose no double support joins \(X\) and \(Y\), and let \(k\) be the
number of links between them. Put \(\mathcal B=\A(\Sigma[X\cup Y])\),
which is free by localization. The rank formula gives
\(r=\rk(\mathcal B)=|X|+|Y|\), and counting the links gives
\(m=|\mathcal B|=r+k\).
Since \(\Sigma[X\cup Y]\) is loopless, \(\lambda_2(\mathcal B)\) is the
number of balanced triangles in \(\Sigma[X\cup Y]\). Neither induced
unbalanced cycle contains a balanced triangle, so each balanced triangle
has either one vertex in \(X\) and two in \(Y\), or two in \(X\) and
one in \(Y\).

For \(v\in X\cup Y\), let \(d(v)\) be the number of its neighbors in the
other vertex set. Fix \(v\in X\) and put
\(N_Y(v)=\{y\in Y:vy\text{ is a support}\}\).
Then \(d(v)=|N_Y(v)|\ge1\). Since all supports between \(X\) and \(Y\)
are single, each link of \(\Sigma[N_Y(v)]\) gives at most one balanced
triangle with \(v\). If \(N_Y(v)\ne Y\), then \(\Sigma[N_Y(v)]\) is a
forest with at most \(d(v)-1\) links. If \(N_Y(v)=Y\), switch at vertices
of \(Y\) so that all links from \(v\) to \(Y\) are positive. The cycle on
\(Y\) remains unbalanced, so at least one of its links is negative and
cannot form a balanced triangle with \(v\). In either case, at most
\(d(v)-1\) balanced triangles have \(v\) as their only vertex in \(X\).
The same bound holds for balanced triangles having \(v\in Y\) as their
only vertex in \(Y\).

Since each balanced triangle is counted exactly once and
\(\sum_{v\in X\cup Y}d(v)=2k\), we have
\[
 \lambda_2(\mathcal B)\le\sum_{v\in X\cup Y}(d(v)-1)
 =2k-r<2m-3r+1,
\]
contrary to Lemma~\ref{lem:linebound}.
\end{proof}

\subsubsection{Components without double supports}\label{sec:simple}

For a loopless signed graph \(\Sigma\) without double supports, we use
Lemma~\ref{lem:twocycles} to show that if \(\A(\Sigma)\) is free, then
\(M(\Sigma)\) is regular. The classification of Liang and Wang
\cite[Theorem~1.1]{LW} then gives the supersolvability of \(\A(\Sigma)\).
If \(\Sigma\) is connected and unbalanced, we use
a modular coatom of \(M(\Sigma_0)\) to obtain a switching in which
the negative links form a star. Splitting its center gives a graph \(H\)
such that \(\Sigma_0\) is switching equivalent to \(\Sigma(D_\varnothing,H;p,m)\).

\begin{proposition}\label{prop:simple-loopless}
Let \(\Sigma\) be a loopless signed graph with no double supports. Then
the following conditions are equivalent.
\begin{enumerate}
\item \(\A(\Sigma)\) is free.
\item \(\A(\Sigma)\) is supersolvable.
\item \(\A(\Sigma)\) is factored.
\item \(M(\Sigma)\cong M(G)\) for a chordal simple graph \(G\), where
\(M(G)\) denotes the cycle matroid of \(G\).
\end{enumerate}
\end{proposition}

\begin{proof}
(1) \(\Rightarrow\) (4). By Lemma~\ref{lem:twocycles}, no connected
component of \(\Sigma\) contains two vertex-disjoint unbalanced cycles.

We show that \(M(\Sigma)\) is regular. Let \(C\) be a connected
component of \(\Sigma\) with vertex set \(V(C)\) and link set \(E(C)\).
For each \(i\in V(C)\), let \(\mathbf e_i\) be the corresponding standard
basis vector of \(\F_2^{V(C)}\). Let \(N_C\) be the matrix whose column
indexed by \(ij^\sigma\in E(C)\) is \(\mathbf e_i+\mathbf e_j\).
Define the row \(\varepsilon=(\varepsilon_e)_{e\in E(C)}\) by
\(\varepsilon_e=0\) if \(e\) is positive and \(\varepsilon_e=1\) otherwise. Put
\[
 Q_C=\begin{pmatrix}N_C\\ \varepsilon\end{pmatrix}.
\]

To show that \(Q_C\) represents \(M(C)\) over \(\F_2\), we compare their
rank functions. For \(F\subseteq E(C)\), let \(C_F\) be the signed graph
with vertex set \(V(C)\) and link set \(F\). Let \(c(F)\) and \(b(F)\)
denote the numbers of its connected components and balanced connected
components, respectively. Write \(Q_F\) for the submatrix of \(Q_C\)
consisting of the columns indexed by \(F\). By the rank formula
\eqref{eq:framerank}, it suffices to show that
\(\rk_{\F_2}(Q_F)=|V(C)|-b(F)\).

For \(\mathbf x=(x_i)_{i\in V(C)}\in\F_2^{V(C)}\) and \(t\in\F_2\),
the equation \(Q_F^{\mathsf T}\binom{\mathbf x}{t}=0\) is equivalent to
\[
 x_i+x_j=\varepsilon_{ij^\sigma}t,\qquad ij^\sigma\in F.
\]
The solutions with \(t=0\) form a subspace of dimension \(c(F)\), since
the coordinates \(x_i\) are constant on each connected component of
\(C_F\), with one free coordinate for each component. Since \(t\) is a
single scalar variable, the dimension of the solution space is at most
\(c(F)+1\).

If \(C_F\) is balanced, switching at a set \(U\subseteq V(C)\) makes all
its links positive. Thus a link is negative precisely when exactly one
of its endpoints lies in \(U\). Setting \(x_i=1\) for \(i\in U\) and
\(x_i=0\) otherwise gives a solution with \(t=1\). The existence of this
solution outside the subspace of solutions with \(t=0\) therefore gives
\(\dim\ker Q_F^{\mathsf T}=c(F)+1\).

If \(C_F\) is unbalanced, let \(Z\) be an unbalanced cycle of \(C_F\).
Summing the equations corresponding to the links of \(Z\) gives
\(0=\sum_{e\in E(Z)}\varepsilon_e t=t\), since each vertex of \(Z\)
occurs twice and the number of its negative links is odd. Thus every
solution has \(t=0\), and \(\dim\ker Q_F^{\mathsf T}=c(F)\).

If two connected components of \(C_F\) were unbalanced, they would
contain two vertex-disjoint unbalanced cycles of \(C\), contrary to
Lemma~\ref{lem:twocycles} and the absence of double supports.
Hence \(b(F)=c(F)\) if \(C_F\) is balanced and \(b(F)=c(F)-1\) otherwise.
In both cases, \(\dim\ker Q_F^{\mathsf T}=b(F)+1\). Since \(Q_F\) has
\(|V(C)|+1\) rows, rank--nullity and \eqref{eq:framerank} give
\[
 \rk_{\F_2}(Q_F)=|V(C)|+1-\dim\ker Q_F^{\mathsf T}
 =|V(C)|-b(F)=\rk_{M(C)}(F).
\]
Hence \(Q_C\) represents \(M(C)\) over \(\F_2\). Since \(M(\Sigma)\) is
the direct sum of the matroids \(M(C)\) over all connected components
\(C\) of \(\Sigma\), the block diagonal matrix with blocks \(Q_C\)
represents \(M(\Sigma)\) over \(\F_2\). Extending scalars gives a
representation over every field of characteristic two. By the rank
formula \eqref{eq:framerank}, \(M(\Sigma)\) is also representable over
every field of characteristic different from two. Thus \(M(\Sigma)\) is
regular.

By Liang and Wang \cite[Theorem~1.1]{LW}, \(M(\Sigma)\) is isomorphic
to the cycle matroid of a chordal simple graph.

(4) \(\Rightarrow\) (2). The cycle matroid of a chordal graph is
supersolvable, so \(\A(\Sigma)\) is supersolvable.

(2) \(\Rightarrow\) (3). Every supersolvable arrangement is factored.

(3) \(\Rightarrow\) (1). This follows from Liang, Wang, and Zhou
\cite[Corollary~1.2]{LWZsigned}.
\end{proof}

\begin{proposition}\label{prop:simple-negative-star}
Let \(\Sigma\) be a connected unbalanced loopless signed graph with no
double supports. Suppose that \(\A(\Sigma)\) is free. Then \(\Sigma_0\)
is switching equivalent to a signed graph \(\Sigma'=(G'^+,G'^-,\varnothing)\)
satisfying the following conditions.
\begin{enumerate}
\item \(G'^+\) is connected and chordal.
\item The negative links form a star with center \(a\), whose leaves
induce a complete subgraph of \(G'^+\).
\item \(\A(G'^+)\) is a modular coatom of \(M(\Sigma')\).
\end{enumerate}
\end{proposition}

\begin{proof}
By Proposition~\ref{prop:unbalanced-saturation}, \(\Sigma_0\) is connected
and unbalanced and has no bias-simplicial vertices. It is loopless and
has no double supports. Since \(\A(\Sigma_0)\) is free by localization,
it is supersolvable by Proposition~\ref{prop:simple-loopless}.

Put \(W=V(\Sigma_0)\), and let \(F\) be a modular coatom of \(M(\Sigma_0)\).
Write \(D=\A(\Sigma_0)\setminus F\). By the rank formula,
\(\rk(M(\Sigma_0))=|W|\) and \(\rk(F)=|W|-1\).
For any two distinct links \(e,f\in D\), put \(Q=\cl(\{e,f\})\).
Since \(F\) is a coatom and \(Q\not\subseteq F\), we have
\(\rk(F\vee Q)=|W|\). By modularity,
\[
 \rk(F\cap Q)=\rk(F)+2-\rk(F\vee Q)=1.
\]
Thus \(Q\) contains a link of \(F\). By the description of lines in
Section~\ref{sec:preliminaries}, \(e\) and \(f\) have a common endpoint,
and their balancing link belongs to \(F\).

If \(D\) contains two links \(au^\sigma,av^\tau\), then every link of \(D\)
not incident with \(a\) must join \(u\) and \(v\). However,
\(uv^{\sigma\tau}\in F\), and \(\Sigma_0\) has no double supports.
Hence all links of \(D\) are incident with \(a\). If \(D\) consists of
one link, choose either endpoint as \(a\). Thus \(D\) forms a star with
center \(a\) and leaf set \(N\).

Let \(\Sigma_F\) be the signed graph with vertex set \(W\) and link set \(F\).
Since \(\rk(F)=|W|-1\), the rank formula shows that \(\Sigma_F\) has exactly
one balanced connected component.

\smallskip
\noindent\textit{Claim.} The signed graph \(\Sigma_F\) is connected.

\begin{proof}[Proof of Claim]
\renewcommand{\qedsymbol}{\(\diamond\)}
Suppose otherwise. Since any two distinct vertices of \(N\) are joined
by a link of \(F\), all vertices of \(N\) lie in the same connected component
of \(\Sigma_F\). As \(\Sigma_0\) is connected and all links of \(D\) join
\(a\) to vertices of \(N\), \(\Sigma_F\) has exactly two connected components,
with \(a\) and \(N\) in different components. All links of \(D\) join these
two components, so both are induced subgraphs of \(\Sigma_0\). Let \(X\)
be the vertex set of the balanced component.

If \(X=\{a\}\), then all links incident with \(a\) belong to \(D\).
Since any two of them have a balancing link in \(F\), \(a\) is
bias-simplicial in \(\Sigma_0\), a contradiction.

Suppose \(X\ne\{a\}\). We show that \(\Sigma_0[X\cup\{a\}]\) is balanced.
This holds if \(a\in X\). If \(a\notin X\), then \(N\subseteq X\).
Switch so that all links of \(\Sigma_0[X]\) are positive. For any two
links of \(D\), their balancing link lies in \(\Sigma_0[X]\) and is
therefore positive. Hence all links of \(D\) have the same sign.
Switching at \(a\) if necessary makes all links of
\(\Sigma_0[X\cup\{a\}]\) positive.

By localization, \(\A(\Sigma_0[X\cup\{a\}])\) is free. Since this
signed graph is balanced, its underlying graph is chordal. It has at
least two vertices, so by Dirac's theorem \cite{Dirac}, it has a simplicial
vertex \(v\ne a\). Thus \(v\) is bias-simplicial in \(\Sigma_0[X\cup\{a\}]\).
Moreover, \(v\in X\setminus\{a\}\) has no neighbor outside \(X\cup\{a\}\).
Hence \(v\) is bias-simplicial in \(\Sigma_0\), a contradiction.
\end{proof}

By the claim, \(\Sigma_F\) is connected and hence balanced. Switch
\(\Sigma_0\) so that all links of \(F\) are positive, and denote the
resulting signed graph by \(\Sigma'=(G'^+,G'^-,\varnothing)\).
We identify the links before and after switching, which preserves
flats and their ranks. If a link \(e\in D\) were positive, then
\(F\cup\{e\}\) would be balanced and have rank \(|W|-1=\rk(F)\),
contrary to \(F\) being a flat. Thus \(F=\A(G'^+)\) and
\(D\) consists of all negative links of \(\Sigma'\).

Since \(\Sigma_F\) is connected, \(G'^+\) is connected. As \(F\) is a
localization of a free arrangement, \(G'^+\) is chordal. The negative links
form a star with center \(a\), and the balancing link of any two negative
links is a positive link between their leaves. Hence the leaves induce a
complete subgraph of \(G'^+\). Finally, \(\A(G'^+)=F\) is a modular coatom
of \(M(\Sigma')\).
\end{proof}

Let \(\Sigma'\) be the signed graph in Proposition~\ref{prop:simple-negative-star}.
Replace \(a\) by two nonadjacent vertices \(p,m\), joining \(p\) to the
positive neighbors of \(a\) and \(m\) to its negative neighbors, and retain
all other links as ordinary edges. Let \(H\) be the resulting simple graph.
Since \(H-m\cong G'^+\) and \(m\) is a simplicial vertex of \(H\), \(H\) is
chordal. As \(\Sigma'\) has no double supports, \(p\) and \(m\) have no
common neighbor in \(H\). By construction, \(\Sigma'=\Sigma(D_\varnothing,H;p,m)\).

\subsubsection{Components with double supports}\label{sec:double}

Let \(\Sigma\) be a connected loopless signed graph with at least one
double support. We first show that if \(\A(\Sigma)\) is free, then the
double supports form a connected threshold graph \(D\) on their endpoints.
If, in addition, \(\Sigma\) has no bias-simplicial vertex, we find a dominating
vertex \(a\) of \(D\) and put \(R=N_D(a)\). After a suitable switching,
\(P_R(w)=R\times\{+1\}\) for every vertex \(w\) without double neighbors.
We then delete \(R\) and split \(a\) into two nonadjacent vertices \(p,m\)
to obtain a chordal graph \(H\). With \(D_R=D[R]\), the original signed
graph \(\Sigma\) is switching equivalent to \(\Sigma(D_R,H;p,m)\).

\begin{proposition}\label{prop:double-core}
Suppose \(\Sigma\) is connected and loopless, \(\A(\Sigma)\) is free,
and \(\Sigma\) has at least one double support. Put \(C=\{v\in[n]:v\text{ has a double neighbor}\}\) and
\(W_0=[n]\setminus C\).
Let \(D\) be the simple graph on \(C\) whose edges are the double
supports of \(\Sigma\). Then the following hold.
\begin{enumerate}
\item \(D\) is a connected threshold graph, and every pair of distinct
vertices in \(C\) is a support.
\item There is a switching of \(\Sigma\) under which all links of
\(\Sigma[W_0]\) and all links on single supports of \(\Sigma[C]\) are
positive.
\item For every \(w\in W_0\), \(w\) is bias-simplicial in
\(\Sigma[C\cup\{w\}]\).
\end{enumerate}
\end{proposition}

\begin{proof}
(1) Recall that a simple graph is threshold if and only if it contains
no induced \(P_4\), \(C_4\), or \(2K_2\)~\cite{ChvatalHammer}.
By Lemma~\ref{lem:twocycles}, any two disjoint double supports
of \(\Sigma\) are joined by a double support, since \(\Sigma\) is connected
and each double support forms an unbalanced cycle of length two.
Thus \(D\) contains no induced \(2K_2\). By the definition of \(C\), every
connected component of \(D\) contains an edge. If \(D\) were disconnected,
two edges from distinct connected components would induce a \(2K_2\),
a contradiction.

For each induced signed graph considered below, let \(r,m,\lambda_2\)
denote the rank of the associated arrangement, the number of links,
and the number of balanced triangles, respectively. By localization
and Lemma~\ref{lem:linebound}, we have \(\lambda_2\ge m-r\) and
\(\lambda_2\ge 2m-3r+1\) whenever \(r\ge2\).

Let \(u,v,w\in C\) be distinct vertices with \(uv,vw\in E(D)\). If \(uw\)
is not a support, then \(\Sigma[\{u,v,w\}]\) has exactly four links
\(uv^+,uv^-,vw^+,vw^-\) and no triangles. Since this signed graph is
connected and unbalanced, the rank formula gives \(r=3\). Thus \(m=4\)
and \(\lambda_2=0\), contradicting \(\lambda_2\ge m-r\). Hence \(uw\)
is a support.

For the remaining counts, note that if \(uv,vw,uw\) are supports and
exactly \(j\ge1\) of them are double, then there are \(2^j\) triangles
on these three vertices. Replacing the chosen link on a fixed double
support by the other link reverses the sign of the triangle. Hence
exactly \(2^{j-1}\) of these triangles are balanced.

Suppose \(D\) contains an induced \(P_4\), with vertices
\(v_1,v_2,v_3,v_4\) in path order. By the preceding argument, \(v_1v_3\) and \(v_2v_4\) are single
supports. The pair \(v_1v_4\) is either a single support or not a support.
The induced signed graph on these four vertices is connected and
unbalanced, so \(r=4\).
The triples \(\{v_1,v_2,v_3\}\) and \(\{v_2,v_3,v_4\}\) each contain two
double supports and hence give two balanced triangles. If \(v_1v_4\)
is not a support, the other two triples give none, so
\((m,\lambda_2)=(8,4)\). Otherwise, each of the other two triples contains
one double support and gives one balanced triangle, so
\((m,\lambda_2)=(9,6)\). Both cases contradict \(\lambda_2\ge2m-11\) in
Lemma~\ref{lem:linebound}. Thus \(D\) has no induced \(P_4\).
Since \(D\) is connected, any two distinct vertices are adjacent
or have a common neighbor in \(D\); otherwise the first four vertices
of a shortest path would induce a \(P_4\). Hence every pair of distinct
vertices in \(C\) is a support of \(\Sigma\).

Suppose \(D\) contains an induced cycle \(C_4\). In the localization to its
four vertices, the four cycle supports are double and the two remaining
supports are single. Each triple contains exactly two double supports
and hence gives two balanced triangles. Thus \(r=4\), \(m=10\), and
\(\lambda_2=8\), again contradicting \(\lambda_2\ge2m-11\).
Since \(D\) has no induced \(P_4\), \(C_4\), or \(2K_2\), it is threshold.
In particular, \(D\) has a dominating vertex \(c\),
since the last vertex in a threshold construction of a connected
graph with at least two vertices must be dominating.

(2) If \(\Sigma[W_0]\) contains an unbalanced cycle, Lemma~\ref{lem:twocycles}
applied to this cycle and any double support on \(C\) implies that some
vertex of \(W_0\) has a double neighbor, a contradiction. Hence
\(\Sigma[W_0]\) is balanced.

By (1), the simple graph formed by the single supports on \(C\) is the
complement of \(D\), and hence is threshold and chordal. Suppose that
three single links on \(C\) form an unbalanced triangle. The dominating
vertex \(c\) of \(D\) lies outside this triangle and forms a double support
with each of its vertices. In the localization to these four vertices,
\(r=4\) and \(m=9\). Each of the three triples containing \(c\) gives two
balanced triangles, while the remaining triple gives none. Hence
\(\lambda_2=6<2m-11\), a contradiction to Lemma~\ref{lem:linebound}.
Thus every triangle of single links on \(C\) is balanced. Since the
simple graph of these supports is chordal, splitting a cycle along a
chord shows by induction that every cycle of single links is balanced.
As \(C\) and \(W_0\) are disjoint, we may switch on them independently
to make all single links within \(C\) and all links within \(W_0\) positive.

(3) Since switching preserves bias-simpliciality, use (2) to switch
the single links on \(C\) to positive, and fix
\(w\in W_0\). Since \(w\) has no loop or double neighbor, it suffices to
show that any two links from \(w\) to distinct vertices of \(C\) have a
balancing link. Suppose two such links, with endpoints \(u,v\in C\),
have no balancing link. By (1), \(uv\) is a support, which must be single
because a double support would provide the required balancing link.
Thus \(uv^+\) is present, and the links from \(w\) to \(u,v\) have opposite
signs. Switching at \(w\) if necessary, we may assume that they are
\(wu^+,wv^-\).

Since \(uv\notin E(D)\), the dominating vertex \(c\) is distinct from
\(u,v\), and both \(uc\) and \(vc\) are double supports. Since \(w\) has no
double neighbor, there is an \(\eta\in\{\pm1\}\) for which \(wc^\eta\)
is absent. The cycle \(w,u,c,v,w\) with links
\(wu^+,uc^\eta,cv^{-\eta},vw^-\) is balanced, since the product of the
four signs is \(1\). Its only possible balanced chords, \(wc^\eta\) and \(uv^-\), are absent. This contradicts
Lemma~\ref{lem:balancedchord}. Hence \(w\) is bias-simplicial in
\(\Sigma[C\cup\{w\}]\).
\end{proof}

In the following three lemmas, let \(\Sigma\) be a connected loopless
signed graph with at least one double support and use the notation
\(C,W_0,D\) of Proposition~\ref{prop:double-core}. If \(\A(\Sigma)\)
is free, fix a switching as in Proposition~\ref{prop:double-core}(2)
in which all single links within \(C\) and all links within \(W_0\)
are positive. All profiles in these lemmas are taken in this switching.
For \(w\in W_0\) and \(c\in C\), \(P_C(w)\) contains at most one of
\((c,+1)\) and \((c,-1)\), since \(w\) has no double neighbors.
We first compare the profiles of adjacent vertices in \(W_0\).

\begin{lemma}\label{lem:two-profiles}
Suppose that \(\A(\Sigma)\) is free. Let \(y,z\in W_0\) be adjacent. If \(P_C(y)\) and \(P_C(z)\) are
incomparable by inclusion, then \(|P_C(y)|=|P_C(z)|=|C|\) and
\[
 P_C(y)\setminus P_C(z)=\{(a,\sigma)\},\qquad
 P_C(z)\setminus P_C(y)=\{(a,-\sigma)\},
\]
where \(a\) is a dominating vertex of \(D\) and \(\sigma\in\{\pm1\}\).
\end{lemma}

\begin{proof}
Suppose \(P_C(y)\) and \(P_C(z)\) are incomparable. We first show that
\((a,\alpha)\in P_C(y)\setminus P_C(z)\) and
\((b,\beta)\in P_C(z)\setminus P_C(y)\) cannot occur with \(a\ne b\).
Suppose otherwise. If \(ab^{\alpha\beta}\) were a link, then
\(ya^\alpha,ab^{\alpha\beta},bz^\beta,zy^+\) would form a balanced cycle
whose only possible balanced chords, \(yb^\beta\) and \(za^\alpha\),
are absent by the choice of the two profile elements. This contradicts
Lemma~\ref{lem:balancedchord}. Hence \(ab^{\alpha\beta}\) is absent.

Let \(c\) be a dominating vertex of \(D\), which exists by
Proposition~\ref{prop:double-core}(1). As \(ab\notin E(D)\), we have
\(c\notin\{a,b\}\). If \((c,\gamma)\in P_C(y)\setminus P_C(z)\), then
applying the preceding four-cycle argument to \((c,\gamma)\) and
\((b,\beta)\) shows that \(cb^{\gamma\beta}\) is absent, contrary to
\(cb\in E(D)\). Similarly, \(P_C(z)\setminus P_C(y)\) contains no element
with first coordinate \(c\). Thus, for each \(\gamma\in\{\pm1\}\),
\((c,\gamma)\in P_C(y)\) if and only if \((c,\gamma)\in P_C(z)\).
As neither \(cy\) nor \(cz\) is a double support, we can choose
\(\eta\in\{\pm1\}\) such that \((c,\eta)\notin P_C(y)\cup P_C(z)\).
As \(ac,bc\in E(D)\), the links
\(ya^\alpha,ac^{\alpha\eta},cb^{\eta\beta},bz^\beta,zy^+\)
form a balanced cycle. Its only possible balanced chords are
\[
 yc^\eta,\quad zc^\eta,\quad yb^\beta,\quad za^\alpha,\quad ab^{\alpha\beta},
\]
all of which are absent. This contradicts Lemma~\ref{lem:balancedchord}.
Hence \(a=b\). As the two elements were chosen arbitrarily and each profile
contains at most one sign at each vertex, we obtain
\(P_C(y)\setminus P_C(z)=\{(a,\sigma)\}\) and
\(P_C(z)\setminus P_C(y)=\{(a,-\sigma)\}\) for some \(\sigma\in\{\pm1\}\).

Put \(\mathcal B=\A(\Sigma[C\cup\{y,z\}])\) and \(H=H_{yz}^+\).
Both \(\mathcal B\) and \(\A(\Sigma[C])\) are free by localization.
The deletion \(\mathcal B\setminus\{H\}\) is obtained from
\(\A(\Sigma[C])\) by adding \(y\) and \(z\) with their links to \(C\).
By Proposition~\ref{prop:double-core}(3), each is bias-simplicial when
added, so Lemma~\ref{lem:vertex-free} gives freeness of the deletion.
The restriction theorem therefore implies that \(\mathcal B^H\) is free.

Let \(\Sigma'\) be obtained from \(\Sigma[C\cup\{y,z\}]\) by deleting
\(yz^+\) and identifying \(y\) and \(z\) to form a vertex \(w\). If two links
of the same sign acquire the same endpoints, retain just one of them.
Taking \(x_w=x_y=x_z\) on \(H\), we have \(\A(\Sigma')=\mathcal B^H\).
Hence \(\A(\Sigma')\) is free.
Moreover, \(\Sigma'[C]=\Sigma[C]\) and the profile of \(w\) on \(C\)
is \(P_C(y)\cup P_C(z)\). In particular, the links \(ya^\sigma\) and
\(za^{-\sigma}\) give a double support \(wa\) in \(\Sigma'\).

The connectedness of \(D\) and the double support \(wa\) imply that
\(\Sigma'\) is connected, and every vertex of \(\Sigma'\) has a double
neighbor. By Proposition~\ref{prop:double-core}(1), \(wb\) is a support
of \(\Sigma'\) for every \(b\in C\). For each \(b\in C\setminus\{a\}\),
the two profiles differ only at \(a\), so
\((b,\tau)\in P_C(y)\cap P_C(z)\) for some \(\tau\in\{\pm1\}\).
Together with \((a,\sigma)\in P_C(y)\) and \((a,-\sigma)\in P_C(z)\),
this gives \(|P_C(y)|=|P_C(z)|=|C|\).

Let \(b\in C\setminus\{a\}\) and take \((b,\tau)\in P_C(y)\cap P_C(z)\).
By Proposition~\ref{prop:double-core}(3), \(y\) is bias-simplicial in
\(\Sigma[C\cup\{y\}]\), so the links \(ya^\sigma\) and \(yb^\tau\) have
the balancing link \(ab^{\sigma\tau}\). Similarly, the bias-simpliciality
of \(z\) in \(\Sigma[C\cup\{z\}]\) gives the balancing link
\(ab^{-\sigma\tau}\) for \(za^{-\sigma}\) and \(zb^\tau\).
Thus \(ab\in E(D)\) for every \(b\in C\setminus\{a\}\), and hence
\(a\) is a dominating vertex of \(D\).
\end{proof}

Lemma~\ref{lem:profile-contraction} extends this result to the endpoints
of certain induced paths in \(\Sigma[W_0]\).

\begin{lemma}\label{lem:plateau-double}
Suppose that \(\A(\Sigma)\) is free. Let \(w_0,\ldots,w_d\), \(d\ge2\), be an induced path in
\(\Sigma[W_0]\) such that
\[
 P_C(w_1)=\cdots=P_C(w_{d-1})=P,\qquad
 P\subsetneq P_C(w_0),\quad P\subsetneq P_C(w_d).
\]
Then \(|P|=|C|-1\), \(P_C(w_0)=P\cup\{(a,\sigma)\}\) and
\(P_C(w_d)=P\cup\{(a,-\sigma)\}\), where \(a\) is a dominating vertex
of \(D\) and \(\sigma\in\{\pm1\}\).
\end{lemma}

\begin{proof}
By our choice of switching and the definition of \(W_0\), the path consists
of positive single links. Moreover, each \(w_i\) is bias-simplicial in
\(\Sigma[C\cup\{w_i\}]\) by Proposition~\ref{prop:double-core}(3).
Let \(\Sigma'\) be the signed graph obtained from
\(\Sigma[C\cup\{w_0,w_d\}]\) by adding the link \(w_0w_d^+\).
Applying Lemma~\ref{lem:profile-contraction} with \(X=C\), we obtain
\(P_C(w_0)\cap P_C(w_d)=P\) and the freeness of \(\A(\Sigma')\).

Since \(D\) is connected and both endpoints have neighbors in \(C\),
\(\Sigma'\) is connected. The double supports of \(\Sigma'\) are exactly
those of \(\Sigma\), so \(C,D\) and the profiles of \(w_0,w_d\) on \(C\)
remain unchanged. As \(P=P_C(w_0)\cap P_C(w_d)\) is a proper subset of
both profiles, they are incomparable. Applying Lemma~\ref{lem:two-profiles}
to \(\Sigma'\) gives \(|P_C(w_0)|=|P_C(w_d)|=|C|\),
\(P_C(w_0)\setminus P=\{(a,\sigma)\}\) and
\(P_C(w_d)\setminus P=\{(a,-\sigma)\}\), where \(a\) is a dominating
vertex of \(D\) and \(\sigma\in\{\pm1\}\). Hence \(|P|=|C|-1\), as required.
\end{proof}

Let \(a\) be a dominating vertex of \(D\). An induced path
\(w_0,\ldots,w_d\) in \(\Sigma[W_0]\), \(d\ge1\), is called a
\emph{witness} at \(a\) if there exist a set
\(P\subseteq(C\setminus\{a\})\times\{\pm1\}\) with
\(|P|=|C|-1\) and a sign \(\sigma\in\{\pm1\}\) such that
\[
 P_C(w_0)=P\cup\{(a,\sigma)\},\qquad
 P_C(w_d)=P\cup\{(a,-\sigma)\},
\]
and \(P_C(w_i)=P\) for \(1\le i<d\).

\begin{lemma}\label{lem:one-witness-root}
Suppose that \(\A(\Sigma)\) is free. Let \(w_0,\ldots,w_d\) and
\(v_0,\ldots,v_e\) be witnesses at \(a\) and \(b\), respectively.
Then \(a=b\) and \(P_{C\setminus\{a\}}(w_0)=P_{C\setminus\{a\}}(v_0)\).
\end{lemma}

\begin{proof}
Suppose \(a\ne b\). Both are dominating vertices of \(D\), so \(ab\)
is a double support. Consider the connected component of
\(\Sigma[\{a,b\}\cup W_0]\) containing \(a,b\). By the definition of a
witness, every vertex of a witness at \(a\) is adjacent to every vertex
of \(C\setminus\{a\}\), in particular to \(b\). Similarly, every vertex
of a witness at \(b\) is adjacent to \(a\). Thus both witnesses remain in this component,
and the vertices with double neighbors are precisely \(a,b\).
The component has a free arrangement by localization. In this component,
with profiles taken on \(\{a,b\}\), choose a pair of witnesses, one at
\(a\) and one at \(b\), with minimum total length. Among all such pairs,
choose one with a common endpoint if possible.

Let \(u_0,\ldots,u_s\) and \(z_0,\ldots,z_t\) be the chosen witnesses at
\(a\) and \(b\), respectively. Let \(\alpha\) be the common sign of the
links from \(a\) to the second path and \(\beta\) that of the links from
\(b\) to the first. Reversing either path if necessary, we may assume that
\[
 P_{\{a,b\}}(u_0)=Q_a,\quad P_{\{a,b\}}(z_0)=Q_b,\quad
 P_{\{a,b\}}(u_s)=P_{\{a,b\}}(z_t)=Q,
\]
where
\[
 Q=\{(a,\alpha),(b,\beta)\},\quad
 Q_a=\{(a,-\alpha),(b,\beta)\},\quad
 Q_b=\{(a,\alpha),(b,-\beta)\}.
\]
Moreover,
\(P_{\{a,b\}}(u_i)=\{(b,\beta)\}\) for \(1\le i<s\) and
\(P_{\{a,b\}}(z_j)=\{(a,\alpha)\}\) for \(1\le j<t\).
Hence any common vertex of the two paths must be \(u_s=z_t\).
Figure~\ref{fig:witness-replacement}(a) illustrates the two witnesses
and the profiles of their vertices.

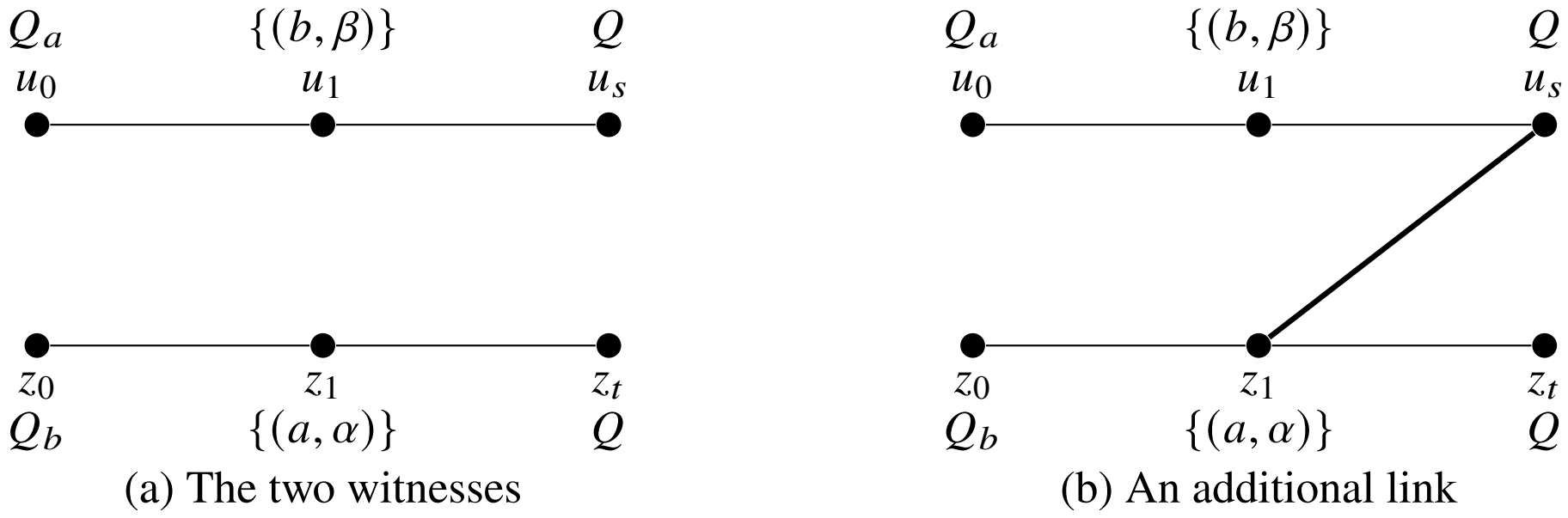
\begin{figure}[!htbp]
\centering
\begin{tikzpicture}[x=1cm,y=1cm]
  \begin{scope}
    \node[signed vertex] (u0) at (0,1.7) {};
    \node[signed vertex] (u1) at (2.2,1.7) {};
    \node[signed vertex] (u2) at (4.4,1.7) {};
    \node[signed vertex] (z0) at (0,0) {};
    \node[signed vertex] (z1) at (2.2,0) {};
    \node[signed vertex] (z2) at (4.4,0) {};
    \draw (u0)--(u1)--(u2) (z0)--(z1)--(z2);
    \foreach \v/\name/\prof in {u0/u_0/Q_a,u1/u_1/{\{(b,\beta)\}},u2/u_s/Q}
      {\node[above=2pt,font=\small,align=center] at (\v) {\(\prof\)\\[-1pt]\(\name\)};}
    \foreach \v/\name/\prof in {z0/z_0/Q_b,z1/z_1/{\{(a,\alpha)\}},z2/z_t/Q}
      {\node[below=2pt,font=\small,align=center] at (\v) {\(\name\)\\[-1pt]\(\prof\)};}
    \node[font=\small] at (2.2,-1.12) {(a) The two witnesses};
  \end{scope}
  \begin{scope}[xshift=7.2cm]
    \node[signed vertex] (U0) at (0,1.7) {};
    \node[signed vertex] (U1) at (2.2,1.7) {};
    \node[signed vertex] (U2) at (4.4,1.7) {};
    \node[signed vertex] (Z0) at (0,0) {};
    \node[signed vertex] (Z1) at (2.2,0) {};
    \node[signed vertex] (Z2) at (4.4,0) {};
    \draw (U0)--(U1)--(U2) (Z0)--(Z1)--(Z2);
    \draw[very thick] (Z1)--(U2);
    \foreach \v/\name/\prof in {U0/u_0/Q_a,U1/u_1/{\{(b,\beta)\}},U2/u_s/Q}
      {\node[above=2pt,font=\small,align=center] at (\v) {\(\prof\)\\[-1pt]\(\name\)};}
    \foreach \v/\name/\prof in {Z0/z_0/Q_b,Z1/z_1/{\{(a,\alpha)\}},Z2/z_t/Q}
      {\node[below=2pt,font=\small,align=center] at (\v) {\(\name\)\\[-1pt]\(\prof\)};}
    \node[font=\small] at (2.2,-1.12) {(b) An additional link};
  \end{scope}
\end{tikzpicture}
\caption{Two disjoint witnesses and their profiles when \(s=t=2\).
In (b), if \(z_1\) is the first neighbor of \(u_s\) on the second path,
then \(z_0,z_1,u_s\) is a new witness at \(b\) of the same length,
sharing the endpoint \(u_s\) with the first witness.}
\label{fig:witness-replacement}
\end{figure}

For \(0\le i<s\) and \(0\le j<t\), the profiles of \(u_i,z_j\) on
\(\{a,b\}\) are incomparable. If \(i>0\) or \(j>0\), at least one of
these profiles has size one. If \(i=j=0\), the profiles \(Q_a,Q_b\)
differ in sign at both \(a\) and \(b\). Hence \(u_i\) and \(z_j\) are
nonadjacent by Lemma~\ref{lem:two-profiles}.

Suppose \(u_s\ne z_t\) and \(u_s\) has a neighbor on
\(z_0,\ldots,z_{t-1}\). Let \(j\) be the least index of such a neighbor.
Then \(z_0,\ldots,z_j,u_s\) is an induced path and, from its profiles
on \(\{a,b\}\), a witness at \(b\). Its length is \(j+1\le t\).
If \(j+1<t\), the new pair has smaller total length. If \(j+1=t\),
the total length is unchanged, and the two paths share \(u_s\)
(as in Figure~\ref{fig:witness-replacement}(b)). Both cases contradict
our choice of witnesses. Similarly, \(z_t\) has no neighbor on
\(u_0,\ldots,u_{s-1}\) when \(u_s\ne z_t\). Thus, if the two paths
share an endpoint, there are no additional links between their vertices.
If they are disjoint, the only possible link between them is \(u_sz_t^+\).
The three possible cases are shown in Figure~\ref{fig:witness-pairs}.

Localize to the vertices of the two paths together with \(a,b\).
Let \(N\) and \(f\) be the numbers of distinct vertices and distinct
endpoints of the two paths, respectively, and let \(k=1\) if
\(u_s\ne z_t\) and \(u_sz_t^+\) is a link, and \(k=0\) otherwise.
The two paths have \(N-f=(s-1)+(t-1)\) internal vertices in total
and hence contain \(N+2-f\) path links.

The induced signed graph is connected and unbalanced.
There are two links on \(ab\), \(N+f\) links from the path vertices
to \(\{a,b\}\), and \(N+2-f+k\) links among the path vertices.
Each endpoint gives exactly one balanced triangle with \(a,b\),
and each path link gives exactly one balanced triangle with a vertex
of \(\{a,b\}\), namely the vertex at which both ends of the link have
the same sign. Each additional link gives two such balanced triangles,
since both of its endpoints have profile \(Q\). There are no triangles
consisting solely of path vertices. Thus \(r=N+2\) by the rank formula
and \(m=2+(N+f)+(N+2-f)+k=2N+4+k\). Moreover, by the interpretation
of \(\lambda_2\) for loopless signed graphs,
\[
 \lambda_2=f+(N+2-f)+2k=N+2+2k<2m-3r+1.
\]
This contradicts Lemma~\ref{lem:linebound}. Hence \(a=b\).

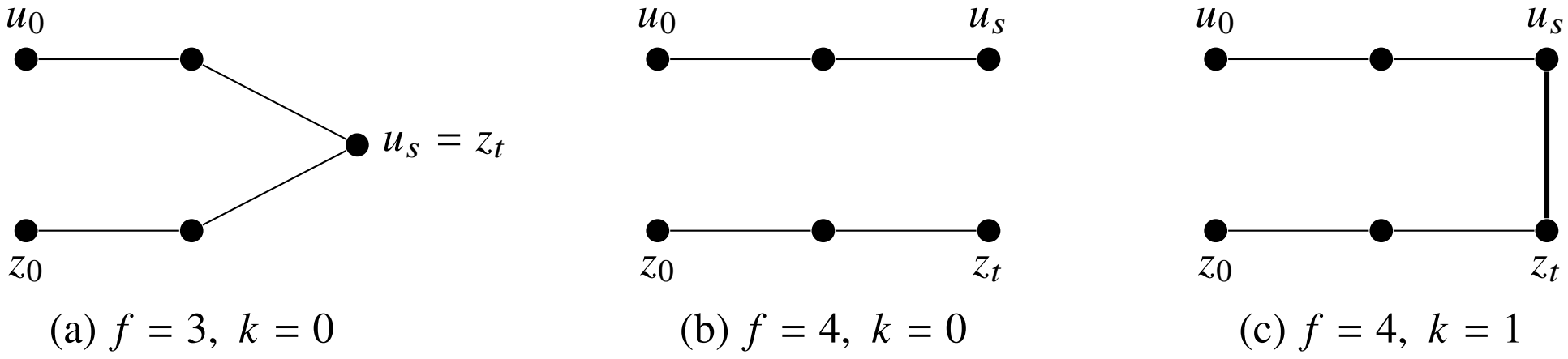
\begin{figure}[!htbp]
\centering
\begin{tikzpicture}[x=1cm,y=1cm]
  \begin{scope}
    \node[signed vertex,label=above:{$u_0$}] (u0) at (0,1.4) {};
    \node[signed vertex] (u1) at (1.35,1.4) {};
    \node[signed vertex,label=right:{$u_s=z_t$}] (q) at (2.7,.7) {};
    \node[signed vertex,label=below:{$z_0$}] (z0) at (0,0) {};
    \node[signed vertex] (z1) at (1.35,0) {};
    \draw (u0)--(u1)--(q)--(z1)--(z0);
    \node[font=\small] at (1.35,-.83) {(a) \(f=3,\ k=0\)};
  \end{scope}
  \begin{scope}[xshift=5.15cm]
    \node[signed vertex,label=above:{$u_0$}] (u0) at (0,1.4) {};
    \node[signed vertex] (u1) at (1.35,1.4) {};
    \node[signed vertex,label=above:{$u_s$}] (us) at (2.7,1.4) {};
    \node[signed vertex,label=below:{$z_0$}] (z0) at (0,0) {};
    \node[signed vertex] (z1) at (1.35,0) {};
    \node[signed vertex,label=below:{$z_t$}] (zt) at (2.7,0) {};
    \draw (u0)--(u1)--(us) (z0)--(z1)--(zt);
    \node[font=\small] at (1.35,-.83) {(b) \(f=4,\ k=0\)};
  \end{scope}
  \begin{scope}[xshift=9.7cm]
    \node[signed vertex,label=above:{$u_0$}] (u0) at (0,1.4) {};
    \node[signed vertex] (u1) at (1.35,1.4) {};
    \node[signed vertex,label=above:{$u_s$}] (us) at (2.7,1.4) {};
    \node[signed vertex,label=below:{$z_0$}] (z0) at (0,0) {};
    \node[signed vertex] (z1) at (1.35,0) {};
    \node[signed vertex,label=below:{$z_t$}] (zt) at (2.7,0) {};
    \draw (u0)--(u1)--(us) (z0)--(z1)--(zt);
    \draw[very thick] (us)--(zt);
    \node[font=\small] at (1.35,-.83) {(c) \(f=4,\ k=1\)};
  \end{scope}
\end{tikzpicture}
\caption{The three possibilities for the links among the vertices of the
chosen witnesses. Each path is illustrated with one internal vertex.
The vertices \(a,b\) and their incident links are omitted.}
\label{fig:witness-pairs}
\end{figure}

Return to the original signed graph and the witnesses in the
statement. Put \(R=C\setminus\{a\}\). Suppose \(P_R(w_0)\ne P_R(v_0)\).
By the definition of a witness, all vertices of each path have the
same profile on \(R\), containing one sign at every vertex of \(R\).
Thus for some \(c\in R\) and \(\tau\in\{\pm1\}\),
\((c,\tau)\in P_R(w_0)\) and \((c,-\tau)\in P_R(v_0)\).
In particular, the paths are disjoint. If a vertex of one path were
adjacent to a vertex of the other, their profiles on \(C\) would be
incomparable and would differ at \(c\). By Lemma~\ref{lem:two-profiles},
the joining link would be a witness at \(c\ne a\), contrary to the
preceding conclusion.
Consequently, the induced signed graph on
\(\{a,w_0,\ldots,w_d,v_0,\ldots,v_e\}\) consists of two unbalanced cycles
meeting only at \(a\), each formed by a witness and its two endpoint
links to \(a\). It is connected and unbalanced, with \(d+e+3\) vertices,
\(d+e+4\) links and no balanced triangles. Hence \(r=d+e+3\),
\(m=r+1\) and \(\lambda_2=0\), contrary to \(\lambda_2\ge m-r\) in
Lemma~\ref{lem:linebound}. Thus \(P_R(w_0)=P_R(v_0)\).
\end{proof}

Before completing the classification, we determine when the arrangement
of \(\Sigma(D_R,H;p,m)\) is free and compute its characteristic polynomial.
Let \(\mathcal Q_R\) be the arrangement of the signed graph
\((K_R,D_R,R)\) in \(\K^R\), and let \(\A(H)\) be the graphic arrangement
of \(H\) in \(\K^{V(H)}\).

\begin{proposition}\label{prop:threshold}
The arrangement \(\A(\Sigma(D_R,H;p,m))\) is free if and only if \(H\)
is chordal. Moreover,
\begin{equation}\label{eq:threshold}
 \chi(\A(\Sigma(D_R,H;p,m)),t)=\chi(\mathcal Q_R,t)
 \frac{\chi(\A(H),t-|R|)}{t-|R|}.
\end{equation}
\end{proposition}

\begin{proof}
Suppose first that \(\A(\Sigma(D_R,H;p,m))\) is free.
Put \(\Sigma'=\Sigma(D_\varnothing,H;p,m)\), and let \(a\) be the vertex
obtained by identifying \(p,m\). This is the pinch operation on \(H\)
\cite[Section~2(4)]{CDFP}. By localization to the vertices outside \(R\),
\(\A(\Sigma')\) is free.

In the graphic arrangement of \(H\), make the change of coordinates
\[
 y_p=x_a+x_0,\qquad y_m=-x_a+x_0,\qquad
 y_v=x_v+x_0\quad(v\in V(H)\setminus\{p,m\}).
\]
This change is invertible since \(\operatorname{char}\K\ne2\).
For \(u,v\in V(H)\setminus\{p,m\}\), the defining forms
\(y_u-y_v\), \(y_p-y_v\) and \(y_m-y_v\) become
\(x_u-x_v\), \(x_a-x_v\) and \(-x_a-x_v\), respectively.
By the construction of \(\Sigma'\), these are precisely the defining
forms of \(\A(\Sigma')\) up to sign. None involves \(x_0\), so the graphic
arrangement of \(H\) is isomorphic to the product of \(\A(\Sigma')\)
and the empty one-dimensional arrangement. Hence the graphic arrangement
of \(H\) is free, and \(H\) is chordal.

In a threshold construction of \(D_R\), an isolated addition gives a
bias-simplicial looped vertex of the signed graph defining \(\mathcal Q_R\),
whereas a dominating addition gives a looped vertex with double supports
to all preceding vertices. Hence \(\mathcal Q_R\) is free by
Lemmas~\ref{lem:vertex-free} and~\ref{lem:universal}.

Put \(r=|R|\) and \(\mathcal B=\A(\Sigma(D_R,H;p,m))\).
We induct on \(|E(D_R)|\) to prove \eqref{eq:threshold} for every \(H\)
and to show that \(\mathcal B\) is free whenever \(H\) is chordal.
If \(D_R\) is edgeless, Lemma~\ref{lem:vertex-free} gives
\(\exps(\mathcal Q_R)=\{1,\ldots,r\}\), and hence
\(\chi(\mathcal Q_R,t)=\prod_{i=1}^{r}(t-i)\).
Extending the preceding change of coordinates by \(y_v=x_v+x_0\) for
\(v\in R\) identifies \(\A(K_R*H)\) with the product of \(\mathcal B\)
and the empty one-dimensional arrangement.
The characteristic polynomial of a graphic arrangement is the
chromatic polynomial of its graph. Choosing distinct colors on \(R\)
and then coloring \(H\) with the remaining colors gives
\[
 \chi(\A(K_R*H),t)=\prod_{i=0}^{r-1}(t-i)\,\chi(\A(H),t-r).
\]
Here the product is empty for \(r=0\). Dividing by \(t\) gives
\eqref{eq:threshold}. If \(H\) is chordal, a perfect elimination order
of \(H\) followed by the vertices of \(R\) is a perfect elimination
order of \(K_R*H\). Thus \(\A(K_R*H)\), and hence \(\mathcal B\), is free.

Suppose \(D_R\) has an edge. In a threshold construction of \(D_R\),
let \(b\) be the first vertex whose addition creates an edge. Then \(b\)
is adjacent to every preceding vertex, and no two preceding vertices
are adjacent. Choose one of these vertices \(c\) and move it to immediately
after \(b\) as an isolated addition. This removes only the edge \(bc\),
so \(D_R-bc\) is threshold.
Let \((\mathcal B,\mathcal B',\mathcal B'')\) and
\((\mathcal Q_R,\mathcal Q',\mathcal Q'')\) be the deletion--restriction
triples with respect to \(H_{bc}^-\). The deletion \(\mathcal B'\) is
\(\A(\Sigma(D_R-bc,H;p,m))\), and \(\mathcal Q'\) is the arrangement
of \((K_R,D_R-bc,R)\).
Put \(R'=R\setminus\{b,c\}\). On \(H_{bc}^-\), write \(x_b=-x_c=x_z\).
The link \(bc^+\) gives the coordinate hyperplane \(x_z=0\), and the
positive links from \(b,c\) to each remaining vertex \(v\) give both
hyperplanes \(x_z-x_v=0\) and \(x_z+x_v=0\).
All other hyperplanes involving \(b,c\) yield no further hyperplanes.
Consequently, \(\mathcal B''\) and \(\mathcal Q''\) are obtained from
\(\A(\Sigma(D_R[R'],H;p,m))\) and \(\mathcal Q_{R'}\), respectively,
by adjoining a looped vertex with double supports to every existing
vertex, where \(\mathcal Q_{R'}=\A(K_{R'},D_R[R'],R')\).
Both \(D_R-bc\) and \(D_R[R']\) are threshold graphs with fewer edges
than \(D_R\). By induction,
\(\chi(\mathcal B',t)=\chi(\mathcal Q',t)\chi(\A(H),t-r)/(t-r)\).
By Lemma~\ref{lem:universal}(2) and induction,
\[
 \chi(\mathcal B'',t)=(t-1)\chi(\mathcal Q_{R'},t-2)
 \frac{\chi(\A(H),t-r)}{t-r}
 =\chi(\mathcal Q'',t)\frac{\chi(\A(H),t-r)}{t-r}.
\]
The deletion--restriction formula gives
\(\chi(\mathcal B,t)=\chi(\mathcal B',t)-\chi(\mathcal B'',t)\) and
\(\chi(\mathcal Q_R,t)=\chi(\mathcal Q',t)-\chi(\mathcal Q'',t)\).
Substituting the two polynomial identities gives \eqref{eq:threshold}.
Now assume that \(H\) is chordal. By induction and
Lemma~\ref{lem:universal}(1), \(\mathcal B'\) and \(\mathcal B''\) are free.
Since \(\mathcal Q_R\) and \(\mathcal Q'\) are free, the restriction
theorem gives freeness of \(\mathcal Q''\) and
\(\exps(\mathcal Q'')\subseteq\exps(\mathcal Q')\).
By Terao's factorization theorem,
\(\chi(\mathcal Q'',t)\mid\chi(\mathcal Q',t)\).
The polynomial identities above give
\(\chi(\mathcal B'',t)\mid\chi(\mathcal B',t)\), hence
\(\exps(\mathcal B'')\subseteq\exps(\mathcal B')\).
The addition--deletion theorem gives freeness of \(\mathcal B\).
\end{proof}

\begin{proposition}\label{prop:double-model}
Let \(\Sigma\) be a connected loopless signed graph with at least one
double support and no bias-simplicial vertex. Suppose that
\(\A(\Sigma)\) is free. Then \(\Sigma\) is switching equivalent to
\(\Sigma(D_R,H;p,m)\), where \(D_R\) is a threshold graph on a nonempty
set \(R\) and \(H\) is a chordal graph in which \(p,m\) have no common
neighbor.
\end{proposition}

\begin{proof}
Use the notation \(C,W_0,D\) of Proposition~\ref{prop:double-core}
and the switching described after it.
If witnesses exist, choose a witness \(w_0,\ldots,w_d\) at \(a\), put
\(R=C\setminus\{a\}\), and let \(W_1=\{w\in W_0:P_R(w)=P_R(w_0)\}\).
Otherwise, choose any dominating vertex \(a\) of \(D\), put
\(R=C\setminus\{a\}\), and set \(W_1=\varnothing\).
Since \(D\) has an edge, \(R\ne\varnothing\).
By Lemma~\ref{lem:one-witness-root}, every vertex of every witness belongs
to \(W_1\). Moreover, \(|P_R(w)|=|R|\) for each \(w\in W_1\).
We claim that \(W_1=W_0\).

Suppose otherwise. Choose \(z\in W_0\setminus W_1\) minimizing
\(|P_C(z)|\) and put \(P=P_C(z)\). Let \(Z\) be the vertex set of the
component containing \(z\) in
\(\Sigma[\{w\in W_0\setminus W_1:P_C(w)=P\}]\).
Let \(B\) be the set of vertices in \(W_0\setminus Z\) adjacent to
at least one vertex of \(Z\). For each \(b\in B\), the profiles \(P_C(b)\)
and \(P\) are comparable by Lemma~\ref{lem:two-profiles}, since otherwise
a link from \(b\) to \(Z\) would be a witness, forcing its endpoint
in \(Z\) to belong to \(W_1\). If \(P_C(b)=P\), then
\(b\notin W_1\) and \(b\in Z\) by the choice of \(Z\), a contradiction.
If \(P_C(b)\subsetneq P\), then \(b\in W_1\) by minimality of \(|P|\).
For every \(w\in Z\), we have \(P_R(b)\subseteq P_R(w)\) and
\(|P_R(b)|=|R|\ge |P_R(w)|\). Hence \(P_R(w)=P_R(b)\), so
\(w\in W_1\), a contradiction. Thus
\[
 P\subsetneq P_C(b)\qquad(b\in B).
\]
If two distinct vertices \(b,b'\in B\) are nonadjacent, a shortest path between them in
\(\Sigma[Z\cup\{b,b'\}]\) is an induced path with all its internal
vertices in \(Z\). By Lemma~\ref{lem:plateau-double}, it is a witness,
contrary to \(Z\cap W_1=\varnothing\). Hence \(B\) is a clique.

By Lemma~\ref{lem:balancedchord}, \(G^+[Z\cup B]\) is chordal.
If it is complete, every vertex of \(Z\) is simplicial in it.
Otherwise, Dirac's theorem \cite{Dirac} gives two nonadjacent simplicial
vertices, at least one of which belongs to \(Z\) since \(B\) is a clique.
Choose such a simplicial vertex \(w\in Z\). All its neighbors in
\(W_0\) belong to \(Z\cup B\), so they are pairwise joined by positive
links. For each neighbor \(v\in W_0\) of \(w\), we have
\(P_C(w)\subseteq P_C(v)\). Hence, if \(wc^\sigma\) is a link with
\(c\in C\), then \(vc^\sigma\) is also a link.
The balancing links for pairs of links from \(w\) to \(C\) exist by
Proposition~\ref{prop:double-core}(3). As \(w\) has neither a loop nor
a double neighbor, it is bias-simplicial in \(\Sigma\), a contradiction.
This proves \(W_1=W_0\).

If \(W_0\ne\varnothing\), all vertices of \(W_0\) have the same profile
on \(R\), of cardinality \(|R|\). Switch at the vertices of \(R\)
occurring with a negative sign in this profile.
If two vertices of \(R\) occur with opposite signs in this profile,
Proposition~\ref{prop:double-core}(3) implies that they are joined by a
negative link. Since all single links in \(C\) were positive, this
support is double. Thus the switching preserves the positivity of
all single links in \(R\). Every vertex of \(W_0\) is now joined to
each vertex of \(R\) by exactly one positive link, and all links
within \(W_0\) remain positive. No further switching is needed if
\(W_0=\varnothing\). The induced graph \(D_R=D[R]\) is threshold,
and \(ar\) is a double support for every \(r\in R\).
Define a simple graph \(H\) on \(W_0\cup\{p,m\}\), where \(p,m\) are
distinct new vertices, by
\[
 E(H)=E(G^+[W_0])\cup\{pw:w\in W_0,\ aw^+\text{ is a link}\}
       \cup\{mw:w\in W_0,\ aw^-\text{ is a link}\}.
\]
By construction, \(\Sigma=\Sigma(D_R,H;p,m)\) in this switching.
Since no vertex of \(W_0\) has a double neighbor, \(p,m\) have no common
neighbor in \(H\). By Proposition~\ref{prop:threshold}, \(H\) is chordal.
\end{proof}

\begin{proof}[Proof of Theorem~\ref{thm:free}]
Suppose that \(\A(\Sigma)\) is free. By localization, \(\A(\Sigma[L])\)
is free, so Lemma~\ref{lem:full-loop} gives condition~(1).
Let \(T\) be the vertex set of an unlooped component of \(\Sigma_0\).
By Proposition~\ref{prop:unbalanced-saturation}, \(\Sigma[T]\) is unbalanced,
has a full interface and has no bias-simplicial vertex. By localization,
\(\A(\Sigma[T])\) is free. If \(\Sigma[T]\) has no double support,
Proposition~\ref{prop:simple-negative-star} and the construction following
it show that \(\Sigma[T]\) is switching equivalent to \(\Sigma(D_\varnothing,H;p,m)\)
with chordal \(H\). Otherwise, by Proposition~\ref{prop:double-model},
\(\Sigma[T]\) is switching equivalent to \(\Sigma(D_R,H;p,m)\) with
\(R\ne\varnothing\) and chordal \(H\). In both constructions,
\(N_H(p)\cap N_H(m)=\varnothing\). Hence \(R\) is precisely the set of
double neighbors of the identified vertex \(a\) in \(\Sigma[T]\).
Thus condition~(2) holds.

Conversely, suppose that conditions~(1) and~(2) hold. By
Lemma~\ref{lem:full-loop}, \(\A(\Sigma[L])\) is free. Let \(T_1,\ldots,T_k\)
be the vertex sets of the unlooped components of \(\Sigma_0\), with
interfaces \(S_1,\ldots,S_k\), respectively. By Proposition~\ref{prop:threshold},
\(\A(\Sigma[T_i])\) is free for each \(1\le i\le k\). Since \(\Sigma[S_i]\)
is full and \(ts\) is a double support for all \(t\in T_i\) and \(s\in S_i\),
successively adjoining the vertices of \(S_i\) to \(\Sigma[T_i]\) gives,
by Lemma~\ref{lem:universal}(1), the freeness of \(\A(\Sigma[T_i\cup S_i])\).
Put
\[
 U_0=L,\qquad U_i=L\cup T_1\cup\cdots\cup T_i\quad(1\le i\le k).
\]
For each \(1\le i\le k\), we have
\[
 U_i=S_i\sqcup(U_{i-1}\setminus S_i)\sqcup T_i.
\]
By the definition of \(S_i\), there are no links between \(T_i\) and
\(L\setminus S_i\). Moreover, there are no links between \(T_i\) and \(T_j\)
for \(j<i\), since they are distinct unlooped components of \(\Sigma_0\).
Thus there are no links between \(T_i\) and \(U_{i-1}\setminus S_i\).
As \(\Sigma[S_i]\) is full, Lemma~\ref{lem:free-gluing} implies that
\(\A(\Sigma[U_i])\) is free whenever \(\A(\Sigma[U_{i-1}])\) is free.
Hence, by induction, \(\A(\Sigma_0)=\A(\Sigma[U_k])\) is free.
Restoring the deleted vertices in reverse order preserves freeness by
Lemma~\ref{lem:vertex-free}(2), so \(\A(\Sigma)\) is free.
\end{proof}

\subsection{Construction, exponents and recognition}\label{sec:free-converse}

Up to switching, all signed graphs \(\Sigma\) for which \(\A(\Sigma)\)
is free can be constructed as follows. Let \(\Sigma_L\) be a signed
graph on \(L\) with a loop at each vertex and satisfying condition~(1)
of Theorem~\ref{thm:free}. Take the disjoint union of \(\Sigma_L\)
and the signed graphs
\[
 \Delta_i=\Sigma(D_{R_i},H_i;p_i,m_i),\qquad 1\le i\le k,
\]
where \(k\ge0\), each \(D_{R_i}\) is threshold and each \(H_i\) is
chordal. For each \(i\), choose \(S_i\subseteq L\) such that
\(\Sigma_L[S_i]\) is full and join every vertex of \(\Delta_i\)
to every vertex of \(S_i\) by both a positive and a negative link.
Denote the resulting signed graph by \(\Sigma'\). Finally, add
unlooped vertices \(u_1,\ldots,u_s\) in this order to obtain
\(\Sigma\), with each \(u_j\) bias-simplicial when added.

By Lemma~\ref{lem:full-loop} and Proposition~\ref{prop:threshold},
\(\A(\Sigma_L)\) and all \(\A(\Delta_i)\) are free. The remaining
steps preserve freeness by Lemmas~\ref{lem:vertex-free}--\ref{lem:free-gluing}.
Conversely, suppose that \(\A(\Sigma)\) is free and put
\(\Sigma_L=\Sigma[L]\). By Theorem~\ref{thm:free}, we may switch
the unlooped components of \(\Sigma_0\) to the required form.
Since switching preserves full interfaces, we may take the resulting
graph as \(\Sigma'\). Extend this switching to \(\Sigma\) by leaving
the deleted vertices unswitched. Restoring them in reverse order
then gives \(\Sigma\) up to switching.

The preceding construction also determines the exponents of
\(\A(\Sigma)\) (see \cite[Problem~7.2]{STT}). For \(\Sigma(D_R,H;p,m)\),
put \(r=|R|\) and let \(v_1,\ldots,v_h\) be a perfect elimination
order of \(H\). Write \(d_j=|\{i>j:v_jv_i\in E(H)\}|\). Since
\(\chi(\A(H),t)=\prod_{j=1}^h(t-d_j)\) and \(d_h=0\), we have
\(\chi(\A(H),t-r)/(t-r)=\prod_{j=1}^{h-1}(t-r-d_j)\).
Thus \eqref{eq:threshold} and Terao's factorization theorem give
\[
 \exps(\A(\Sigma(D_R,H;p,m)))
 =\exps(\mathcal Q_R)\uplus\{r+d_j:1\le j<h\}.
\]
To compute \(\exps(\mathcal Q_R)\), follow a threshold construction of \(D_R\).
An isolated addition at step \(j\) gives a bias-simplicial vertex
with a loop and \(j-1\) positive links, contributing \(j\) by
Lemma~\ref{lem:vertex-free}(2). A dominating addition increases each
previous exponent by \(2\) and contributes \(1\) by Lemma~\ref{lem:universal}(1).

As in the proof of Lemma~\ref{lem:full-loop}, we compute
\(\exps(\A(\Sigma_L))\) recursively by deleting a bias-simplicial
vertex or splitting along a set \(S\) such that \(\Sigma_L[S]\)
is full and \(\Sigma_L[L\setminus S]\) is disconnected, using
Lemmas~\ref{lem:vertex-free}(2) and~\ref{lem:free-gluing}, respectively.
For each \(i\), applying Lemma~\ref{lem:universal}(1) successively
to the vertices of \(S_i\) gives
\[
 \exps\bigl(\A(\Sigma'[V(\Delta_i)\cup S_i])\bigr)
 =\exps(\mathcal B_{S_i})\uplus\{d+2|S_i|:d\in\exps(\A(\Delta_i))\}.
\]
Gluing along \(\mathcal B_{S_i}\) removes one copy of \(\exps(\mathcal B_{S_i})\)
by Lemma~\ref{lem:free-gluing}. Let \(\ell_j\) be the number of links
incident with \(u_j\) when it is added. Combining these identities
with Lemma~\ref{lem:vertex-free}(2), we obtain
\[
 \exps(\A(\Sigma))=\exps(\A(\Sigma_L))
 \uplus\biguplus_{i=1}^k\{d+2|S_i|:d\in\exps(\A(\Delta_i))\}
 \uplus\{\ell_j:1\le j\le s\}.
\]

To decide whether \(\A(\Sigma)\) is free, first check condition~(1)
of Theorem~\ref{thm:free} and whether every unlooped component of
\(\Sigma_0\) has a full interface. Suppose both conditions hold and
let \(T\) be the vertex set of such a component. By the proof of
Theorem~\ref{thm:free}, it suffices to consider representations
\(\Sigma(D_R,H;p,m)\) with \(N_H(p)\cap N_H(m)=\varnothing\).
In such a representation, \(R\) is precisely the set of double
neighbors of the identified vertex \(a\) in \(\Sigma[T]\), and every
single link not incident with \(a\) is positive. For each \(a\in T\), put
\[
 R=\{r\in T:ar\text{ is a double support}\},\qquad
 W=T\setminus(R\cup\{a\}).
\]
Let \(D_R\) be the graph on \(R\) whose edges are the double supports
contained in \(R\). We seek a vertex \(a\) for which \(D_R\) is
threshold, every vertex of \(R\)
is adjacent to every other vertex of \(\Sigma[T]\), and no vertex
of \(W\) has a double neighbor in \(\Sigma[T]\). We also require
the signed graph formed by the single links of
\(\Sigma[T\setminus\{a\}]\) to be balanced.

If no such \(a\) exists, then \(\A(\Sigma)\) is not free. Otherwise,
fix any such \(a\) and switch so that all single links of
\(\Sigma[T\setminus\{a\}]\) are positive. Define a simple graph
\(H\) on \(W\sqcup\{p,m\}\) by
\[
 E(H)=E(G^+[W])\cup\{pw:w\in W,\ aw^+\text{ is a link}\}
       \cup\{mw:w\in W,\ aw^-\text{ is a link}\}.
\]
By construction, \(\Sigma[T]=\Sigma(D_R,H;p,m)\) in this switching.
Hence, by Proposition~\ref{prop:threshold},
\[
 \A(\Sigma[T])\text{ is free}\quad\Longleftrightarrow\quad
 H\text{ is chordal}.
\]
Thus the chordality of \(H\) is independent of the choice of \(a\)
and switching. One chordality test per component suffices.
By Theorem~\ref{thm:free},
\(\A(\Sigma)\) is free if and only if all the resulting graphs \(H\)
are chordal.

\section{Nice partitions and supersolvability}
\label{sec:local-partitions}

By \cite[Corollary~1.2]{LWZsigned}, every factored signed-graphic
arrangement is free. We use the characterization of free signed-graphic
arrangements in Theorem~\ref{thm:free} to determine all nice partitions
of \(\A(\Sigma)\) and to prove Theorems~\ref{thm:nice} and~\ref{thm:ss}.

Let \(\pi=\{B_1,\ldots,B_s\}\) be a partition of an arrangement
\(\A\) of rank \(r\) in \(\K^n\). For a flat \(F=\A_X\) of \(M(\A)\),
where \(X\in L(\A)\), we write \(\pi_F=\pi_X\) for the induced
partition of \(F\). If \(\pi\) is nice, then by \cite{OT,Terao},
\(s=r\) and
\[
 \chi(\A,t)=t^{n-r}\prod_{i=1}^r(t-|B_i|).
\]
If \(\A\) is also free, then \(|B_1|,\ldots,|B_r|\) are its nonzero
exponents. Every localization of a nice partition is nice, so
\(|\pi_F|=\rk(F)\) for every flat \(F\). For an arbitrary partition
\(\pi\), these equalities already imply that \(\pi\) is independent. Indeed, let \(T\) be a
\emph{partial transversal} of \(\pi\), that is, a subset of \(\A\) meeting each
part in at most one hyperplane. Taking \(F=\cl(T)\) gives
\(|T|\le|\pi_F|=\rk(F)=\rk(T)\). Thus, to prove that \(\pi\) is nice,
it suffices to show that \(|\pi_F|=\rk(F)\) and that \(\pi_F\) has a
singleton part for every nonempty flat \(F\).

\subsection{Nice partitions of \texorpdfstring{\(\A(\Sigma[L])\)}{A(\unichar{931}[L])} and necessary conditions}
\label{sec:coordinate}

By localization, every nice partition of \(\A(\Sigma)\) induces a
nice partition of \(\A(\Sigma[L])\).
Let \(\Sigma_1,\ldots,\Sigma_k\) be the connected components of
\(\Sigma[L]\). Then
\[
 \A(\Sigma[L])=\A(\Sigma_1)\times\cdots\times\A(\Sigma_k).
\]
Since the nice partitions of a product are precisely the unions of
nice partitions of its factors, we may assume that \(\Sigma[L]\) is
connected.

\begin{proposition}\label{prop:coordinate-partitions}
Let \(\Sigma=(G^+,G^-,[n])\) be a connected signed graph on \([n]\).
A partition \(\pi\) of \(\A(\Sigma)\) is nice if and only if it has
one of the following forms.
\begin{enumerate}
\item After switching, \(G^+=K_n\), \(E(G^-)=\varnothing\), and
\(\pi=\pi'\cup\{\{h_1,\ldots,h_n\}\}\), where \(\pi'\) is a nice
partition of \(\A(K_n)\).
\item \(n=2\), \(G^+=G^-=K_2\), and
\(\pi=\bigl\{\{h_1,h_2,H_{12}^{\sigma}\},\{H_{12}^{-\sigma}\}\bigr\}\)
for some \(\sigma\in\{\pm1\}\).
\item \(n\ge2\) and \(\Sigma\) has a bias-simplicial vertex \(v\)
such that \(\pi=\pi'\cup\{\A(\Sigma)\setminus\A(\Sigma-v)\}\),
where \(\pi'\) is a nice partition of \(\A(\Sigma-v)\).
\end{enumerate}
Moreover, every nice partition of \(\A(\Sigma)\) is induced by a
maximal modular chain of \(M(\Sigma)\).
\end{proposition}

\begin{proof}
We proceed by induction on \(n\). For \(n=1\), the unique partition
\(\{\{h_1\}\}\) has the form (1) with \(\pi'=\varnothing\) and is
induced by the chain \(\varnothing\subsetneq\{h_1\}\). Assume \(n\ge2\)
and suppose that \(\pi\) is nice. Since every vertex has a loop, for
each \(W\subseteq[n]\) the flat \(F=\A(\Sigma[W])\) satisfies
\(|\pi_F|=\rk(F)=|W|\).

Suppose first that \(h_1,\ldots,h_n\) lie in the same part \(B\).
For \(u\ne v\), the line \(\A(\Sigma[\{u,v\}])\) meets two parts.
Since \(h_u,h_v\in B\), the singleton condition gives
\(\bigl|\A(\Sigma[\{u,v\}])\setminus B\bigr|=1\). Thus every pair
is a support. If \(uv\) is double, exactly one of \(H_{uv}^+,H_{uv}^-\)
lies in \(B\), say \(H_{uv}^\sigma\). For \(w\notin\{u,v\}\),
\(h_w\) and \(H_{uv}^\sigma\) would span a two-point line in \(B\),
contrary to the singleton condition. Hence \(n=2\) and (2) holds.
If no support is double, the unique link on each pair lies outside
\(B\), so \(B=\{h_1,\ldots,h_n\}\).
For distinct vertices \(u,v,w\), the flat \(\A(\Sigma[\{u,v,w\}])\)
meets just two parts besides \(B\). Thus two of the three links lie
in the same part. By the singleton condition their line contains a
third point, which by Section~\ref{sec:preliminaries} is the balancing
link. Switch so that all links incident with vertex \(1\) are positive.
Since every triangle is balanced, all links are now positive. Put
\(X=\{x\in\K^n:x_1=\cdots=x_n\}\). Since \(\A(\Sigma)_X=\A(K_n)\),
the remaining parts form a nice partition of \(\A(K_n)\). This gives (1).

Suppose now that the \(h_v\) do not all lie in the same part.
For \(v\in[n]\), let \(B_v\) be the part containing \(h_v\). We show
that \(B_v=\A(\Sigma)\setminus\A(\Sigma-v)\) for some bias-simplicial
vertex \(v\). For each link \(uv^\sigma\) with \(B_u\ne B_v\),
independence gives \(H_{uv}^\sigma\in B_u\cup B_v\), since
\(x_u,x_v,x_u-\sigma x_v\) are linearly dependent. Orient each such
link by the rule \(u\xrightarrow{\sigma}v\iff H_{uv}^\sigma\in B_u\).
If \(u\xrightarrow{\sigma}v\), then \(B_u\cap\{h_1,\ldots,h_n\}=\{h_u\}\).
Indeed, \(h_v\notin B_u\), and \(h_w\) spans a two-point line with
\(H_{uv}^\sigma\) for \(w\notin\{u,v\}\).

Suppose that the links \(v_i\xrightarrow{\sigma_i}v_{i+1}\), \(1\le i\le k\),
form a directed cycle, where \(k\ge2\) and \(v_{k+1}=v_1\). Put
\(W=\{v_1,\ldots,v_k\}\) and \(F=\A(\Sigma[W])\). By the preceding
observation, \(B_{v_1},\ldots,B_{v_k}\) are pairwise distinct.
Since \(|\pi_F|=\rk(F)=k\), these are all the parts meeting \(F\).
Thus, by the definition of the orientation,
\[
 \pi_F=\{B_{v_i}\cap F:1\le i\le k\},\qquad
 \{h_{v_i},H_{v_i v_{i+1}}^{\sigma_i}\}\subseteq B_{v_i}\cap F
 \quad(1\le i\le k).
\]
Hence \(\pi_F\) has no singleton, a contradiction.

Since \(\Sigma\) is connected and the \(B_v\) are not all equal,
at least one link is directed. Choose a source \(v\) of positive
outdegree in the resulting acyclic digraph. Then \(h_v\) is the only
coordinate hyperplane in \(B_v\), so \(B_u\ne B_v\) for every neighbor
\(u\) of \(v\). Hence every link at \(v\) is directed away from \(v\)
and belongs to \(B_v\). Every other link spans a two-point line with
\(h_v\). Thus
\[
 B_v=\{h_v\}\cup\{H_{vu}^{\sigma}:vu^\sigma\text{ is a link of }\Sigma\}
    =\A(\Sigma)\setminus\A(\Sigma-v).
\]
If \(vu^\sigma,vw^\tau\) are two links with \(u\ne w\), then both
belong to \(B_v\). The singleton condition on their line forces
the link \(uw^{\sigma\tau}\). Since every vertex has a loop, \(v\)
is bias-simplicial. By localization, \(\pi'=\pi\setminus\{B_v\}\)
is a nice partition of \(\A(\Sigma-v)\). This gives (3).

Conversely, we show that in each case \(\pi\) is induced by a maximal
modular chain of \(M(\Sigma)\) and hence is nice. In (1) and (3) we extend
a maximal modular chain in a modular coatom \(C\) by adjoining
\(\A(\Sigma)\). Indeed, if \(F\) is modular in the restriction to \(C\)
and \(G\) is any flat of \(M(\Sigma)\), then
\[
 \langle F\rangle\cap\langle G\rangle=\langle F\rangle\cap\langle C\rangle\cap\langle G\rangle=\langle F\rangle\cap\langle C\cap G\rangle=\langle F\cap G\rangle,
\]
where we use \(F\subseteq C\) and the modularity of \(C\) and \(F\),
in that order. Thus \(F\) is modular in \(M(\Sigma)\).

(1) After switching, we may assume that all links are positive.
By \cite[Theorem~1.2]{LWZ}, \(\pi'\) is induced by a maximal modular
chain of \(M(K_n)\). Let \(y_0,\ldots,y_n\) be the coordinates for
\(K_{n+1}\). Since \(y_1-y_0,\ldots,y_n-y_0\) are linearly
independent, the map \(x_i\mapsto y_i-y_0,\ x_i-x_j\mapsto y_i-y_j\)
identifies \(M(\Sigma)\) with the cycle matroid of \(K_{n+1}\),
with \(h_i\) corresponding to the edge \(0i\).
Since \(0\) is simplicial,
\(\A(K_n)\) is a modular coatom of \(M(\Sigma)\) by
Lemma~\ref{lem:vertex-free}(1). Appending \(\A(\Sigma)\) to the
chain adds the part \(\{h_1,\ldots,h_n\}\).

(2) The singleton \(\{H_{12}^{-\sigma}\}\) is a modular flat of
rank one in \(M(\Sigma)\), which has rank two. Hence the maximal
chain through this flat induces \(\pi\).

(3) Since \(\Sigma\) is connected, each component of \(\Sigma-v\)
contains a neighbor of \(v\). These neighbors are pairwise adjacent,
so \(\Sigma-v\) is connected. By induction, \(\pi'\) is induced by
a maximal modular chain of \(M(\Sigma-v)\). Since \(v\) is
bias-simplicial, \(\A(\Sigma-v)\) is a modular coatom of \(M(\Sigma)\)
by Lemma~\ref{lem:vertex-free}(1). Appending \(\A(\Sigma)\) to the
chain adds the part \(\A(\Sigma)\setminus\A(\Sigma-v)\), as required.
\end{proof}

\begin{corollary}\label{cor:coordinate-equivalence}
Let \(\Sigma=(G^+,G^-,L)\) be a signed graph. Then the following
conditions are equivalent.
\begin{enumerate}
\item \(\A(\Sigma[L])\) is factored.
\item \(\A(\Sigma[L])\) is supersolvable.
\item \(\Sigma[L]\) admits a bias-simplicial elimination order.
\end{enumerate}
\end{corollary}

\begin{proof}
(1) \(\Rightarrow\) (3). For any nonempty \(W\subseteq L\), the
arrangement of each component of \(\Sigma[W]\) is factored by
localization. By Proposition~\ref{prop:coordinate-partitions}, each
component has a bias-simplicial vertex, since in cases (1) and (2)
every vertex is bias-simplicial. Deleting such vertices successively
gives the required order.

(3) \(\Rightarrow\) (2). Since every vertex of \(\Sigma[L]\) has a
loop, each deletion gives a modular coatom by Lemma~\ref{lem:vertex-free}(1).
As in the proof of Proposition~\ref{prop:coordinate-partitions}, these
flats together with \(\A(\Sigma[L])\) form a maximal modular chain.

(2) \(\Rightarrow\) (1). Every supersolvable arrangement is factored.
\end{proof}

\begin{proof}[Proof of the necessity of Theorem~\ref{thm:nice}]
Let \(\pi\) be a nice partition of \(\A(\Sigma)\). Then \(\A(\Sigma)\)
is free by \cite[Corollary~1.2]{LWZsigned}. Since \(\A(\Sigma[L])\)
is factored by localization, (1) follows from
Corollary~\ref{cor:coordinate-equivalence}. To prove (2), let \(T\)
be the vertex set of an unlooped component with interface \(S\) and
at least one double support. Let \(C\) be the set of endpoints of
the double supports of \(\Sigma[T]\) and \(D\) the simple graph on
\(C\) with these double supports as edges. Since \(\A(\Sigma[T])\)
is free by localization, Proposition~\ref{prop:double-core}(1) shows
that \(D\) is a connected threshold graph and every pair of distinct
vertices in \(C\) is a support. In particular, \(D\) is a component
of the graph of double supports on \([n]\setminus L\). Since \(D\)
is connected, the last vertex \(a\) in a threshold construction of
\(D\) is dominating. Each edge \(bc\) of \(D-a\) gives a triangle
\(abc\) in \(D\), and every triangle of \(D\) contains an edge of
\(D-a\). Hence
\[
 D\text{ is a star}\quad\Longleftrightarrow\quad
 E(D-a)=\varnothing\quad\Longleftrightarrow\quad
 D\text{ is triangle-free}.
\]
If \(S\ne\varnothing\), then Lemma~\ref{lem:cyclecollar} gives both
links on \(cs\) for all \(c\in C\) and \(s\in S\), since each edge of
\(D\) gives an induced unbalanced cycle of length two. Thus \(S\) is
precisely the set of neighbors of \(C\) in \(L\). By
\cite[Proposition~4.6]{LWZsigned}, \(D\) is a star and hence contains
no triangle.

Suppose \(S=\varnothing\). We claim that \(|E(D-a)|\le1\).
Suppose otherwise. The edges of \(D-a\) cannot be pairwise disjoint,
for then any two would induce \(2K_2\) in the threshold graph \(D\).
Choose two adjacent edges \(bc,bd\) of \(D-a\) and put
\(W=\{a,b,c,d\}\) and \(\mathcal B=\A(\Sigma[W])\). All six pairs
in \(W\) are supports and \(ab,ac,ad,bc,bd\) are double. Thus
\(|\mathcal B|=6+|E(D[W])|\ge11\). Since \(\Sigma[W]\) is connected
and unbalanced, \(\rk(\mathcal B)=4\) by the rank formula~\eqref{eq:framerank}.
By localization, \(\pi_{\mathcal B}\) is nice and hence has four
parts, one of which is a singleton. Consider the three pairs of supports
\[
 \{ab,cd\},\qquad \{ac,bd\},\qquad \{ad,bc\}.
\]
Since \(\Sigma[W]\) is loopless, two distinct links with equal or
disjoint supports span a two-point line. By the singleton condition,
the links on \(ab\) or \(cd\) therefore lie in pairwise distinct
parts of \(\pi_{\mathcal B}\), and the same holds for the other two
pairs. Hence \(|B|\le3\) for every \(B\in\pi_{\mathcal B}\), giving
\[
 11\le|\mathcal B|=\sum_{B\in\pi_{\mathcal B}}|B|\le1+3\cdot3=10,
\]
a contradiction. Thus \(D-a\) has at most one edge, so \(D\) has at
most one triangle.
\end{proof}

\subsection{Nice partitions of unlooped components}
\label{sec:terminal-partitions}

Suppose that \(\A(\Sigma)\) is free and that condition~(2) of
Theorem~\ref{thm:nice} holds. Let \(T\) be the vertex set of an
unlooped component of \(\Sigma_0\) with interface \(S\). We determine
all nice partitions of \(\A(\Sigma[T\cup S])\).

Let \(W\) be the vertex set of the unlooped component of \(\Sigma\)
containing \(T\). By Proposition~\ref{prop:unbalanced-saturation},
this component also has interface \(S\), and \(T=W\cap V(\Sigma_0)\).
Moreover, \(\Sigma[T]\) is unbalanced with full interface \(S\) and
no bias-simplicial vertex. The proof also shows that every induced
unbalanced cycle of \(\Sigma[W]\), in particular every double support,
survives the reduction. Thus (2) of Theorem~\ref{thm:nice} also
holds for \(\Sigma_0\).

As in the proof of Theorem~\ref{thm:free}, switch so that
\(\Sigma[T]=\Sigma(D_R,H;p,m)\), where \(D_R\) is threshold,
\(H\) is chordal and \(N_H(p)\cap N_H(m)=\varnothing\).
Identifying \(p\) and \(m\) to form \(a\) gives
\[
 E(G^+[T])\cap E(G^-[T])=\{ar:r\in R\}\sqcup E(D_R).
\]
Thus \(\Sigma[T]\) has a double support if and only if \(R\ne\varnothing\).

\begin{lemma}\label{lem:terminal-marks}
Suppose that \(H\) is chordal and \(\Sigma(D_R,H;p,m)\) has no
bias-simplicial vertex. Then either \(H\) is connected or
\(V(H)=\{p,m\}\).
\end{lemma}

\begin{proof}
Suppose that \(v\in V(H)\setminus\{p,m\}\) is simplicial in \(H\).
Then \(N_{K_R*H}(v)=R\cup N_H(v)\) is a clique containing at most
one of \(p,m\), since \(pm\notin E(H)\). As no added negative link
meets \(v\), any two links at \(v\) lie in a balanced triangle.
Switching at \(m\) preserves balance. Identifying \(p,m\) preserves
these triangles and creates no double neighbor of \(v\). Thus \(v\) is
bias-simplicial, a contradiction.

Hence only \(p,m\) can be simplicial in \(H\). Each component has
a simplicial vertex and, if nontrivial, at least two by Dirac's
theorem \cite{Dirac}. Thus if \(H\) is disconnected, its components
are \(\{p\}\) and \(\{m\}\).
\end{proof}

\subsubsection{Components with a nonempty interface}
\label{sec:collar-partitions}

Suppose \(S\ne\varnothing\). Let \(\Delta\) be a loopless signed graph
on a vertex set \(U\) disjoint from \(S\). Form \(\widehat\Delta\)
by adjoining the full signed graph on \(S\) and both links on each
pair \(vs\), \(v\in U\), \(s\in S\). Taking \(U=T\) and \(\Delta=\Sigma[T]\)
gives \(\widehat\Delta=\Sigma[T\cup S]\). For \(v\in U\), put
\(P_v=\{H_{vs}^{\sigma}:s\in S,\ \sigma\in\{\pm1\}\}\).
The arrangement \(\mathcal B_S\) is supersolvable and hence factored.

\begin{lemma}\label{lem:centered-collar}
Let \(\pi_S\) be a nice partition of \(\mathcal B_S\). Orient the links of
\(\Delta\) and let \(B_v\) consist of the outgoing links at \(v\).
Put \(\pi=\pi_S\cup\{B_v\cup P_v:v\in U\}\).
Then \(\pi\) is a nice partition of \(\A(\widehat\Delta)\) if and only
if the following conditions hold.
\begin{enumerate}
\item If \(vu^\sigma,vw^\tau\) are two distinct links directed
away from \(v\), then \(u\ne w\) and \(uw^{\sigma\tau}\) is
a link of \(\Delta\).
\item Every directed cycle of \(\Delta\), including one of length two, is unbalanced.
\item For every \(W\subseteq U\) such that \(\Delta[W]\) has a link,
there exists \(v\in W\) with \(d_{\Delta[W]}^+(v)=1\).
\end{enumerate}
\end{lemma}

\begin{proof}
Suppose that \(\pi\) is nice. By localization,
\(\pi_{\A(\Delta)}=\{B_v:v\in U,\ B_v\ne\varnothing\}\) is nice.
By the singleton condition, the line spanned by two distinct links
in \(B_v\) contains a third point. Since \(\Delta\) is loopless,
this line is a balanced triangle by Section~\ref{sec:preliminaries},
giving (1). A directed balanced cycle would be a dependent
partial transversal, proving (2). For \(W\) as in (3), the induced
partition of \(\A(\Delta[W])\) has a singleton, so
\(d_{\Delta[W]}^+(v)=|B_v\cap\A(\Delta[W])|=1\) for some \(v\in W\).

Conversely, suppose that (1)--(3) hold. Orient all links between
\(U\) and \(S\) toward \(S\) and choose one hyperplane from each
part of \(\pi\).
Since \(\pi_S\) is nice and \(\rk(\mathcal B_S)=|S|\), the \(|S|\) chosen
hyperplanes in \(\mathcal B_S\) give \(x_s=0\) for all \(s\in S\).
At each \(v\in U\) exactly one outgoing link \(vw^\sigma\)
is chosen, giving \(x_v=\sigma x_w\). Following the chosen links
from \(v\), we either reach \(S\) or enter a directed cycle \(C\).
In the latter case, let \(\sigma_1,\ldots,\sigma_k\) be the signs
of the links of \(C\). By (2),
\[
 x_u=\sigma_1\cdots\sigma_k x_u=-x_u\qquad(u\in V(C)).
\]
Since \(\operatorname{char}\K\ne2\), all coordinates on \(C\) vanish.
In either case, tracing the equations back to \(v\) gives \(x_v=0\).
Thus the \(|U|+|S|\) chosen hyperplanes intersect only at the
origin, proving independence.

Let \(F\) be a nonempty flat of \(M(\widehat\Delta)\). If
\(F\cap \mathcal B_S\ne\varnothing\), a singleton in the partition of
\(F\cap \mathcal B_S\) induced by \(\pi_S\) remains a singleton in \(\pi_F\),
since no part of \(\pi_S\) is enlarged. Suppose \(F\cap \mathcal B_S=\varnothing\)
and put \(X=\bigcap_{H\in F}H\). Since
\(|(B_v\cup P_v)\cap F|=d_F^+(v)\) for \(v\in U\), it suffices to
find a vertex of outdegree one in \(F\). If \(W\) is the vertex set
of an unbalanced component of \(F\), then \(x_w|_X=0\) for all
\(w\in W\). Thus \(W\subseteq U\), since \(s\in W\cap S\)
would give \(h_s\in F\) by flatness. By the same argument, every link of
\(\Delta[W]\) belongs to \(F\), so this component is precisely \(\Delta[W]\). By (3), \(d_F^+(v)=d_{\Delta[W]}^+(v)=1\) for some
\(v\in W\).

Suppose now that \(F\) is balanced. Since every vertex of \(S\)
is a sink, (2) implies that \(F\) has no directed cycle. Let \(u\)
be the last vertex of positive outdegree in a topological ordering
of \(F\). If \(uv^\sigma,uw^\tau\) are two distinct outgoing links
at \(u\) in \(F\), then \(v\ne w\) since \(F\) is balanced.
The link \(vw^{\sigma\tau}\) is present by (1) if \(v,w\in U\)
and by construction otherwise.
Since \(x_v=\sigma x_u=\sigma\tau x_w\) on \(X\), flatness gives
\(vw^{\sigma\tau}\in F\). If \(v,w\in S\), this contradicts
\(F\cap \mathcal B_S=\varnothing\). Otherwise, one of \(v,w\) follows \(u\)
and has positive outdegree, contrary to the choice of \(u\).
Thus \(d_F^+(u)=1\).
\end{proof}

Let \(\pi\) be a nice partition of \(\A(\Sigma)\). A part \(B\) is
called a \emph{star part} with center \(v\) if every link or loop in
\(B\) is incident with \(v\). By \cite[Lemma~3.2]{LWZsigned}, each
part \(B\) containing at least two links is a star part or
consists of the three links of an unbalanced triangle. In the latter
case, we call \(B\) a \emph{triangle part}, and all three supports are double.
Since the three links of a triangle have no common endpoint, every
triangle part of \(\pi_F\) is itself a part of \(\pi\) for any flat
\(F\) of \(M(\Sigma)\).

\begin{lemma}\label{lem:cycle-pairing}
Let \(\Delta\) be an unbalanced cycle of length \(k\ge3\) and let
\(S=\{s\}\). Every nice partition of \(\A(\widehat\Delta)\) is of
the form
\[
 \pi=\{\{h_s\}\}\cup\{P_v\cup\{e_v\}:v\in V(\Delta)\},
\]
where the \(e_v\) are distinct links of \(\Delta\) and each \(e_v\)
is incident with \(v\).
\end{lemma}

\begin{proof}
Let \(B\) be the part of \(\pi\) containing \(h_s\). By the rank
formula~\eqref{eq:framerank},
\[
 \rk(\A(\Delta))=k,\qquad \rk(\A(\widehat\Delta))=k+1.
\]
Thus \(\pi\) has \(k+1\) parts and, by localization, the \(k\) links
of \(\Delta\) lie in distinct parts. Since \(h_s\) spans a two-point
line with each of them, every part other than \(B\) contains exactly
one link of \(\Delta\).

For each \(v\in V(\Delta)\), the line \(\{h_s\}\cup P_v\) meets
exactly two parts, say \(B\) and \(D_v\). Then \(D_v\cap P_v\ne\varnothing\)
and \(D_v\) contains a link \(e_v\) of \(\Delta\). Since the support
of \(e_v\) is single, \(D_v\) cannot be a triangle part. Thus \(D_v\)
is centered at \(v\), since \(e_v\) is not incident with \(s\).
Hence \(D_v\cap P_u=\varnothing\) for \(u\ne v\), so the \(k\)
parts \(D_v\) are pairwise distinct. Since \(|D_v|\ge2\) for every
\(v\), the singleton condition gives \(B=\{h_s\}\). Hence
\(D_v=P_v\cup\{e_v\}\) for every \(v\in V(\Delta)\).
\end{proof}

\begin{lemma}\label{lem:paired-cycle-extension}
Let \(S=\{s\}\) and suppose that \(\Delta\) is connected and contains
an induced unbalanced cycle \(C\) of length at least three. Then every
nice partition \(\pi\) of \(\A(\widehat\Delta)\) contains the singleton
part \(\{h_s\}\), and for each \(v\in U\), the two links in \(P_v\)
lie in the same part of \(\pi\).
\end{lemma}

\begin{proof}
Let \(B\) be the part of \(\pi\) containing \(h_s\). Since \(h_s\) spans
a two-point line with every link of \(\Delta\), \(B\cap\A(\Delta)=\varnothing\).
By Lemma~\ref{lem:cycle-pairing} applied to \(V(C)\cup\{s\}\),
\(B\cap P_u=\varnothing\) for every \(u\in V(C)\). Choose a maximal \(W\subseteq U\)
with \(V(C)\subseteq W\), \(\Delta[W]\) connected and
\(B\cap P_u=\varnothing\) for all \(u\in W\).

Suppose \(W\ne U\). By connectivity, some \(v\in U\setminus W\)
has a neighbor in \(W\). By maximality, \(H_{vs}^{\varepsilon}\in B\) for some \(\varepsilon\in\{\pm1\}\).
Put \(F=\A(\widehat\Delta[W\cup\{s\}])\) and \(G=\A(\Delta[W\cup\{v\}])\).
Since both graphs are connected and contain \(C\), localization and
\eqref{eq:framerank} give
\(|\pi_F|=\rk(F)=|W|+1=\rk(G)=|\pi_G|\).
Since \(B\) meets \(F\) but not \(G\), some part \(D\) meets \(G\)
but not \(F\). Take \(H_{uv}^{\sigma}\in D\cap G\subseteq G\setminus F\)
with \(u\in W\).
Then \(H_{us}^{\sigma\varepsilon}\in F\setminus B\), so the line
\(\{H_{vs}^{\varepsilon},H_{uv}^{\sigma},H_{us}^{\sigma\varepsilon}\}\)
meets three parts, a contradiction. Thus \(W=U\) and \(B=\{h_s\}\).
Each line \(\{h_s\}\cup P_v\) meets exactly two parts, so both
links in \(P_v\) lie in the same part.
\end{proof}

\begin{lemma}\label{lem:interface-pairing}
Let \(\pi\) be a nice partition of \(\A(\widehat\Delta)\) and let
\(v\in U\). Suppose that \(H_{vs}^+\) and \(H_{vs}^-\) lie in the
same part of \(\pi\) for every \(s\in S\). Then there exists
\(D_v\in\pi\) such that \(P_v\subseteq D_v\) and
\(D_v\cap \mathcal B_S=\varnothing\).
\end{lemma}

\begin{proof}
Put \(d=|S|\) and \(F=\A(\widehat\Delta[S\cup\{v\}])=\mathcal B_S\sqcup P_v\).
By localization, \(|\pi_F|=d+1\) and \(|\pi_{\mathcal B_S}|=d\). Thus there
is a unique part \(D_v\) of \(\pi\) meeting \(F\) but disjoint from
\(\mathcal B_S\). By hypothesis, \(|D_v\cap F|\) is even. Adjoin the vertices
of \(S\) successively to the isolated vertex \(v\). By
Lemma~\ref{lem:universal}(1), the nonzero exponents of \(F\), and
hence the part sizes of \(\pi_F\), are \(1,3,\ldots,2d-1,2d\).
Thus \(|D_v\cap F|=2d=|P_v|\), so \(D_v\cap F=P_v\).
\end{proof}

\begin{lemma}\label{lem:collar-centering}
Suppose that \(\Delta\) is connected and contains an induced
unbalanced cycle of length at least three. A partition \(\pi\)
of \(\A(\widehat\Delta)\) is nice if and only if
\[
 \pi=\pi_S\cup\{B_v\cup P_v:v\in U\},
\]
where \(\pi_S\) and \((B_v)_{v\in U}\) are nice partitions of \(\mathcal B_S\)
and \(\A(\Delta)\), respectively, and each link in \(B_v\)
meets \(v\).
\end{lemma}

\begin{proof}
Suppose that \(\pi\) is nice and put \(F=\A(\Delta)\). By localization
and~\eqref{eq:framerank}, \(|\pi_F|+|\pi_{\mathcal B_S}|=|U|+|S|=|\pi|\).
Since each link of \(\Delta\) spans a two-point line with every
hyperplane in \(\mathcal B_S\), no part meets both \(F\) and \(\mathcal B_S\). Thus
each part meets exactly one of them.

For each \(s\in S\), apply Lemma~\ref{lem:paired-cycle-extension}
to the localization on \(U\cup\{s\}\). By Lemma~\ref{lem:interface-pairing},
for each \(v\in U\) some part \(D_v\) contains \(P_v\) and is disjoint
from \(\mathcal B_S\). Since \(D_v\) contains both links on each \(vs\),
it cannot be a triangle part and hence is a star part. As \(D_v\) meets
\(F\), its center lies in \(U\) and must be \(v\). Thus the
\(D_v\) are pairwise distinct and exhaust the
\(|U|\) parts meeting \(F\). Putting \(B_v=D_v\cap F\), we have
\(D_v=B_v\cup P_v\) and \(\pi_F=\{B_v:v\in U\}\). The required
form follows with \(\pi_S=\pi_{\mathcal B_S}\).

Conversely, orient each link in \(B_v\) away from \(v\). As in the
proof of necessity in Lemma~\ref{lem:centered-collar}, the niceness
of \((B_v)_{v\in U}\) implies conditions (1)--(3) of that lemma.
Hence \(\pi\) is nice by Lemma~\ref{lem:centered-collar}.
\end{proof}

\begin{proposition}\label{prop:simple-collar-partitions}
Suppose that \(\Delta\) is connected and unbalanced and has no
double supports. Then \(\A(\widehat\Delta)\) is factored if and only
if \(\A(\Delta)\) is free. The nice partitions of
\(\A(\widehat\Delta)\) are precisely those of the form
\[
 \pi=\pi_S\cup\{B_v\cup P_v:v\in U\},
\]
where \(\pi_S\) is any nice partition of \(\mathcal B_S\) and the parts
\((B_v)_{v\in U}\) are the successive differences of a maximal
modular chain of \(M(\Delta)\), indexed so that each link in
\(B_v\) meets \(v\).
\end{proposition}

\begin{proof}
Let \(\pi\) be a nice partition of \(\A(\widehat\Delta)\). By
localization, \(\pi_{\A(\Delta)}\) is nice. Thus \(\A(\Delta)\)
is free and \(M(\Delta)\) is graphic by
Proposition~\ref{prop:simple-loopless}. By \cite[Theorem~1.2]{LW},
a maximal modular chain induces \(\pi_{\A(\Delta)}\).
A shortest unbalanced cycle in \(\Delta\) is induced and has length
at least three. Hence Lemma~\ref{lem:collar-centering} gives the
stated form of \(\pi\), with each link in \(B_v\) meeting \(v\).
Conversely, the successive differences of any such
chain form a nice partition of \(\A(\Delta)\), so
Lemma~\ref{lem:collar-centering} applies whenever they have the
required indexing.

It remains to construct such a chain when \(\A(\Delta)\) is free. By
Proposition~\ref{prop:simple-negative-star}, we may switch
\(\Delta_0\) to \(\Delta'=(G'^+,G'^-,\varnothing)\), where
\(G'^+\) is connected and chordal and the negative links form a
star with center \(a\). By Dirac's theorem \cite{Dirac}, we may
successively delete simplicial vertices other than \(a\), giving
a perfect elimination order \(v_1,\ldots,v_m=a\) of \(G'^+\).
Put \(F_i=\A(G'^+[\{v_i,\ldots,v_m\}])\). Since deleting a
simplicial vertex preserves connectivity, Lemma~\ref{lem:vertex-free}(1)
and Proposition~\ref{prop:simple-negative-star}(3) give the maximal
modular chain
\[
 \varnothing=F_m\subsetneq\cdots\subsetneq F_1=\A(G'^+)
 \subsetneq\A(\Delta').
\]
For \(i<m\), the difference \(B_{v_i}=F_i\setminus F_{i+1}\)
consists of the positive links from \(v_i\) to its later neighbors,
and \(B_a=\A(\Delta')\setminus F_1\) consists of all negative links.

Undo the switching and restore the vertices deleted in forming
\(\Delta_0\) in reverse order. If restoring \(v\) gives \(\Delta^*\),
then \(v\) is bias-simplicial and \(\Delta^*\) is connected, as in the
proof of Proposition~\ref{prop:unbalanced-saturation}.
By Lemma~\ref{lem:vertex-free}(1), \(\A(\Delta^*-v)\) is a modular
coatom of \(M(\Delta^*)\), so the chain extends by one step with
difference \(B_v=\A(\Delta^*)\setminus\A(\Delta^*-v)\).
Adjoining the parts \(B_v\cup P_v\), \(v\in U\), to any nice
partition of \(\mathcal B_S\) gives a nice partition of \(\A(\widehat\Delta)\)
by Lemma~\ref{lem:collar-centering}.
\end{proof}

Now suppose that \(\Sigma[T]\) has a double support. Then
\(R\ne\varnothing\). If \(bc\in E(D_R)\), then \(abc\) is a triangle
of double supports, contrary to Theorem~\ref{thm:nice}(2) since
\(S\ne\varnothing\). Hence \(E(D_R)=\varnothing\) and the double
supports form a star with center \(a\). By
Lemma~\ref{lem:terminal-marks}, either \(V(H)=\{p,m\}\) or \(H\) is
connected.

Suppose first that \(V(H)=\{p,m\}\). Then \(T=\{a\}\cup R\),
each \(ar\) with \(r\in R\) is a double support, and \(\Sigma[R]\)
is a positive clique. Put \(s=|S|\) and \(\ell=|R|\). Following
\cite[Section~4]{LWZsigned}, we write \(F_{s,\ell}=\A(\Sigma[T\cup S])\).

For each sign \(\varepsilon\in\{\pm1\}\) and each ordering
\(r_1,\ldots,r_\ell\) of \(R\), put
\[
 B_a=\{H_{ar}^{\varepsilon}:r\in R\},\qquad
 B_{r_i}=\{H_{ar_i}^{-\varepsilon}\}\cup
 \{H_{r_i r_j}^{+}:i<j\le\ell\}\quad(1\le i\le\ell).
\]

\begin{theorem}\label{thm:collarstar}
For \(s,\ell\ge1\), the nice partitions of \(F_{s,\ell}\) are
precisely the following.
\begin{enumerate}
\item \(\pi_S\cup\{B_v\cup P_v:v\in T\}\), for either sign, any ordering
of \(R\) and any nice partition \(\pi_S\) of \(\mathcal B_S\).
\item If \(s=\ell=1\), write \(S=\{x\}\) and \(R=\{r\}\).
There are four further nice partitions with parts
\(\{H_{ar}^{\sigma}\}\), \(\{h_x,H_{xa}^{\alpha},H_{xr}^{\beta}\}\)
and \(\{H_{xa}^{-\alpha},H_{xr}^{-\beta},H_{ar}^{-\sigma}\}\),
where \(\alpha,\beta\in\{\pm1\}\) and \(\sigma=\alpha\beta\).
\end{enumerate}
\end{theorem}

\begin{proof}
Let \(\pi\) be a nice partition of \(F_{s,\ell}\). By
\eqref{eq:threshold},
\(\chi(\A(\Sigma[T]),t)=(t-\ell)\prod_{j=1}^{\ell}(t-j)\).
Applying Lemma~\ref{lem:universal}(2) successively to the vertices
of \(S\), we find that the multiset of part sizes is
\[
 \{1,3,\ldots,2s-1\}\uplus\{2s+1,\ldots,2s+\ell\}\uplus\{2s+\ell\}.
\]
Suppose first that \(s=\ell=1\). Then the part sizes are \(1,3,3\).
Since any two of \(h_x,H_{ar}^+,H_{ar}^-\) span a two-point line,
they lie in distinct parts. Thus one of them forms the singleton part.

If \(\{h_x\}\in\pi\), each of the two three-point lines through
\(h_x\) meets exactly two parts, so the two links on \(xa\) lie in
the same part, as do those on \(xr\). Since each remaining part
has size three and contains one link on \(ar\), this gives (1).
Suppose \(\{H_{ar}^{\sigma}\}\in\pi\). Since the part containing \(h_x\)
cannot contain a whole three-point line, it contains one link on
each of \(xa,xr\), say \(H_{xa}^{\alpha},H_{xr}^{\beta}\). The remaining three links cannot form a balanced
triangle, so \(-\alpha\beta\sigma=-1\), giving (2).
Conversely, label the parts in (2) \(A,B,C\) in the given order.
Each two-point line meets two parts, as does
each three-point line through \(h_x\). In a balanced triangle
containing \(H_{ar}^{\sigma}\), the two links incident with \(x\)
lie either both in \(B\) or both in \(C\). In a balanced triangle
containing \(H_{ar}^{-\sigma}\), one lies in \(B\) and the other
in \(C\). Thus every line
meets exactly two parts. A dependent transversal would lie on a line
meeting all three parts, so the partition is independent. Since every
line has at most three points and \(A\) is a singleton, the partition
is nice.

Suppose now that \(s\ell>1\). Then \(\pi\) has exactly one part
of size three. For each \((x,r)\in S\times R\), the localization
on \(\{x,a,r\}\) is \(F_{1,1}\). Suppose that the partition induced
on one such triple is as in (2). By the classification before
Lemma~\ref{lem:cycle-pairing}, its triangle part \(C\) is itself a
part of \(\pi\). Choose \((y,r')\in S\times R\) distinct from
\((x,r)\) with \(y=x\) or \(r'=r\). The partition induced on
\(\{y,a,r'\}\) must be as in (1), since (2) would give a second
triangle part of \(\pi\). But
\[
 |C\cap\A(\Sigma[\{y,a,r'\}])|=1,
\]
so a link forms a singleton part, contradicting (1), whose only
singleton on this triple is \(\{h_y\}\).

Thus, for each \(v\in T\) and \(x\in S\), the two links on \(vx\)
lie in the same part. Since \(\rk(\A(\Sigma[T]))=|T|\), the argument
in the proof of Lemma~\ref{lem:collar-centering}, with this observation
in place of Lemma~\ref{lem:paired-cycle-extension}, gives
\[
 \pi=\pi_{\mathcal B_S}\cup\{B_v\cup P_v:v\in T\},
\]
where each link in \(B_v\) meets \(v\).
Orient each link in \(B_v\) away from \(v\). By
Lemma~\ref{lem:centered-collar}(1), the two links on each \(ar\)
have opposite directions. All links directed from \(a\) to \(R\)
have the same sign \(\varepsilon\), since the balancing link of
any two of them is positive. As all links on \(R\) are positive,
Lemma~\ref{lem:centered-collar}(2) excludes a directed cycle on
\(R\). A topological ordering \(r_1,\ldots,r_\ell\) of \(R\)
therefore gives (1).

Conversely, in (1) orient each link in \(B_v\) away from \(v\).
Two outgoing links at \(v\) have distinct heads. If both heads lie
in \(R\), the links have the same sign, so their balancing link is
positive. Otherwise the heads form a double support. Every directed
cycle passes through \(a\) and uses opposite signs there. In any
induced subgraph with a link, the last remaining vertex of \(R\)
has outdegree one if \(a\) is present. Otherwise the penultimate
vertex has outdegree one. Thus Lemma~\ref{lem:centered-collar}
gives (1) for all \(s,\ell\ge1\).
\end{proof}

Bailey \cite[Theorem~3.3(b)]{Bailey} proposed a characterization of
factored signed-graphic arrangements with \(G^+=K_n\). When
\(L\ne\varnothing\), his condition~(iii) requires that \(\A(\Sigma)\)
be free and that either no negative link joins two unlooped vertices
or there is exactly one such link \(uv^-\) and \(G^-[L\cup\{u,v\}]\)
is complete. However, this condition is not necessary. Indeed, take
\(G^+=K_4\), \(G^-=K_4-34\) and \(L=\{1\}\). There are two negative
links \(23^-\) and \(24^-\) between unlooped vertices, yet
\(\A(\Sigma)=F_{1,2}\) is factored by Theorem~\ref{thm:collarstar}(1).

We now turn to the case where \(H\) is connected. More generally,
let \(H\) be any simple graph with two distinct nonadjacent vertices \(p,m\)
having no common neighbor. Let \(D_R\) be the edgeless graph on a
nonempty set \(R\) disjoint from \(V(H)\). Put \(J=K_R*H\),
\(\Delta=\Sigma(D_R,H;p,m)\) and \(U=V(\Delta)\).

For each perfect elimination order of \(J\) ending at \(p\) or \(m\),
orient each edge from its earlier to its later endpoint. Retain the
directions when switching at \(m\) and identifying \(p,m\) with \(a\).
For \(v\in U\), let \(B_v\) consist of the outgoing links at \(v\).

\begin{theorem}\label{thm:collaractive}
Suppose that \(p,m\) belong to the same component of \(H\). Then
\(\A(\widehat\Delta)\) is factored if and only if \(H\) is chordal.
The nice partitions of \(\A(\widehat\Delta)\) are precisely those
of the form
\[
 \pi=\pi_S\cup\{B_v\cup P_v:v\in U\},
\]
for any nice partition \(\pi_S\) of \(\mathcal B_S\) and any perfect
elimination order of \(J\) ending at \(p\) or \(m\).
\end{theorem}

\begin{proof}
Since \(R\ne\varnothing\), both \(J\) and \(\Delta\) are connected.
Let \(P=(v_1,\ldots,v_k)\) be a shortest path in \(H\) from
\(v_1=p\) to \(v_k=m\). Since \(p,m\) are nonadjacent and have no
common neighbor, \(k=|V(P)|\ge4\). Identifying \(p,m\) gives the
induced cycle \(a,v_2,\ldots,v_{k-1},a\) in \(\Delta\) with
\(v_{k-1}a^-\) as its only negative link.
As in the proof of Proposition~\ref{prop:threshold},
\(M(\Delta)\cong M(J)\) under \(pu\leftrightarrow au^+\),
\(mu\leftrightarrow au^-\), with all other edges unchanged.

Suppose that \(\pi\) is a nice partition of \(\A(\widehat\Delta)\).
By Lemma~\ref{lem:collar-centering},
\(\pi=\pi_S\cup\{B_v\cup P_v:v\in U\}\), where \(\pi_S\) and
\((B_v)_{v\in U}\) are nice partitions of \(\mathcal B_S\) and \(\A(\Delta)\),
respectively, and each link in \(B_v\) meets \(v\).
Regard the \(B_v\) as parts of a nice partition of \(\A(J)\).
Each edge in \(B_a\) is incident with \(p\) or \(m\). Since \(pm\notin E(J)\),
an edge at \(p\) and an edge at \(m\) span a two-point line.
Thus all edges in \(B_a\) meet the same vertex \(q\in\{p,m\}\). Orient these
edges away from \(q\) and those in \(B_v\) away from \(v\) for
\(v\ne a\). A directed cycle would be a dependent partial transversal.
Any two out-neighbors of a vertex are adjacent, since otherwise
the two outgoing edges would span a two-point line in one part.
The other vertex in \(\{p,m\}\) is a sink, so take a topological ordering ending
there. The later neighbors of each vertex are precisely its
out-neighbors. Thus this is a perfect elimination order of \(J\)
giving the original partition, and its restriction to \(H\) shows
that \(H\) is chordal.

Conversely, suppose that \(H\) is chordal. Then \(J=K_R*H\)
is chordal, so by Dirac's theorem \cite{Dirac} we may choose a
perfect elimination order ending at either \(p\) or \(m\). In any such order
only the last vertex has no later neighbor, since deleting a
simplicial vertex preserves connectivity. By Lemma~\ref{lem:vertex-free}(1),
the nonempty outgoing stars are the successive differences of a
maximal modular chain and form a nice partition of \(\A(J)\).
Identifying \(p,m\) thus gives one nonempty part \(B_v\) at
each \(v\in U\). Lemma~\ref{lem:collar-centering} now gives
the stated extension of any nice partition of \(\mathcal B_S\).
\end{proof}

\subsubsection{Components with an empty interface}
\label{sec:graphical-pieces}

Suppose \(S=\varnothing\) and write \(\Sigma[T]=\Sigma(D_R,H;p,m)\)
as above. Each edge \(bc\) of \(D_R\) gives a triangle \(abc\) of
double supports. Thus \(|E(D_R)|\le1\) by condition~(2) of
Theorem~\ref{thm:nice}. If \(D_R\) is edgeless, possibly with
\(R=\varnothing\), then \(M(\Sigma[T])\cong M(K_R*H)\) by the proof
of Proposition~\ref{prop:threshold}. Since \(H\) is chordal, so is
\(K_R*H\).

Suppose \(E(D_R)=\{bc\}\) and \(T=\{a,b,c\}\). Then
\(\A(\Sigma[T])\) is the Weyl arrangement of type \(D_3\).
In the graphic arrangement of \(K_4\) on \(y_0=0\), put
\[
 y_1=x_b+x_c,\qquad y_2=x_a+x_c,\qquad y_3=x_a+x_b.
\]
This change of coordinates has determinant \(2\), and the six
differences \(y_i-y_j\), \(0\le i<j\le3\), give the defining forms
of \(\A(\Sigma[T])\) up to sign. Thus \(M(\Sigma[T])\cong M(K_4)\).
In both cases \(M(\Sigma[T])\) is the cycle matroid of a chordal
graph and hence is supersolvable and binary. By
\cite[Theorem~1.2]{LW}, the nice partitions of \(\A(\Sigma[T])\)
are precisely those induced by maximal modular chains of \(M(\Sigma[T])\).

Now suppose \(E(D_R)=\{bc\}\) and \(|T|>3\). Put
\(Q=R\setminus\{b,c\}\) and \(H'=K_Q*H\). Then
\[
 K_R*H=K_{\{b,c\}}*H',\qquad
 \Sigma[T]=\Sigma(K_{\{b,c\}},H';p,m).
\]
Here \(H'\) is chordal and \(N_{H'}(p)\cap N_{H'}(m)=Q\).
Since \(|V(H')|=|T|-1>2\), \(H'\) is connected by
Lemma~\ref{lem:terminal-marks}. The path \(H\) in Figure~\ref{fig:split-model}
corresponds to \(H'\) here, with \(b=r\), \(c=s\) and \(Q=\{u\}\).
Theorem~\ref{thm:Dthree} applied to \(H'\) gives all nice partitions
of \(\A(\Sigma[T])\) in this case.

For the following theorem, let \(R=\{b,c\}\) and \(D_R=K_R\).
Let \(H\) be any simple graph with two distinct nonadjacent vertices \(p,m\),
possibly with common neighbors. Put \(J=K_R*H\) and
\[
 \mathcal B=\A(\Sigma(D_R,H;p,m)),\qquad H_0=H_{bc}^-,\qquad
 \mathcal B'=\mathcal B\setminus\{H_0\}.
\]

We identify \(\mathcal B'\) with \(E(J)\) under
\(av^+\leftrightarrow pv\), \(av^-\leftrightarrow mv\), with all
other edges unchanged. For a perfect elimination order \(\prec\) of
\(J\), let \(B_v=\{vw\in E(J):v\prec w\}\) be the outgoing star at \(v\).

\begin{theorem}\label{thm:Dthree}
Suppose that \(p,m\) belong to the same component of \(H\). Then
\(\mathcal B\) is factored if and only if \(H\) is chordal.
The nice partitions of \(\mathcal B\) are precisely those of the form
\[
 \pi=\{\{H_0,bq,cq\}\}\cup\{B_v:v\ne q,\ B_v\ne\varnothing\},
\]
where \(q\in\{p,m\}\) and the \(B_v\) are given by a perfect
elimination order of \(J\) satisfying \(B_q=\{bq,cq\}\).
\end{theorem}

\begin{proof}
As in the proof of Proposition~\ref{prop:threshold}, adjoin an unused
coordinate \(x_0\) and put \(y_p=x_a+x_0\), \(y_m=-x_a+x_0\) and
\(y_v=x_v+x_0\) for \(v\in V(J)\setminus\{p,m\}\). Under this change
of coordinates, \(\mathcal B'\) is the graphic arrangement of \(J\)
and \(H_0\) has defining form
\[
 f=x_b+x_c=y_b+y_c-y_p-y_m=(y_b-y_p)+(y_c-y_m)=(y_c-y_p)+(y_b-y_m).
\]
For \(Y\subseteq E(J)\) and \(q\in\{p,m\}\), we have
\[
 H_0\in\cl_{\mathcal B}(Y)\quad\Longrightarrow\quad
 \cl_{\mathcal B'}(Y)\cap\{bq,cq\}\ne\varnothing.
\]
Indeed, let \(U\) be the vertex set of the component of \((V(J),Y)\)
containing \(q\). If \(b,c\notin U\), its indicator vector
\(\mathbf 1_U\) lies in every hyperplane of \(Y\) but not in \(H_0\),
since \(f(\mathbf 1_U)\in\{-1,-2\}\) and \(\operatorname{char}\K\ne2\).
Otherwise a path in \(Y\) from \(q\) to \(b\) or \(c\) gives the assertion.

Suppose that \(\pi\) is a nice partition of \(\mathcal B\).

\smallskip
\noindent\textit{Claim.} The part of \(\pi\) containing \(H_0\) is
either \(\{H_0,bp,cp\}\) or \(\{H_0,bm,cm\}\).

\begin{proof}[Proof of Claim]
\renewcommand{\qedsymbol}{\(\diamond\)}
As shown above, the six links on \(a,b,c\) represent \(M(K_4)\).
Hence the induced partition has part sizes \(1,2,3\).
A star part of size three would contain opposite links on a two-point line.
Thus the part \(B\) of size three is a triangle part and hence a part
of \(\pi\) by the classification before Lemma~\ref{lem:cycle-pairing}.

Let \(P\) be a shortest \(p\)--\(m\) path in \(H\) and put \(k=|V(P)|\).
Since \(P\) is induced, the subgraph on \(a,b,c\) and the internal
vertices of \(P\) is \(\Delta=\Sigma(D_R,P;p,m)\). Its arrangement in
\(\K^{k+1}\) has rank \(k+1\) and, by \eqref{eq:threshold},
\[
 \chi(\A(\Delta),t)
 =(t-1)(t-3)\frac{(t-2)(t-3)^{k-1}}{t-2}=(t-1)(t-3)^k.
\]
Thus the induced partition \(\rho\) consists of a singleton and
\(k\) parts of size three, one of which is \(B\).

Identifying \(p\) and \(m\) in \(P\) gives an induced unbalanced
cycle \(C\) of length \(k-1\). When \(k=3\), \(C\) consists of two
opposite links. Since \(\Delta\) is loopless,
\(E(C)=\A(\Delta[V(C)])\) is a flat of \(M(\Delta)\).
By localization and \eqref{eq:framerank},
\(\lvert\rho_{E(C)}\rvert=\rk(E(C))=k-1\). Thus the links of \(C\)
lie in distinct parts, and only \(B\) and one other part \(D\) of
\(\rho\) are disjoint from \(E(C)\). For each \(v\in V(\Delta)\),
localization gives \(|\rho_{\A(\Delta-v)}|=\rk(\A(\Delta-v))\le k<|\rho|\).
Thus some part of \(\rho\) is disjoint from \(\A(\Delta-v)\) and hence
is centered at \(v\) (see also \cite[Lemma~3.1]{LWZsigned}).
Since \(b,c\notin V(C)\) and \(B\) is not a star part, this part must
be \(D\) for both \(b\) and \(c\). Hence \(D\) consists of the
remaining link on \(bc\).

A part of \(\rho\) centered at \(a\) is neither \(B\) nor \(D\).
It has size three and contains exactly one cycle link \(au^\sigma\).
Its other two links are those on \(ab,ac\) outside \(B\).
Since \(bu,cu\) carry only positive links, a link of sign \(-\sigma\)
on \(ab\) or \(ac\) would span a two-point line with \(au^\sigma\).
Hence both have sign \(\sigma\) and the links of \(B\) on \(ab,ac\)
have sign \(-\sigma\). Since \(B\) is
unbalanced, its third link is \(H_0\).
\end{proof}

Write \(B=\{H_0,bq,cq\}\) with \(q\in\{p,m\}\). Deleting \(H_0\) gives
an independent partition \(\pi'\) of \(\mathcal B'\). Let \(Y\)
be a nonempty flat of \(M(\mathcal B')\). If \(H_0\notin\cl_{\mathcal B}(Y)\),
then \(Y\) is a flat of \(M(\mathcal B)\) and \(\pi'_Y=\pi_Y\).
Otherwise,
\(\cl_{\mathcal B}(Y)=Y\cup\{H_0\}\) and \(Y\) contains \(bq\) or
\(cq\) by the above implication. Thus \(B\) meets \(Y\cup\{H_0\}\)
in at least two elements, so a singleton on \(Y\cup\{H_0\}\) remains
a singleton on \(Y\). Hence \(\pi'\) is nice.

Since \(b,c\) are adjacent to every other vertex, \(J\) is
\(2\)-connected. By the \(2\)-connected case in the proof of
\cite[Theorem~1.2]{LWZ}, the parts of \(\pi'\) are the nonempty
outgoing stars of a perfect elimination order of \(J\). The part
\(\{bq,cq\}\) is centered at \(q\), so \(B_q=\{bq,cq\}\).
Restricting this order to \(H\) shows that \(H\) is chordal.

Conversely, suppose that \(H\) is chordal. By Dirac's theorem
\cite{Dirac}, for each \(q\in\{p,m\}\) we may choose a perfect elimination
order of \(H\) ending at \(q\). Appending \(b,c\) gives a perfect elimination
order of \(J\) with \(B_q=\{bq,cq\}\). For any perfect elimination order
of \(J\) satisfying \(B_q=\{bq,cq\}\), the nonempty outgoing stars
form a nice partition \(\pi'\) of \(\mathcal B'\) by
Lemma~\ref{lem:vertex-free}(1). Add \(H_0\) to
\(B_q\) to obtain \(\pi\). If \(I\cup\{H_0\}\) is a partial transversal
of \(\pi\) with \(I\subseteq E(J)\), then \(I\cup\{bq\}\) and
\(I\cup\{cq\}\) are independent. Thus neither \(bq\) nor \(cq\)
lies in \(\cl_{\mathcal B'}(I)\), so \(H_0\notin\cl_{\mathcal B}(I)\).
Hence \(\pi\) is independent.

Let \(X\) be a nonempty flat of \(M(\mathcal B)\). If \(H_0\notin X\),
then \(\pi_X=\pi'_X\). Otherwise put \(Y=X\setminus\{H_0\}\), a flat
of \(M(\mathcal B')\). If \(Y\cap B_q=\varnothing\), then \(\{H_0\}\)
is a part of \(\pi_X\). If \(B_q\subseteq Y\), a singleton of
\(\pi'_Y\) lies outside \(B_q\) and remains a singleton of \(\pi_X\).

Suppose \(Y\cap B_q=\{bq\}\), the other case being symmetric.
Write \(\{p,m\}=\{q,q'\}\). Since \(f=(y_b-y_q)+(y_c-y_{q'})\),
flatness of \(X\) gives \(cq'\in Y\). The component of \((V(J),Y)\)
containing \(cq'\) does not contain \(q\), since otherwise
\(cq\in Y\) by flatness. Its edge set is a nonempty flat of
\(M(\mathcal B')\), so the induced partition has a singleton.
Each part of \(\pi'\) is an outgoing star, so its edges in \(Y\) lie in
one component. Thus this singleton remains a singleton on \(Y\)
and, since it lies outside \(B_q\), also on \(X\). Hence \(\pi\) is nice.
\end{proof}

\subsection{Reconstruction of nice partitions and supersolvability}
\label{sec:nice-rules}

To glue nice partitions, we return to the setting of
Lemma~\ref{lem:free-gluing}. Let \(\Sigma\) be a signed graph on
\([n]=S\sqcup W_1\sqcup W_2\) such that \(\Sigma[S]\) is full and
no link joins \(W_1\) to \(W_2\). Put \(\A_i=\A(\Sigma[S\cup W_i])\)
for \(i=1,2\). Then
\[
 \A(\Sigma)=\A_1\cup\A_2,\qquad \A_1\cap\A_2=\mathcal B_S.
\]

\begin{theorem}\label{thm:seam}
A partition \(\pi\) of \(\A(\Sigma)\) is nice if and only if
the following conditions hold.
\begin{enumerate}
\item The induced partitions \(\pi_{\A_1}\) and \(\pi_{\A_2}\) are nice.
\item For each \(B\in\pi\), \(B\subseteq\A_1\) or \(B\subseteq\A_2\).
\end{enumerate}
\end{theorem}

\begin{proof}
Suppose that \(\pi\) is nice. Since \(\A_1,\A_2\) are flats, (1)
follows by localization. As no link joins \(W_1\) to \(W_2\), a
hyperplane in \(\A_1\setminus \mathcal B_S\) and one in \(\A_2\setminus \mathcal B_S\)
span a two-point line by Section~\ref{sec:preliminaries}. The
singleton condition gives (2).

Conversely, suppose that (1) and (2) hold. For a flat \(F\) of
\(M(\Sigma)\), let \(s(F)\) be the number of singleton parts of
\(\pi_F\). By the observation at the beginning of
Section~\ref{sec:local-partitions}, it suffices to show that
\(|\pi_F|=\rk(F)\) and \(s(F)\ge1\) for every nonempty flat \(F\).

The links and loops in each connected component of the signed graph
of \(F\) form a flat, obtained by intersecting \(F\) with the flat
on the vertices of that component. Two hyperplanes in distinct
components span a two-point line, since any third hyperplane on the
line would belong to \(F\) and join the components. If they belonged
to the same part, then by (2) both would lie in some \(\A_i\),
contrary to the singleton condition for \(\pi_{\A_i}\) in (1). Since distinct
components meet disjoint sets of parts and their defining forms have
disjoint supports, \(\rk(F)\), \(|\pi_F|\) and \(s(F)\) are
additive over the components.

We may therefore assume that all links and loops of \(F\) lie in
one component with vertex set \(U\). Put \(D=U\cap S\),
\(F_i=F\cap\A_i\) for \(i=1,2\) and \(F_0=F\cap \mathcal B_S\).
If the component is unbalanced, its defining forms span the full coordinate
space on \(U\), so \(F_0=\mathcal B_D\) by flatness. If it is balanced,
switch all its links to positive. Their defining forms span the subspace
on \(U\) with coefficient sum zero, so \(F_0=\A(K_D)\) in this
switching. In either case \(\langle F_0\rangle\) consists of the
forms in \(\langle F\rangle\) supported on \(S\). Thus
\[
 \langle F_0\rangle\subseteq\langle F_1\rangle\cap\langle F_2\rangle
 \subseteq\langle F\rangle\cap\langle \mathcal B_S\rangle=\langle F_0\rangle.
\]

By (2), each \(B\in\pi\) lies in some \(\A_i\). Thus
\(B\cap F=B\cap F_i\) and \(B\cap F_j=B\cap F_0\) for \(j\ne i\).
Counting parts and singletons gives
\begin{equation}\label{eq:seam-counts}
\begin{aligned}
 |\pi_F|&=|\pi_{F_1}|+|\pi_{F_2}|-|\pi_{F_0}|,\\
 s(F)&=s(F_1)+s(F_2)-s(F_0).
\end{aligned}
\end{equation}
By (1) and localization, \(\pi_{F_i}\) is nice for \(i=0,1,2\).
Since \(F=F_1\cup F_2\), \eqref{eq:seam-counts} and the dimension
formula give
\[
 |\pi_F|=\rk(F_1)+\rk(F_2)-\rk(F_0)=\rk(F).
\]

If \(F_0=\varnothing\), then \(s(F)=s(F_1)+s(F_2)\ge1\), since
\(F\ne\varnothing\). Otherwise put \(m=|D|\). The nonzero roots
of \(\chi(F_0,t)\) are \(1,3,\ldots,2m-1\) for \(\mathcal B_D\) by
Lemma~\ref{lem:universal}(2) and \(1,2,\ldots,m-1\) for
\(\A(K_D)\) by the chromatic polynomial of \(K_D\).
Hence \(s(F_0)=1\) and, as both \(F_1,F_2\) are nonempty,
\(s(F)=s(F_1)+s(F_2)-1\ge1\).
\end{proof}

Let \(\pi_i\) be a nice partition of \(\A_i\) for \(i=1,2\), and
suppose that \(\pi_1,\pi_2\) induce the same partition \(\rho\) of
\(\mathcal B_S\). Then \(\pi_1,\pi_2\) extend to a nice partition of
\(\A(\Sigma)\) if and only if
\[
 \rho\subseteq\pi_1\cup\pi_2.
\]
Indeed, for \(C\in\rho\), let \(P_i\) be the part of \(\pi_i\)
containing \(C\). In any common extension, the part containing \(C\)
must be \(P_1\cup P_2\). Since \(P_i\cap \mathcal B_S=C\), this union satisfies
Theorem~\ref{thm:seam}(2) if and only if \(P_1=C\) or \(P_2=C\).
By (2), all parts disjoint from \(\mathcal B_S\) must remain unchanged in
any nice extension. Thus, when the condition holds, these parts
together with the unions \(P_1\cup P_2\) for \(C\in\rho\) give the
unique nice extension by Theorem~\ref{thm:seam}. For
\(S=\varnothing\), the extension is \(\pi_1\cup\pi_2\). For
\(S=\{s\}\), the condition reduces to \(\{h_s\}\in\pi_1\cup\pi_2\).

We next determine how a nice partition extends when an unlooped
bias-simplicial vertex \(v\) of \(\Sigma\) is restored. Put
\(\A_0=\A(\Sigma-v)\) and \(P=\{\sigma x_u:vu^\sigma\text{ is a link of }\Sigma\}\).
For \(a\in P\), let \(N_a=\ker(x_v-a)\), so that
\(\A(\Sigma)=\A_0\sqcup\{N_a:a\in P\}\).
By bias-simpliciality, \(e_{a,b}=\ker(a-b)\in\A_0\) for distinct
\(a,b\in P\). If \(P=\varnothing\), restoring \(v\) adds no hyperplane.
Suppose \(d=|P|>0\). For each ordering \(a_1,\ldots,a_d\) of \(P\), put
\begin{equation}\label{eq:restore-rule}
 B_j=\{e_{a_j,a_i}:j<i\le d\},\qquad 1\le j<d.
\end{equation}

\begin{theorem}\label{thm:ear}
Let \(\pi_0\) be a nice partition of \(\A_0\). The nice extensions of
\(\pi_0\) to \(\A(\Sigma)\) are precisely those obtained as follows.
Choose an ordering \(a_1,\ldots,a_d\) of \(P\)
and an integer \(0\le k<d\) such that \(B_j\in\pi_0\) for \(1\le j\le k\).
Adjoin \(N_{a_j}\) to \(B_j\) for \(1\le j\le k\) and take
\(\{N_{a_{k+1}},\ldots,N_{a_d}\}\) as one further part.
\end{theorem}

\begin{proof}
For distinct \(a,b\in P\), the line through \(N_a,N_b\) is
\(\{N_a,N_b,e_{a,b}\}\) by Section~\ref{sec:preliminaries}.
For \(b=-a\) this follows since \(v\) has no loop. Otherwise
the three links form a balanced triangle. For distinct \(a',b'\in P\),
comparison of coefficients gives
\[
 e_{a,b}=e_{a',b'}\quad\Longleftrightarrow\quad
 \{a',b'\}=\{a,b\}\quad\text{or}\quad\{a',b'\}=\{-a,-b\}.
\]
In particular, for fixed \(a\) the \(e_{a,b}\) are distinct as \(b\) varies.

Let \(\pi\) be a nice extension of \(\pi_0\) to \(\A(\Sigma)\).
By Lemma~\ref{lem:vertex-free}(1),
\(|\pi|-|\pi_0|=\rk(\A(\Sigma))-\rk(\A_0)=1\).
Thus exactly one part of \(\pi\) is disjoint from \(\A_0\), say
\(\{N_q:q\in Q\}\). Let \(D_a\) be the part containing \(N_a\).
If \(D_a\ne D_b\), then \(e_{a,b}\in D_a\cup D_b\),
since every line meets exactly two parts. In particular,
\(e_{a,q}\in D_a\) for \(a\in P\setminus Q\) and \(q\in Q\).
If \(e\in D_a\cap\A_0\), the line through \(e,N_a\)
contains a third hyperplane by the singleton condition. Since \(\A_0\)
is a flat, this hyperplane is \(N_c\) for some \(c\ne a\). Hence \(e=e_{a,c}\).

\smallskip
\noindent\textit{Claim.} Each part of \(\pi\) meeting \(\A_0\)
contains at most one hyperplane outside \(\A_0\).

\begin{proof}[Proof of Claim]
\renewcommand{\qedsymbol}{\(\diamond\)}
Suppose \(D_a=D_b=B\) for distinct \(a,b\in P\setminus Q\).
Take \(q\in Q\) and interchange \(a,b\) if necessary so that \(b\ne-q\).
Then \(e_{a,q},e_{b,q}\in B\). Since \(e_{a,q}\in D_b\cap\A_0\),
we have \(e_{a,q}=e_{b,c}\) for some \(c\ne b\). As \(b\notin\{a,q\}\),
this gives \(\{b,c\}=\{-a,-q\}\), so \(b=-a\) and \(c=-q\).
Hence \(a,q\) involve distinct coordinates and
\(\{e_{a,-a},e_{q,-q},e_{a,q},e_{-a,q}\}\) is a four-point line.
Now \(e_{a,-a}\notin B\), since otherwise \(B\) would contain
the line through \(N_a,N_{-a}\). Also
\(e_{q,-q}\notin B\), since it spans a two-point line with \(N_a\).
Thus \(B\) meets the four-point line in exactly two elements,
contrary to the part sizes \(1,3\).
\end{proof}

For distinct \(a,b\in P\setminus Q\), write \(a\prec b\) if
\(e_{a,b}\in D_a\). By the claim, exactly one of \(a\prec b\) and
\(b\prec a\) holds. If \(a\prec b\prec c\) and \(c\prec a\), then
\(e_{a,b},e_{b,c},e_{c,a}\) lie in distinct parts of \(\pi_0\), whereas
\((a-b)+(b-c)+(c-a)=0\), contrary to independence. Thus \(\prec\)
is a total order. Write \(P\setminus Q=\{a_1,\ldots,a_k\}\) in
this order and append the elements of \(Q\) in any order.
For \(j\le k\) and \(i\ne j\), we have \(e_{a_j,a_i}\in D_{a_j}\)
if and only if \(i>j\), by the definition of \(\prec\) for \(i\le k\)
and since \(a_i\in Q\) for \(i>k\). Every element of \(D_{a_j}\cap\A_0\)
is of the form \(e_{a_j,b}\), so \(D_{a_j}\cap\A_0=B_j\) by
\eqref{eq:restore-rule}. Thus \(\pi\) determines \(k\) and
\(a_1,\ldots,a_k\) uniquely, while \(Q\) may be ordered arbitrarily.

Conversely, let \(\pi\) be obtained as in the statement. The parts
\(B_1,\ldots,B_k\) are distinct since \(|B_j|=d-j\).
For a nonempty flat \(F\) of \(M(\Sigma)\), put \(F_0=F\cap\A_0\)
and \(J=\{i:N_{a_i}\in F\}\). Since \(\pi\) induces \(\pi_0\) on
\(\A_0\), \(\pi_{F_0}=(\pi_0)_{F_0}\) is nice by localization.
If \(J=\varnothing\), then \(\pi_F=\pi_{F_0}\).
Suppose \(J\ne\varnothing\). Since \(\A_0\)
is a modular coatom by Lemma~\ref{lem:vertex-free}(1) and
\(F\vee\A_0=\A(\Sigma)\), we have \(\rk(F)=\rk(F_0)+1\).
For \(j\in J\) and \(i\ne j\), flatness
gives \(e_{a_j,a_i}\in F_0\) if and only if \(i\in J\). Thus by
\eqref{eq:restore-rule},
\[
 B_j\cap F_0=\{e_{a_j,a_i}:i\in J,\ i>j\}
 \qquad(j\in J,\ j\le k).
\]
Let \(m=\max J\). If \(m\le k\), then \(B_m\cap F_0=\varnothing\).
If \(m>k\), then \(N_{a_m}\) lies in the new part. For each
\(j\in J\) with \(j\le k\) and \(j<m\), we have
\(e_{a_j,a_m}\in B_j\cap F_0\). Thus the part containing \(N_{a_m}\)
is the only part meeting \(F\) but not \(F_0\). It follows that
\[
 |\pi_F|=|\pi_{F_0}|+1=\rk(F_0)+1=\rk(F).
\]
Hence \(\pi\) is independent.

Put \(r=|J\cap\{k+1,\ldots,d\}|\). If \(r\le1\), the part
containing \(N_{a_m}\) meets \(F\) in a singleton. If \(r\ge2\),
then \(F_0\ne\varnothing\), since it contains \(e_{a_i,a_j}\)
for any two distinct \(i,j\in J\). Moreover,
\(|B_j\cap F_0|\ge r\) for every \(j\in J\) with \(j\le k\).
Thus every singleton of the nice partition \(\pi_{F_0}\) remains
a singleton of \(\pi_F\).
Hence \(\pi\) is nice.
\end{proof}

\begin{proof}[Proof of Theorem~\ref{thm:nice}]
Necessity was proved in Section~\ref{sec:coordinate}. Conversely,
suppose that \(\A(\Sigma)\) is free and that (1) and (2) hold.
By (1) and Corollary~\ref{cor:coordinate-equivalence}, choose
a nice partition \(\pi_L\) of \(\A(\Sigma[L])\). Let \(T_1,\ldots,T_r\)
be the vertex sets of the unlooped components of \(\Sigma_0\). By
Proposition~\ref{prop:unbalanced-saturation}, their respective interfaces
\(S_1,\ldots,S_r\) are full. As observed at the beginning of
Section~\ref{sec:terminal-partitions}, (2) holds for \(\Sigma_0\).
For each \(i\), the partition \(\rho_i=(\pi_L)_{\mathcal B_{S_i}}\) is nice by
localization. Choose a nice partition \(\pi_i\) of
\(\A(\Sigma[T_i\cup S_i])\) such that \(\rho_i\subseteq\pi_i\).
This is possible by Proposition~\ref{prop:simple-collar-partitions} and
Theorems~\ref{thm:collarstar}(1) and~\ref{thm:collaractive} if
\(S_i\ne\varnothing\), and by Section~\ref{sec:graphical-pieces} otherwise.

Put \(U_0=L\), \(\tau_0=\pi_L\) and
\[
 U_i=U_{i-1}\cup T_i,\qquad
 \tau_i=\tau_{i-1}\cup(\pi_i\setminus\rho_i)\qquad(1\le i\le r).
\]
As in the proof of Theorem~\ref{thm:free}, no link joins \(T_i\) to
\(U_{i-1}\setminus S_i\). Since \(\rho_i\subseteq\pi_i\), every part
of \(\pi_i\setminus\rho_i\) is disjoint from \(\A(\Sigma[U_{i-1}])\).
Thus \(\pi_L\subseteq\tau_i\) for all \(i\). Since
\((\tau_{i-1})_{\mathcal B_{S_i}}=\rho_i\), \(\tau_i\) induces
\(\tau_{i-1}\) on \(\A(\Sigma[U_{i-1}])\) and \(\pi_i\) on
\(\A(\Sigma[T_i\cup S_i])\). Hence, by Theorem~\ref{thm:seam}
and induction, \(\tau_r\) is a nice partition of
\(\A(\Sigma[U_r])=\A(\Sigma_0)\). Restore the deleted vertices in
reverse order. An isolated vertex leaves the partition unchanged.
Otherwise, taking \(k=0\) in Theorem~\ref{thm:ear} gives a nice
extension by putting all new links in one part. Hence
\(\A(\Sigma)\) is factored.
\end{proof}

Under the same assumptions, we obtain all nice partitions of
\(\A(\Sigma)\) as follows. Choose
\(\pi_L,\pi_1,\ldots,\pi_r\) as in the preceding proof, replacing
\(\rho_i\subseteq\pi_i\) by
\((\pi_i)_{\mathcal B_{S_i}}=\rho_i=(\pi_L)_{\mathcal B_{S_i}}\) for each \(i\).
Put \(I=\{i:\rho_i\nsubseteq\pi_i\}\). By Section~\ref{sec:collar-partitions},
\(i\in I\) precisely when \(\pi_i\) is one of the four partitions
of \(F_{1,1}\) in Theorem~\ref{thm:collarstar}(2). Write \(S_i=\{s_i\}\)
for \(i\in I\). Then \(\pi_L,\pi_1,\ldots,\pi_r\) admit a common
nice extension to \(\A(\Sigma_0)\) if and only if the \(s_i\),
\(i\in I\), are pairwise distinct
and \(\{h_{s_i}\}\in\pi_L\) for all \(i\in I\).

Indeed, for \(i\in I\), any such extension puts \(h_{s_i}\) and
two links from \(s_i\) to \(T_i\) in the same part. By
Theorem~\ref{thm:seam}(2) applied to
\(\A(\Sigma[T_i\cup\{s_i\}])\) and \(\A(\Sigma_0-T_i)\), this part
meets the latter only in \(h_{s_i}\), giving both conditions.
Conversely, the \(\pi_i\) with \(i\in I\) then enlarge distinct
singletons of \(\pi_L\), leaving the induced partition on
\(\A(\Sigma[L])\) unchanged. For \(i\notin I\), we glue as before.
By the criterion following Theorem~\ref{thm:seam}, gluing in any order
gives the unique common nice extension
\[
 \tau=\left(\pi_L\setminus\{\{h_{s_i}\}:i\in I\}\right)
 \cup\bigcup_{i=1}^r(\pi_i\setminus\rho_i).
\]
Here \(\pi_i\setminus\rho_i=\pi_i\) for \(i\in I\), since
\(\rho_i=\{\{h_{s_i}\}\}\) and \(\{h_{s_i}\}\notin\pi_i\).
Restore the deleted vertices in reverse order, using any extension in
Theorem~\ref{thm:ear} whenever links are added. Conversely, every nice
partition of \(\A(\Sigma)\) induces on \(\A(\Sigma_0)\) the partition
\(\tau\) determined by its localizations to \(\A(\Sigma[L])\) and
each \(\A(\Sigma[T_i\cup S_i])\). Localizing at each deletion shows
that the reverse step either leaves the partition unchanged or gives
one of the extensions in Theorem~\ref{thm:ear}.

\begin{proof}[Proof of Theorem~\ref{thm:ss}]
Suppose that \(\A(\Sigma)\) is supersolvable. Then it is free and factored.
Let \(\mathcal B\) be a localization of \(\A(\Sigma)\).
Suppose that \(\mathcal B\) has rank at least two and that the nonzero
roots of \(\chi(\mathcal B,t)\) are \(1,3,\ldots,3\). By localization,
\(\mathcal B\) is supersolvable. Let \(F_1\subsetneq F_2\) be the first
two nonempty flats in a maximal modular chain of \(M(\mathcal B)\).
The successive differences form a nice partition, so their sizes
are the nonzero roots of \(\chi(\mathcal B,t)\).
Since \(|F_1|=1\), we have \(|F_2\setminus F_1|=3\). Thus \(F_2\)
is a four-point line and, by Section~\ref{sec:preliminaries},
\[
 F_2=\{h_u,h_v,H_{uv}^+,H_{uv}^-\}\qquad(u\ne v).
\]
In particular, \(\mathcal B\) contains at least two coordinate hyperplanes.

(1) Suppose that an unbalanced unlooped component has nonempty
interface \(S\). Let \(W\) be the vertex set of an induced unbalanced
cycle in this component, put \(d=|W|\ge2\) and choose \(s\in S\).
By the rank formula~\eqref{eq:framerank},
\(\rk(\A(\Sigma[W]))=d=|\A(\Sigma[W])|\), so
\(\chi(\A(\Sigma[W]),t)=(t-1)^d\). By Lemma~\ref{lem:cyclecollar},
\(ws\) is a double support for every \(w\in W\). Hence, for
\(\mathcal B=\A(\Sigma[W\cup\{s\}])\) in \(\K^{d+1}\),
Lemma~\ref{lem:universal}(2) gives
\[
 \chi(\mathcal B,t)=(t-1)\chi(\A(\Sigma[W]),t-2)=(t-1)(t-3)^d.
\]
But this localization contains only one coordinate hyperplane,
\(h_s\), a contradiction.

(2) Let \(U\) be the vertex set of an unlooped component containing
a triangle of double supports and put \(T=U\cap V(\Sigma_0)\).
By (1) and Proposition~\ref{prop:unbalanced-saturation}(2), \(T\)
is the vertex set of an unlooped component of \(\Sigma_0\) with
empty interface. The proof of that proposition shows that every double
support of \(\Sigma[U]\) survives the reduction. Hence \(\Sigma[T]\)
contains the triangle, which is unique by Theorem~\ref{thm:nice}(2).
Suppose \(|T|>3\). As in Section~\ref{sec:graphical-pieces}, after
switching we may write
\[
 \Sigma[T]=\Sigma(K_{\{b,c\}},H';p,m),
\]
where \(H'\) is connected. Identifying \(p,m\) gives the vertex \(a\),
and \(abc\) is the triangle of double supports.
Let \(P\) be a shortest \(p\)--\(m\) path in \(H'\) and put
\(k=|V(P)|\ge3\). Since \(P\) is induced, the subgraph on \(a,b,c\)
and the internal vertices of \(P\) is \(\Sigma(K_{\{b,c\}},P;p,m)\).
As in the proof of Theorem~\ref{thm:Dthree}, the corresponding
localization \(\mathcal B\) in \(\K^{k+1}\) satisfies
\[
 \chi(\mathcal B,t)=(t-1)(t-3)^k.
\]
But this localization contains no coordinate hyperplane, again a
contradiction. Thus \(|T|=3\), as required.

Conversely, suppose that \(\A(\Sigma)\) is factored and that (1)
and (2) hold. Then \(\A(\Sigma)\) is free by Theorem~\ref{thm:nice}.
By Proposition~\ref{prop:unbalanced-saturation}, the balanced unlooped
components of \(\Sigma\) are deleted entirely and the unbalanced ones
retain their interfaces, which are empty by (1). Let \(T_1,\ldots,T_r\)
be the vertex sets of the unlooped components of \(\Sigma_0\). Then
\[
 \A(\Sigma_0)=\A(\Sigma[L])\times\prod_{i=1}^r\A(\Sigma[T_i]).
\]
By localization, \(\A(\Sigma[L])\) is factored and hence supersolvable
by Corollary~\ref{cor:coordinate-equivalence}. By (2), each \(\Sigma[T_i]\)
either has no triangle of double supports or consists of such a triangle
with its six links. As shown at the beginning of
Section~\ref{sec:graphical-pieces}, \(M(\Sigma[T_i])\) is the cycle
matroid of a chordal graph in either case. Thus all factors are
supersolvable, and so is \(\A(\Sigma_0)\).
Restore the deleted vertices in reverse order. An isolated vertex
leaves the matroid unchanged. Otherwise the preceding arrangement
is a modular coatom by Lemma~\ref{lem:vertex-free}(1), so a maximal
modular chain extends by one step. Hence \(\A(\Sigma)\) is supersolvable.
\end{proof}

\end{document}